\documentclass[12pt]{amsart}
\usepackage[utf8]{inputenc}
\usepackage{amssymb}
\usepackage{amsbsy}
\usepackage{amscd}
\usepackage{imakeidx}

\usepackage{mathrsfs}
\usepackage{eucal}
\usepackage{nicefrac}
\usepackage{diagbox}
\usepackage{array}\newcolumntype{C}[1]{>{\centering\arraybackslash}p{#1}}
\usepackage{makecell}

\DeclareSymbolFont{rsfs}{U}{rsfs}{m}{n}
\DeclareSymbolFontAlphabet{\mathrsfs}{rsfs}

\usepackage{a4wide}
\usepackage[boxsize=1.25em,centerboxes]{ytableau}
\usepackage{mathdots}
\usepackage{tikz-cd}
\usepackage{tikz}
\usetikzlibrary{arrows,decorations.pathmorphing,backgrounds,positioning,fit,petri}
\usetikzlibrary{decorations.markings}
\usetikzlibrary{patterns,calc}
\usetikzlibrary{matrix,positioning,decorations.pathreplacing}
\usetikzlibrary{shapes.geometric}
\usetikzlibrary{arrows.meta,decorations.pathreplacing}

\usepackage{verbatim}
\usepackage{version}
\usepackage{color}
\definecolor{darkspringgreen}{rgb}{0.09, 0.45, 0.27}
\definecolor{deepjunglegreen}{rgb}{0.0, 0.29, 0.29}
\definecolor{oldgold}{rgb}{0.81, 0.71, 0.23}
\definecolor{pastelgreen}{rgb}{0.47, 0.87, 0.47}
\newenvironment{NB}{
\color{red}{\bf NB}. \footnotesize
}{}
\newenvironment{NB2}{
\color{blue}{\bf NB2}. \footnotesize
}{}
\excludeversion{NB}
\excludeversion{NB2}
\excludeversion{NB3}
\excludeversion{NB4}
\makeatletter

\usepackage{url}
\usepackage{ifmtarg}

\usepackage{xr-hyper}
\usepackage[
pdftex,
backref=page,
bookmarks=true,
colorlinks=true,
citecolor=deepjunglegreen,
filecolor=deepjunglegreen,
unicode,
pdfnewwindow=true]{hyperref}

\usepackage{cleveref}

\ifdefined\InsertMark
\newcommand\fixcref[1]{%
  \AddToHook{env/#1/begin}{\crefalias{equation}{#1}}%
  \crefname{#1}{#1}{#1s}%
  \crefformat{#1}{##2~##1##3}%
  \crefrangeformat{#1}{#1s~##3##1##4 to~##5##2##6}%
  \crefmultiformat{#1}{#1~##2##1##3}{ and~##2##1##3}{, ##2##1##3}{ and~##2##1##3}%
}

\fixcref{Theorem}
\fixcref{Lemma}
\fixcref{Proposition}
\fixcref{Corollary}
\fixcref{Definition}
\fixcref{Remark}
\fixcref{Conjecture}
\fixcref{figure}
\fixcref{Example}
\fi

\crefname{Theorem}{Theorem}{Theorems}
\crefformat{Theorem}{Theorem~#2#1#3}
\crefname{section}{\S}{\S\S}
\crefformat{section}{\S#2#1#3} 
\crefmultiformat{section}{\S\S#2#1#3}{, #2#1#3}{, #2#1#3}{, #2#1#3}
\crefname{Lemma}{Lemma}{Lemmas}
\crefformat{Lemma}{Lemma~#2#1#3}
\crefname{Proposition}{Proposition}{Propositions}
\crefformat{Proposition}{Proposition~#2#1#3}
\crefname{Corollary}{Corollary}{Corollaries}
\crefformat{Corollary}{Corollary~#2#1#3}
\crefname{Definition}{Definition}{Definitions}
\crefformat{Definition}{Definition~#2#1#3}
\crefname{Remark}{Remark}{Remarks}
\crefformat{Remark}{Remark~#2#1#3}
\crefname{Remarks}{Remark}{Remarks}
\crefformat{Remarks}{Remark~#2#1#3}
\crefname{Conjecture}{Conjecture}{Conjectures}
\crefformat{Conjecture}{Conjecture~#2#1#3}
\crefname{figure}{Figure}{Figure}
\crefformat{figure}{Figure~#2#1#3}
\crefname{Example}{Example}{Examples}
\crefformat{Example}{Example~#2#1#3}
\crefname{Fact}{Fact}{Facts}
\crefformat{Fact}{Fact~#2#1#3}

\crefname{appendix}{Appendix}{Appendices}
\crefformat{appendix}{\S#2#1#3}
\crefformat{enumi}{#2#1#3}

\crefname{equation}{}{}

\crefname{table}{Table}{Table}
\crefformat{table}{Table~#2#1#3}

\crefname{paragraph}{}{}
\crefformat{paragraph}{#2#1#3}

\usepackage{stmaryrd}
\usepackage{enumitem}
\usepackage{mathtools}
\usepackage{multirow}
\usepackage{blkarray}

\usepackage{footnote}
\makesavenoteenv{tabular}
\makesavenoteenv{table}
\usepackage{bm}

\usepackage[normalem]{ulem}
\usepackage{xifthen}

\renewcommand{\thesubsection}{\thesection(\@roman\c@subsection)}
\makeatletter
\newcounter{number}
\makeatother
\newtheorem{Theorem}[equation]{Theorem}
\newtheorem{Corollary}[equation]{Corollary}
\newtheorem{Lemma}[equation]{Lemma}
\newtheorem{Proposition}[equation]{Proposition}

\theoremstyle{definition}

\newtheorem{Example}[equation]{Example}

\theoremstyle{remark}
\newtheorem{Remark}[equation]{Remark}

\newtheorem*{Claim}{Claim}

\numberwithin{equation}{section}

\newcommand{\lsp}[2]{\prescript{#1}{}{#2}}
\newcommand{\defeq}{\overset{\operatorname{\scriptstyle def.}}{=}}
\newcommand{\CC}{{\mathbb C}}

\newcommand{\ZZ}{{\mathbb Z}}

\newcommand{\proj}{{\mathbb P}}

\newcommand{\SL}{\operatorname{\rm SL}}

\newcommand{\GL}{\operatorname{GL}}

\newcommand{\SO}{\operatorname{\rm SO}}

\newcommand{\grpSp}{\operatorname{\rm Sp}}
\newcommand{\grpO}{\operatorname{\rm O}}
\newcommand{\algsl}{\operatorname{\mathfrak{sl}}} 

\newcommand{\gl}{\operatorname{\mathfrak{gl}}}

\newcommand{\so}{\operatorname{\mathfrak{so}}}
\newcommand{\algsp}{\operatorname{\mathfrak{sp}}}

\newcommand{\Spec}{\operatorname{Spec}\nolimits}

\newcommand{\End}{\operatorname{End}}
\newcommand{\Hom}{\operatorname{Hom}}

\newcommand{\Ker}{\operatorname{Ker}}
\newcommand{\Coker}{\operatorname{Coker}}
\newcommand{\Ima}{\operatorname{Im}}

\newcommand{\codim}{\mathop{\text{\rm codim}}\nolimits}
\newcommand{\rank}{\operatorname{rank}}

\newcommand{\tr}{\operatorname{tr}}

\newcommand{\id}{\operatorname{id}}
\newcommand{\ve}{\varepsilon}
\renewcommand{\MR}[1]{}

\newcommand{\dslash}{/\!\!/}
\newcommand{\bM}{\mathbf M}
\newcommand{\bN}{\mathbf N}

\newcommand{\shfO}{\mathcal O}
\newcommand{\tslash}{/\!\!/\!\!/}
\newcommand{\tslabar}{\mathbin{
    \setbox0=\hbox{/\!\!/\!\!/}\rule[0.4\ht0]{\wd0}{.3\dp0}\kern-\wd0\box0}}

\newcommand{\bmu}{\boldsymbol\mu}

\newcommand{\Gr}{\mathrm{Gr}}

\newcommand{\cR}{\mathcal R}

\newcommand{\cT}{\mathcal T}
\newcommand{\cK}{\mathcal K}
\newcommand{\cO}{\mathcal O}

\makeatletter
\newcommand{\cA}[1][{}]{%
  \@ifmtarg{#1}%
  {\mathcal A}
  {\mathcal A(#1)}
}
\newcommand{\cAh}[1][{}]{%
  \@ifmtarg{#1}%
  {\mathcal A_\hbar}
  {\mathcal A_\hbar(#1)}
}
\makeatother

\newcommand{\Stab}{\operatorname{Stab}}

\newcommand{\po}{\ar@{}[dr]|{\text{\pigpenfont R}}}
\newcommand{\pb}{\ar@{}[dr]|{\text{\pigpenfont J}}}
\newcommand{\pp}{\ar@{}[dr]|{\text{\pigpenfont P}}}

\newcommand{\cM}{\mathcal M}

\newcommand{\reg}{{\mathrm{reg}}}

\newcommand{\bT}{{\mathbf{T}}}

\newcommand{\cG}{{\mathcal{G}}}

\newcommand{\fM}{{\mathfrak{M}}}

\newcommand{\sfs}{{\mathsf{s}}}
\newcommand{\sy}{{\mathsf{y}}}

\newcommand{\sfu}{{\mathsf{u}}}

\usepackage{accents}
\makeatletter
\newcommand{\sbullet}{%
  \hbox{\fontfamily{lmr}\fontsize{.4\dimexpr(\f@size pt)}{0}\selectfont\textbullet}}
\DeclareRobustCommand{\mathbullet}{\accentset{\sbullet}}
\makeatother

\newcommand{\bA}{\mathbullet{\mathbb A}}

\newcommand{\Weyl}{{\mathbb W}}

\newcommand{\tn}{{\mathrm{new}}}

\newcommand{\bv}{{\mathbf v}} 
\newcommand{\bw}{{\mathbf w}} 

\DeclareSymbolFont{symbolsC}{U}{pxsyc}{m}{n}
\SetSymbolFont{symbolsC}{bold}{U}{pxsyc}{bx}{n}
\DeclareFontSubstitution{U}{pxsyc}{m}{n}
\DeclareMathSymbol{\medcirc}{\mathbin}{symbolsC}{7}

\newcommand{\tri}{\mathrm{tri}}
\newcommand{\two}{\mathrm{tw}}

\newcommand{\rvline}{\hspace*{-\arraycolsep}\vline\hspace*{-\arraycolsep}}

\newcommand{\si}{{
    \boldsymbol{\varsigma}}}

\newcommand{\Ad}{\operatorname{Ad}}
\newcommand{\Nahm}{
  \begin{tikzpicture}[baseline=(T.base), scale=.5]
    \draw[thick] (0,0) -- (1,0);
    \node (T) at (.5,0) {$\boldsymbol\times$};
  \end{tikzpicture}
}
\newcommand{\HNahmcircled}[1]{
  \begin{tikzpicture}[baseline=(T.base), scale=.5]
    \draw[thick] (0,0) -- (1,0);
    \node (T) at (.4,0) {$\boldsymbol\times$};
    \node (U) at (.6,0) {$\boldsymbol\times$};
    \node[draw,circle,inner sep=.8pt] at (.5,-1) {$#1$};
  \end{tikzpicture}
}
\newcommand{\HNahm}[1]{
  \begin{tikzpicture}[baseline=(T.base), scale=.5]
    \draw[thick] (0,0) -- (1,0);
    \node (T) at (.4,0) {$\boldsymbol\times$};
    \node (U) at (.6,0) {$\boldsymbol\times$};
    \node[label=below:$#1$] at (.5,0) {};
  \end{tikzpicture}
}
\newcommand{\Bif}{
  \begin{tikzpicture}[baseline=(T.base), scale=.5]
    \draw[thick] (0,0) -- (1,0);
    \node (T) at (.5,0) {$\boldsymbol\medcirc$};
  \end{tikzpicture}
}

\newcommand{\bG}{{\mathbf G}}

\tikzset{SO/.style={draw,
    minimum size=12pt,inner sep=0pt, outer sep=0pt,font={$+$}}}
\tikzset{Sp/.style={draw,
    minimum size=12pt,inner sep=0pt, outer sep=0pt,font={$-$}}}
\tikzset{GL/.style={draw,
    minimum size=12pt,inner sep=0pt, outer sep=0pt,
    font={$\phantom{-}$}}}
\tikzset{pm/.style={draw,
    minimum size=12pt,inner sep=0pt, outer sep=0pt,font={$\pm$}}}
\tikzset{mp/.style={draw,
    minimum size=12pt,inner sep=0pt, outer sep=0pt,font={$\mp$}}}

\newcommand{\invast}[1][]{\ifthenelse{\isempty{#1}}{\star}{{#1}^\star}}

\newcommand{\compoundcircdotted}{%
  \mathbin{\vcenter{\hbox{%
    \tikz[x=1ex, y=1ex, line cap=round]{
      \draw[dash pattern=on 0pt off 0.4ex] (0,0) -- (0,1.6);
      \draw (0,1.6) arc[start angle=90, end angle=270, radius=0.8];
    }%
  }}}%
}

\newcommand{\Iso}{\operatorname{Iso}}

\newtagform{plus}{(}{)${}^+$}

\title[Higher rank triangle]
{Higher rank triangle parts in bow varieties}
\dedicatory{To Sasha Beilinson and Victor Ginzburg, with admiration, on their 70th birthdays}

\author[H.~Nakajima]{Hiraku Nakajima}
\address{Kavli Institute for the Physics and Mathematics of the Universe (WPI),
  The University of Tokyo,
  5-1-5 Kashiwanoha, Kashiwa, Chiba, 277-8583,
  Japan}
\email{hiraku.nakajima@ipmu.jp}

\begin{document}

\begin{abstract}
  We introduce variants of bow varieties by adding higher rank
  triangle parts as new building blocks. Applications include (a) natural actions
  of nonabelian groups on bow varieties, (b) a description of the symplectic leaves
  of the space of based maps from the complex projective line to a partial flag
  variety of type $\mathrm{A}$, (c) the equivariance of Hanany-Witten transitions
  under nonabelian groups, (d) equivariant slices to all nilpotent orbits in
  classical Lie algebras via orthosymplectic higher rank triangle parts,
  and (e) examples of type $\mathrm{D}$ bow varieties,
  which we identify with Coulomb branches of certain $\sigma$-quiver gauge theories.
\end{abstract}

\maketitle
\section{Introduction}

Bow varieties introduced by Cherkis \cite{MR2525636,MR2721657,MR2824478} are holomorphic symplectic varieties, which
realize moduli spaces in type IIB supersymmetric string theory with supersymmetric configurations of 5 and 3-branes
\cite{MR1451054}. There is no mathematically rigorous treatment of this string theory, but bow varieties themselves are mathematically
well-defined objects.
Since these brane configurations realize 3-dimensional $\mathcal N=4$ supersymmetric quiver gauge theories of affine type $\mathrm{A}$
\cite{MR1451054}, \cite[\S3.3.3]{Witten2009},
bow varieties are regarded as Higgs/Coulomb branches of those theories. 
%
%
This was shown rigorously in \cite{MR2824478,2016arXiv160602002N}: Bow varieties include
quiver varieties of affine type $\mathrm{A}$ \cite{Na-quiver} as examples. They also include Coulomb branches,
defined mathematically in \cite{2016arXiv160103586B}.
In fact, bow varieties are more general: they need not be Higgs or Coulomb branches
of quiver gauge theories of affine type $\mathrm{A}$.
Moreover, 3d mirror symmetry exchanging Higgs and Coulomb branches is understood as the exchange of NS5 and D5 branes \cite{MR1451054,MR1454291}.
Therefore, pairs of bow varieties give many examples of 3d mirror symmetry.
Purely mathematical applications of bow varieties include (i) a proof of the geometric Satake conjecture for Kac-Moody Lie algebras \cite{2016arXiv160403625B} 
in affine type $\mathrm{A}$ in \cite{2018arXiv181004293N}, and (ii) computation of intersection cohomology in this context \cite{2023arXiv230600373N}.

Bow varieties are symplectic reductions of products of two types of building blocks by products of $\GL$'s. Two types are called \emph{two-way} and \emph{triangle} parts.
They correspond to D5 and NS5 branes respectively.\footnote{We follow the convention
in \cite{MR1451054}. Therefore it is opposite to \cite{2016arXiv160602002N}.}
A two-way part is ${\mathbb M}_{\two}(\bv_1,\bv_2) = T^*\Hom(\CC^{\bv_1}, \CC^{\bv_2})$ with commuting $\GL_{\bv_1}\times\GL_{\bv_2}$-action. The action is hamiltonian. A triangle part is also
$\GL_{\bv_1}\times\GL_{\bv_2}$-hamiltonian space,
\begin{equation*}
  T^*(\GL_{\bv_1}\times\CC^{\bv_1}) \quad\text{if $\bv_1 = \bv_2$}, \qquad
  \GL_{\bv_2}\times\mathcal S(\bv_2-\bv_1,1^{\bv_1}) \quad\text{if $\bv_1 < \bv_2$},
\end{equation*}
where $(\bv_2 - \bv_1,1^{\bv_1})$ is a hook type partition, and $\mathcal S(\bv_2-\bv_1,1^{\bv_1})$ is the Slodowy slice to the corresponding nilpotent orbit. 
For $T^*(\GL_{\bv_1}\times\CC^{\bv_1})$, $\GL_{\bv_1}\times\GL_{\bv_2}$-action is given by right and left multiplication on $\GL_{\bv_1}$-factor and the natural action of the vector representation
of the second $\GL_{\bv_1}$ on $\CC^{\bv_1}$ factor.
For the equivariant slice, $\GL_{\bv_2}$-action is natural one, while $\GL_{\bv_1}$-action is given by the stabilizer of a nilpotent element in the orbit.
If $\bv_1 > \bv_2$, we exchange the role of $\bv_1$ and $\bv_2$.
These triangle parts have quiver description by \cite[\S2.4]{Takayama} and \cite[\S3.1.1]{2016arXiv160602002N}.

In this paper, we introduce a generalization of the triangle part, denoted by ${\mathbb M}_{\tri}(\bv_1,\bv_2,r)$. We call it the higher rank triangle part. It is given by
\begin{equation*}
    T^*(\GL_{\bv_1}\times\Hom(\CC^r,\CC^{\bv_1}))\quad\text{or}\quad\GL_{\bv_2}\times\mathcal S(n^r,1^{\bv_1})
\end{equation*}
with $n = (\bv_2 - \bv_1)/r$. We assume $\bv_2 - \bv_1$ is divisible by $r$, hence $n$ is an integer. When $r=1$, ${\mathbb M}_{\tri}(\bv_1,\bv_2,1)$ reduces
to the ordinary triangle part.

This looks like a trivial generalization, indeed, we have an isomorphism
${\mathbb M}_{\tri}(\bv_1,\bv_2,r) \cong \left({\mathbb M}_{\tri}(\bv_1,\bv_1+n,1)\times\cdots\times{\mathbb M}_{\tri}(\bv_2-n,\bv_2,1)\right)
\tslash\GL_{\bv_1+n}\times\cdots\times\GL_{\bv_2-n}$. Hence it is a symplectic reduction of a product of ordinary triangle
parts. See \cref{subsec:composition}.
But we have some applications. The first one is a natural $\GL_r$-action on ${\mathbb M}_{\tri}(\bv_1,\bv_2,r)$, while
the description as the symplectic reduction only sees a $T^r$-action.
The second application is a description of symplectic leaves of the space of based maps from
$\mathbb P^1$ to a partial flag variety of type $\mathrm{A}$, as a bow variety, based on \cite{MR808386}, \cite[\S4]{MR1024933}, \cite[\S4]{MR1682218}. See \cref{sec:maps}.

Another application is a generalization of Hanany-Witten transition as an isomorphism between two bow varieties \cite[Prop.~7.1]{2016arXiv160602002N}.
It is an isomorphism 
\begin{equation*}
  \left({\mathbb M}_{\two}(\bv_1,\bv_2)\times{\mathbb M}_{\tri}(\bv_2,\bv_3,r)\right)\tslash \GL_{\bv_2}
  \cong \left({\mathbb M}_{\tri}(\bv_1,\bv_2^\tn,r)\times{\mathbb M}_{\two}(\bv_2^\tn,\bv_3)\right)\tslash \GL_{\bv_2^\tn}, 
\end{equation*}
where $\bv_2 + \bv_2^\tn = \bv_1 + \bv_3 + r$. See \cref{sec:HW}. A bonus of this
generalization is $\GL_r$-equivariance of Hanany-Witten transition.

We also consider higher rank triangles in orthosymplectic bow varieties, introduced in \cite{FHN}. See \cref{sec:OS}.
We consider fixed point sets of involutions $\iota$ on two-way part ${\mathbb M}_{\two}(\bv_1,\bv_2)$ and triangle part ${\mathbb M}_{\tri}(\bv_1,\bv_2,r)$.
Involutions are defined by choosing orthogonal or symplectic forms on $\CC^{\bv_1}$ and $\CC^{\bv_2}$. For the
two-way part, the forms are opposite types, i.e., one is orthogonal and the other is symplectic. For the triangle part,
the forms are of the same type. We also need to put a form on $\CC^r$, which is of the same type as those on
$\CC^{\bv_1}$, $\CC^{\bv_2}$ when $n$ is odd, and opposite otherwise.
Then fixed point loci ${\mathbb M}_{\two}(\bv_1,\bv_2)^\iota$ and ${\mathbb M}_{\tri}(\bv_1,\bv_2,r)^\iota$ are hamiltonian spaces with appropriate
groups preserving forms, e.g., $\grpO_{\bv_1}\times\grpSp_{\bv_2}$ or opposite
for ${\mathbb M}_{\two}(\bv_1,\bv_2)^\iota$. 
Orthosymplectic bow varieties are symplectic reductions of products of those building blocks.
Higher rank generalization yields new examples, as we could put only orthogonal forms on $\CC^r$ when $r=1$. We can
realize equivariant slices to all nilpotent orbits for classical Lie algebras. See \cref{cor:nilslice}.

The final application in this paper is giving examples of type $\mathrm{D}$ bow varieties in \cref{sec:typeD}.
Type $\mathrm{D}$ bow varieties have been introduced by several people
\cite{MR1231230,MR2824478,MR3300314,gaibisso2024quiverdescriptionbowvarieties}.
%
%
We define type $\mathrm{D}$ bow varieties by taking the symplectic reduction of
higher rank triangle parts by $\GL_r$.
This definition is different from those in the literature above,
and it is not clear whether our examples are isomorphic to ones
studied earlier.
We learned the idea of this reduction from \cite[\S\S6.4, 6.5]{MR2610576}:
the S-dual of the boundary condition given by an $\mathrm{O5}^-$-plane is a Nahm pole
of type $2+2+\cdots+2$, followed by the gauging of the $\mathrm{U}(r)$-symmetry
commuting with it, and the latter has no convenient realization by branes.
%

Our motivation for the definition is identification with Coulomb branches of certain $\sigma$-quiver gauge theories
in \cref{sec:Coulomb}. 
$\sigma$-quiver gauge theories are those given by fixed points of
quiver gauge theories with respect to involutions. The class of $\sigma$-quiver gauge theories
whose Coulomb branches we compute consists of those given by a framed type $\mathrm{A}$ quiver whose
rightmost $\GL$ is replaced by $\grpSp$. See \eqref{eq:26}.
As explained in \cite[\S{}A.3]{2015arXiv150303676N}, \cite[\S{}3(ix)(B)]{nakajima2025instantonsalespacesclassical},
the corresponding Higgs branches are fixed point loci of involutions on quiver varieties of type $\mathrm{A}$.
They also arise as Coulomb branches of type $\mathrm{D}$ quiver gauge theories, as mentioned in
\cite[\S{}6]{nakajima2025instantonsalespacesclassical}. See also the paragraph preceding \cref{rem:involution}.
Thus, our identification (\cref{thm:main}) can be regarded as the corresponding result with Higgs and Coulomb
branches exchanged.

We also show that the identification extends to deformations: the deformation of the Coulomb branch given by
the flavor symmetry \cite[\S{}3(viii)]{2016arXiv160103586B} is identified with the deformation of the bow variety
given by changing the level of the moment map. See \cref{thm:deformation}.

In string theory, \eqref{eq:26} is realized by D3-branes suspended between NS5-branes, together with D5-branes, and ending on an O5$^-$-plane
\cite[\S4]{HananyZaffaroni1999}, \cite[\S\S5.3, 6]{MR2610576}.
An O5$^-$-plane together with one D5-brane is S-dual to an orbifold plane
\cite{Sen1996,Sen1998}, on which D3-branes may end \cite{Kapustin1998};
hence the S-dual configuration gives a quiver gauge theory of type
$\mathrm{D}$ \cite[\S4.1]{HananyZaffaroni1999}, \cite[\S6.6]{MR2610576},
\cite[\S5.1]{Dey2022}.
This D5-brane (which requires $\bw_N\ge 1$) and its S-dual are explained mathematically in \cref{rem:involution}.
However, we emphasize that our definition also treats the case without
D5-branes (i.e., $\bw_N = 0$ in \eqref{eq:26}) uniformly.
In this case, the S-dual of the O5$^-$-plane alone has no simple
perturbative description in string theory
\cite[\S1]{Kapustin1998}, \cite[\S6.4]{MR2610576}.

The identification in \cref{thm:main} was anticipated some time ago, and explained
by the author on various occasions, e.g., \cite{Nakajima2022InvolutionsVideo,Nakajima2026SymmetricBowVideo}.
%

Lu, Wang and Weekes \cite[Conjecture~7.9]{lu2026shiftedtwistedyangiansaffine} proposed a relation
between fixed point loci in generalized affine Grassmannian slices
and Coulomb branches of $\sigma$-quiver gauge theories, as well
as a relation between their quantizations and truncated shifted twisted
Yangians. For \eqref{eq:26} the relevant type is $\mathrm{AIII}_{2N-1}$ for
$N\geq1$. We point out an error in the dimension vectors in
\cref{rem:middle-framing}. The additional D5-brane above is overlooked there. 
Shen, Su and Xiong constructed
homomorphisms from shifted twisted Yangians to quantized Coulomb
branch algebras for quivers without fixed vertices, including type
$\mathrm{AIII}_{2N}$ \cite[Theorem~4.3]{shen2026quiverswithinvolutions}, and for split
orthosymplectic quivers 
\cite[Theorem~5.6]{shen2026quantizedcoulombbranchesseparated}.
Although $\mathrm{AIII}_{2N-1}$ is covered in neither \cite{shen2026quiverswithinvolutions}
nor \cite{shen2026quantizedcoulombbranchesseparated} unless $N=1$, 
we expect that the arguments in these two papers can be combined to show the
same result for type $\mathrm{AIII}_{2N-1}$.
Such a result is obtained for quantized $K$-theoretic Coulomb branches
in \cite{2026arXiv261032400S}.
Ordinary Coulomb branches corresponding to the twisted Yangian of type $\mathrm{AIII}_{2N}$ will
be identified with other type $\mathrm{D}$ bow varieties in a separate publication.

In \cite[\S6]{nakajima2025instantonsalespacesclassical}, the author constructed
a representation of the twisted Yangian on the resolved Higgs branches
of \eqref{eq:26}, following the framework of Li~\cite{MR3900699}.
The type of the twisted Yangian is $\mathrm{AI}_{2N-1}$. Thus we have a \emph{mismatch}
of types for Higgs branch representations and quantized Coulomb branch algebras,
unlike the usual situation for quiver gauge theories, where both types are given
by the Lie algebra $\mathfrak g$ of the quiver.
Indeed, the relation between the two Yangians is more direct for quiver gauge theories
by recent work of Botta-Tamagni \cite{botta2026quasimapcriticalcohomologycoulomb}.
The mismatch comes from the diagram automorphism induced from the duality 
in McKay correspondence \cite[\S{}3(ii)]{nakajima2025instantonsalespacesclassical}.
It is desirable to have better conceptual understanding of the mismatch.

\subsection*{Acknowledgments}
The author is grateful to Michael Finkelberg for discussion on the materials in \cref{sec:maps}.
Part of this paper is based upon work supported by the National Science Foundation under Grant No.~DMS-2424139 while
the author was in residence at the Simons Laufer Mathematical Sciences Institute in Berkeley, California, during the Fall 2026 semester.
The research is also supported in part by JSPS KAKENHI Grant Number 26K00598.

\subsection*{AI disclosure}

The author used GitHub Copilot (GitHub, Inc.) as an AI-assisted typing tool to
write text and \TeX{} code. All suggestions were reviewed and edited by the author.
The author used ChatGPT (OpenAI, Inc.) to search for references on twisted Yangians.
The author used Claude Opus~5.5 and 5.6 (Anthropic) to find proofs of results in \cref{sec:typeD,sec:Coulomb},
to draft parts of the text, in particular \cref{subsec:deformation},
to search the physics literature, and for proofreading.
All outputs were reviewed and where necessary, rewritten by the author.

\subsection*{Conventions}

\subsubsection*{Identity matrix}

The identity matrix of size $r\times r$ is denoted by $\id_r$. The identity
linear map on the vector space $V$ is denoted by $\id_V$. When the size or the vector space
is clear from the context, we simply denote it by $\id$.

\subsubsection*{Adjoint}

Let $\ve$ be $1$ or $-1$. An \emph{$\ve$-form} on a finite dimensional
complex vector space $V$ is a non-degenerate form $(\ ,\ )$ such that
$(x,y) = \ve(y,x)$ for $x$, $y\in V$. Namely it is an orthogonal form
if $\ve=1$, and a symplectic form if $\ve = -1$.

Let $G_\ve(V)$ denote the subgroup of $\GL(V)$ preserving the
$\ve$-form. Namely $G_\ve(V) = \grpO(V)$ if $\ve=1$, $\grpSp(V)$ if $\ve=-1$.
We denote it simply by $G(V)$ if the $\ve$-form on $V$ is clear
from the context.
We denote the connected component of $G(V)$ containing $\id_V$ by
$G^0(V)$.
The corresponding Lie algebra is denoted by $\mathfrak g_\ve(V)$ or
$\mathfrak g(V)$. It is $\so(V)$ ($\ve=1$) or $\algsp(V)$ ($\ve=-1$).

Suppose that $V_1$, $V_2$ are equipped with $\ve$-forms
$(\ ,\ )_{V_1}$, $(\ ,\ )_{V_2}$ respectively. We define the
\emph{adjoint} $C^*$ of a linear map $C\colon V_1\to V_2$ by
\begin{equation*}
  (Cv_1, v_2)_{V_2} = (v_1, C^* v_2)_{V_1}\qquad
  v_1\in V_1, v_2\in V_2.
\end{equation*}
We then have $(C^*)^* = C$.

Suppose $V_1$, $V_2$ are equipped with $\ve$-form and $(-\ve)$-form
respectively. We define $C^*$ by the same formula as above. We then have
$(C^*)^* = -C$.

\begin{NB}
  See \verb+2022-02-11 orthosymplectic examples+.

  If we write $(x,y) = \lsp{t}x \omega_V y$,
  $C^* = \omega_{V_1}^{-1}\lsp{t}C\omega_{V_2}$ as
  $(Cx,y) = \lsp{t}x\lsp{t}C \omega_{V_2} y$,
  $(x,C^*y) = \lsp{t}x\omega_{V_1} C^* y$.
\end{NB}%

\section{Higher rank triangle part}

The triangle part is a symplectic manifold, and is one of two building blocks of Cherkis bow varieties.
Original definition was given in terms of moduli spaces of solutions of Nahm's equations on a closed interval with
singularities in the middle of the interval \cite[\S3]{MR2525636}.
We will use the quiver description developed in \cite[\S2.4]{Takayama} and \cite[\S3.1.1]{2016arXiv160602002N}.

Our main player in this paper is \emph{the higher rank triangle part},
its generalization.

\subsection{Definition}\label{subsec:def}

Let $r\in\ZZ_{>0}$, and $\bv_1$, $\bv_2\in\ZZ_{\ge 0}$ such that $\bv_1 - \bv_2$ is divisible by $r$.
We set $n = \frac{|\bv_1 - \bv_2|}{r}$.
As will be clear below, the higher rank triangle part is the original triangle part
\cite{Takayama,2016arXiv160602002N} when $r=1$.

Let $V_1$, $V_2$, $W$ be 
complex vector spaces of
dimensions $\bv_1$, $\bv_2$, $r$ respectively. 
We consider the set ${\mathbb M}_\tri$ of linear
maps $A$, $B_1$, $B_2$, $a$, $b$ as in the following diagram
\begin{equation}\label{eq:1}
  \begin{tikzcd}[column sep=small,baseline=(current  bounding  box.center)]
    V_1 \arrow[rr,"A"]
    \arrow[out=120,in=60,loop,looseness=3, "B_1"]
    \arrow[dr,"b"']
    &&
    V_2 
    \arrow[out=120,in=60,loop,looseness=3, "B_2"] \\
    &
    W \arrow[ur,"a"']
    &
  \end{tikzcd}
\end{equation}
satisfying an algebraic equation
\begin{equation}\label{eq:2}
  B_2A - AB_1 + ab = 0
\end{equation}
and an open condition \eqref{S}:
\begin{equation}\label{S}
    \begin{cases}
      \det\begin{bmatrix}
      -A & a & -B_2 a & \cdots & (-B_2)^{n-1}a
    \end{bmatrix}
     \neq 0 & \text{if $\bv_1 \le \bv_2$}\\
      \det\begin{bmatrix}A \\ b B_1^{n-1} \\ \vdots \\ b B_1 \\ b\end{bmatrix} \neq 0 & \text{if $\bv_1 \ge \bv_2$.}
    \end{cases}
    \tag{S}
\end{equation}
When we emphasize vector spaces, we denote ${\mathbb M}_\tri$ by
${\mathbb M}_\tri(V_1,V_2,W)$. When dimensions are emphasized, we denote it by ${\mathbb M}_\tri(\bv_1,\bv_2,r)$.

We have a natural action of $\GL(V_1)\times \GL(V_2)$ on ${\mathbb M}_\tri$ given by
\begin{equation*}
  (A,B_1,B_2,a,b) \mapsto (g_2Ag_1^{-1}, g_1 B_1 g_1^{-1}, g_2 B_2 g_2^{-1}, g_2a, bg_1^{-1}),
  \quad (g_1,g_2)\in\GL(V_1)\times \GL(V_2).
\end{equation*}
We have an additional action of $\GL(W)$ given by
\begin{equation*}
  (A,B_1,B_2,a,b) \mapsto (A, B_1, B_2, ah^{-1}, hb), \quad h\in\GL(W).
\end{equation*}
This action commutes with the $\GL(V_1)\times \GL(V_2)$-action.

Later we will take a symplectic quotient of (products of copies of) ${\mathbb M}_\tri$ by $\GL(V_1)\times\GL(V_2)$
with respect to the symplectic structure introduced in \cref{subsec:symplectic} below,
and consider the residual $\GL(W)$-action on the quotient.

\begin{Example}\label{ex:cotangent}
  Suppose $\bv_1 = 0$, $\bv_2 = r$, and hence $n=1$. 
  We only have linear maps $a$ and $B_2$. The condition \eqref{S}
  means $a$ is an isomorphism. Therefore, we can identify ${\mathbb M}_\tri$ with $\GL_r\times\gl_r = T^*\GL_r$.
  The symplectic structure in \cref{subsec:symplectic} coincides with the standard one on $T^*\GL_r$, and the $\GL(W)$-action is given by the right multiplication on the first factor.
  The symplectic quotient of ${\mathbb M}_\tri$ by $\GL(V_2)$ is a single point.
\end{Example}

When $r=1$, the condition \eqref{S} is seemingly different from \eqref{S1}, \eqref{S2} imposed in
\cite{Takayama,2016arXiv160602002N}:
\begin{align}
  & 
  B_1(S_1) \subset S_1, S_1 \subset \Ker A\cap \Ker b \Rightarrow 
    S_1=0, \tag{S1} \label{S1}\\
  & 
    B_2(T_2) \subset T_2, T_2 \supset \Ima A + \Ima a \Rightarrow T_2=V_2.
    \tag{S2}\label{S2}
\end{align}
However, the proof in \cite[\S2.4]{Takayama} shows that \cref{S1}+\cref{S2} is equivalent to \eqref{S} under
the assumption $r=1$. In particular, the original triangle part is a special case of the higher rank triangle part.
Note that the condition \eqref{S} makes clear that ${\mathbb M}_\tri$ is an affine algebraic variety,
while it is less obvious from \eqref{S1}, \eqref{S2}.

By \cite[Prop.~2.2]{2016arXiv160602002N} (see Errata in arXiv:1606.02002), the conditions \eqref{S1}, \eqref{S2}
are equivalent to \eqref{S1'}, \eqref{S2'} respectively:
\begin{align}
  & 
  B_1(S_1) \subset S_1, B_2(S_2) \subset S_2, A(S_1)\subset S_2,
  S_1 \subset \Ker b \Rightarrow 
    \dim S_1 \le \dim S_2, \tag{S1'} \label{S1'}\\
  & 
  B_1(T_1)\subset T_1, B_2(T_2) \subset T_2, A(T_1)\subset T_2, T_2 \supset \Ima a \Rightarrow
    \codim T_1 \ge \codim T_2.
    \tag{S2'}\label{S2'}
\end{align}

By the argument of \cite[Prop.~2.12]{2016arXiv160602002N}, the differential of the left hand side of \eqref{eq:2} is
surjective at any point of ${\mathbb M}_\tri$. Therefore, ${\mathbb M}_\tri$ is a smooth affine algebraic variety with
\begin{equation}\label{eq:20}
  \dim{\mathbb M}_\tri(\bv_1,\bv_2,r) = \bv_1^2+\bv_2^2 + r(\bv_1 + \bv_2).
\end{equation}
This can be checked also from \cref{thm:1} below.
\begin{NB}
  Suppose $\bv_1 < \bv_2$. Then $\bv_2^2 + \bv_1^2 + r(\bv_1 + \bv_1 + n) = \bv_2^2 + \bv_1^2 + r(\bv_1 + \bv_2)$.
  The computation for $\bv_1 > \bv_2$ is the same after exchanging $\bv_1$ and $\bv_2$.
  The case $\bv_1 = \bv_2$ is obvious.
\end{NB}%

\subsection{Slice}

By the argument of \cite[\S2.4]{Takayama}, we obtain the following:
\begin{Theorem}\label{thm:1}
  \textup{(1)} Suppose $\bv_1 = \bv_2$. Then ${\mathbb M}_\tri$ is isomorphic
  to
  $\GL(V_2)\times\mathfrak{gl}(V_2)\times\Hom(W, V_2)\times\Hom(V_2,W)$
  by
  \begin{equation*}
    (u,X,I,J) \mapsto
    (A,B_1,B_2,a,b) := (u, u^{-1}Xu, X - IJ, I, Ju),
  \end{equation*}
  where we choose and fix an isomorphism $V_1\cong V_2$ to consider $u\in\GL(V_2)$ as
  a linear map from $V_1$ to $V_2$. The same remark applies to $X$ and $J$.
  The isomorphism is $\GL(V_1)\times \GL(V_2)$-equivariant, where the
  action on $\{ (u,X,I,J)\}$ is given by
  \begin{equation*}
    (u,X,I,J) \mapsto (g_2 u g_1^{-1}, g_2 X g_2^{-1}, g_2 I, J g_2^{-1})
    \qquad\text{for $(g_1,g_2)\in\GL(V_1)\times\GL(V_2)$}.
  \end{equation*}

  \textup{(2)} Suppose $\bv_1 < \bv_2$. Then ${\mathbb M}_\tri$ is isomorphic
  to $\GL(V_2)\times \mathcal S$, where $\mathcal S$ is
  the space of the size $\bv_2\times\bv_2$ matrices of form
  \begin{equation}\label{eq:4}
    X 
    = 
    \begin{tikzpicture}[baseline]
    \matrix (A) [matrix of math nodes,nodes in empty cells,
        right delimiter={)}, left delimiter={(} ]{
          &&&&&& g_1 \\
          &\scalebox{1.5}{$X'$} &&&\raisebox{-1ex}[0ex][0ex]{\text{\rm\Huge0}}&& \\
          &&&&&& g_{\bv_1} \\
          f_1 && f_{\bv_1} & 0 && 0 & e_1 \\
          &&& \id_r &&\raisebox{-.5ex}[0ex][0ex]{\text{\rm\Large0}}& e_2 \\
          &\raisebox{-1ex}[0ex][0ex]{\text{\rm\Huge0}}&&&&& \\
          &&&\raisebox{.5ex}[0ex][0ex]{\text{\rm\Large0}}&& \id_r & e_n \\
      };
      \draw[thick,loosely dotted] (A-5-4)--(A-7-6); 
      \draw[thick,loosely dotted] (A-5-7)--(A-7-7); 
      \draw[thick,loosely dotted] (A-4-1)--(A-4-3); 
      \draw[thick,loosely dotted] (A-4-4)--(A-4-6); 
      \draw[thick,loosely dotted] (A-1-7)--(A-3-7); 
      \draw[thick] ($(A-1-3.north)!0.5!(A-1-4.north)$) --
        ($(A-7-3.south)!0.5!(A-7-4.south)$);
      \draw[thick] ($(A-3-1.west)!0.5!(A-4-1.west)$) -- 
        ($(A-3-7.east)!0.5!(A-4-7.east)$);
    \end{tikzpicture}.
  \end{equation}
  Here $\bv_2\times \bv_2$ is divided as
  $\left(\bv_1 + nr\right) \times \left(\bv_1 + nr\right)$. 
  Furthermore, \textup(1,2\textup), \textup(2,1\textup) and \textup(2,2\textup) blocks are divided so that
  $f_i$ \textup($i=1,\dots,\bv_1$\textup) is a column vector of size $r$,
  $g_i$ \textup($i=1,\dots,\bv_1$\textup) is a row vector of size $r$,
  and $e_i$ \textup($i=1,\dots,n$\textup) is an $r\times r$ matrix.
  The isomorphism is given by
  \begin{equation*}
    (A,B_1,B_2,a,b) :=
    \left( -u^{-1}
      \begin{bmatrix}
        \id_{\bv_1} \\ 0
      \end{bmatrix},
      -X', -u^{-1} X u,
      u^{-1}
      \begin{bmatrix}
        0 \\ \hline \id_r \\ 0 \\ \vdots \\ 0
      \end{bmatrix},
      -
      \begin{bmatrix}
        f_1 & \cdots & f_{\bv_1}
      \end{bmatrix}\right).
  \end{equation*}
  The isomorphism is $\GL(V_1)\times\GL(V_2)$-equivariant where the
  action on $\GL(V_2)\times\mathcal S$ is given by
  \begin{equation*}
    (u,X)\mapsto \left(
      \begin{bmatrix}
        g_1 & 0 \\ 0 & \id_{nr}
      \end{bmatrix} u g_2^{-1},
      \begin{bmatrix}
        g_1 & 0 \\ 0 & \id_{nr}
      \end{bmatrix} X
      \begin{bmatrix}
        g_1^{-1} & 0 \\ 0 & \id_{nr}
      \end{bmatrix}
    \right)
  \end{equation*}
  for $(g_1,g_2)\in\GL(V_1)\times\GL(V_2)$.
    
  \textup{(3)} If $\bv_1 > \bv_2$, ${\mathbb M}_\tri$ is isomorphic to
  $\GL(V_1)\times\mathcal S$, where $\mathcal S$ is the space of
  matrices as above after exchanging $\bv_1$ and $\bv_2$. The
  isomorphism is given by
  \begin{equation*}
    (A,B_1,B_2,a,b) :=
    \left(
      \begin{bmatrix}
        \id_{\bv_2} & 0
      \end{bmatrix}
      u, u^{-1} X u, X',
      \begin{bmatrix}
        g_1 \\ \vdots \\ g_{\bv_2}
      \end{bmatrix},
      \begin{bmatrix}
        0 & \rvline & 0 & \cdots & 0 & \id_r
      \end{bmatrix}u \right).
  \end{equation*}
  The isomorphism is $\GL(V_1)\times\GL(V_2)$-equivariant.
\end{Theorem}

The inverse map in the case (2) is given by
\begin{equation}\label{eq:5}
  u =
  \begin{bmatrix}
    -A & a & -B_2 a & \cdots & (-B_2)^{n-1}a
  \end{bmatrix}^{-1},
  \quad X = -u B_2 u^{-1}.
\end{equation}

The inverse map in the case (3) is given as follows: we first define $u'$ as the matrix
appearing in \eqref{S} for $\bv_1\ge\bv_2$. Then $u' B_1 u^{\prime-1}$ is of the
form
\begin{equation}\label{eq:6}
    \begin{tikzpicture}[baseline]
    \matrix (A) [matrix of math nodes,nodes in empty cells,
        right delimiter={)}, left delimiter={(} ]{
          &&&&&& g_1 \\
          &\scalebox{1.5}{$X'$} &&&\raisebox{-1ex}[0ex][0ex]{\text{\rm\Huge0}}&& \\
          &&&&&& g_{\bv_2} \\
          f_1 && f_{\bv_2} & e_n && e_2 & e_1 \\
          &&& \id_r &&\raisebox{-.5ex}[0ex][0ex]{\text{\rm\Large0}}& 0 \\
          &\raisebox{-1ex}[0ex][0ex]{\text{\rm\Huge0}}&&&&& \\
          &&&\raisebox{.5ex}[0ex][0ex]{\text{\rm\Large0}}&& \id_r & 0 \\
      };
      \draw[thick,loosely dotted] (A-5-4)--(A-7-6); 
      \draw[thick,loosely dotted] (A-5-7)--(A-7-7); 
      \draw[thick,loosely dotted] (A-4-1)--(A-4-3); 
      \draw[thick,loosely dotted] (A-4-4)--(A-4-6); 
      \draw[thick,loosely dotted] (A-1-7)--(A-3-7); 
      \draw[thick] ($(A-1-3.north)!0.5!(A-1-4.north)$) --
        ($(A-7-3.south)!0.5!(A-7-4.south)$);
      \draw[thick] ($(A-3-1.west)!0.5!(A-4-1.west)$) -- 
        ($(A-3-7.east)!0.5!(A-4-7.east)$);
    \end{tikzpicture}.
\end{equation}
We set
\begin{equation*}
  u'' \defeq
  \begin{tikzpicture}[baseline]
    \matrix (A) [matrix of math nodes,nodes in empty cells,
        right delimiter={)}, left delimiter={(} ]{
        \id_{\bv_2} & \phantom{x} && {\text{\rm\LARGE0}} & \phantom{x}\\
        & \id_{r} & -e_{n} & 
        & -e_{2} \\
        \raisebox{-3ex}[0ex][0ex]{\text{\rm\LARGE0}} &&&& \\
        &&&& -e_n \\
        \phantom{x} & \raisebox{2ex}[0ex][0ex]{\text{\rm\LARGE0}}
        &&& \id_r \\
      };
      \draw[thick,loosely dotted] (A-2-2)--(A-5-5); 
      \draw[thick,loosely dotted] (A-2-3)--(A-4-5); 
      \draw[thick,loosely dotted] (A-2-3)--(A-2-5); 
      \draw[thick,loosely dotted] (A-2-5)--(A-4-5); 
      \draw[thick] ($(A-1-1.north)!0.5!(A-1-2.north)$) --
        ($(A-5-1.south)!0.5!(A-5-2.south)$);
      \draw[thick] (A-1-1.south west) --
        (A-1-1.south west -| A-1-5.south east);
  \end{tikzpicture}.
\end{equation*}
Then $u = u'' u'$, $X = u'' u' B_1 u^{\prime-1} u^{\prime\prime-1}$ gives the inverse map.

Under the isomorphism, the action of $h\in \GL(W)$ is given by
\begin{equation}\label{eq:21}
  \begin{gathered}
     (u,X,I,J) \mapsto (u, X, Ih^{-1}, h J) \text{ for } \bv_1 = \bv_2, \qquad
     (u,X) \mapsto (\tilde h u, \tilde h X \tilde h^{-1}) \text{ for } \bv_1 \neq \bv_2,
     \\
    \text{where }
     \tilde h = 
    \begin{tikzpicture}[baseline]
    \matrix (A) [matrix of math nodes,nodes in empty cells,
        right delimiter={)}, left delimiter={(} ]{
        \id_{\min(\bv_1,\bv_2)} & \phantom{x} & {\text{\rm\LARGE0}} & \phantom{x}\\
        & h & & 
         \raisebox{-1ex}[0ex][0ex]{\text{\rm\LARGE0}} \\
        \raisebox{-2ex}[0ex][0ex]{\text{\rm\LARGE0}} &&& \\
        \phantom{x} & \raisebox{0ex}[0ex][0ex]{\text{\rm\LARGE0}}
        && h \\
      };
      \draw[thick,loosely dotted] (A-2-2)--(A-4-4); 
      \coordinate (partition) at
        ($(A-1-1.north east)!0.5!(A-1-2.north west)$);
      \draw[thick] (partition) -- (partition |- A-4-1.south);
      \draw[thick] (A-1-1.south west) --
        (A-1-1.south west -| A-1-4.south east);
   \end{tikzpicture}.
  \end{gathered}
\end{equation}

\begin{Remark}\label{rem:slice}
Let us denote by $X_0$ the matrix obtained by setting $X' = 0$, $g_i = 0$, $f_i = 0$ ($i=1,\dots,\bv_1$), $e_i = 0$ ($i=1,\dots,n$) in \eqref{eq:4} above.
It is a nilpotent matrix of type $(n^r 1^{\bv_1})$.
(Assume $\bv_1 < \bv_2$ for the moment. The case $\bv_1 > \bv_2$ is exactly the same.)
Thus $\mathcal S$ is an affine subspace of $\gl_{\bv_2}$ 
of the form $X_0 + C$ for some vector space $C$.
A pair $(u,X)$ in this subspace is called a \emph{Hurtubise normal form}, and was introduced
in \cite{MR987771} when $r=1$ in the context of moduli spaces of solutions of Nahm's equations.
The subspace $C$ satisfies the condition in \cite[2nd Lemma in \S3.2]{MR4452665} for the
nilpotent element $X_0$, hence $\mathcal S$ is a normal slice to the nilpotent orbit of type $(n^r 1^{\bv_1})$.
As remarked in \cite[Rem.~3.4]{2016arXiv160602002N}, it is different from the Slodowy slice $\mathcal S_{\mathrm{Sl}}$,
but $\mathbb M_\tri$ is isomorphic to $\GL_{\bv_2}\times \mathcal S_{\mathrm{Sl}}$ as well.
Indeed, $\GL_{\bv_2}\times \mathcal S_{\mathrm{Sl}}$ is isomorphic to the symplectic
quotient $\overline{\mu}^{-1}(X_0)/\Stab(X_0)$ of $T^*\GL_{\bv_2}$ with
respect to the action of a unipotent subgroup of $\GL_{\bv_2}$
by left multiplication, as shown by Bielawski~\cite[Lem.~3.2]{MR1438643},
but the same argument works for $\mathcal S$ as well.
Hence both are isomorphic to $\overline{\mu}^{-1}(X_0)/\Stab(X_0)$.
Here the unipotent subgroup $H(\rho)$ is defined as follows.
We take an $\algsl_2$-triple $(X_0,Y_0,H_0)$, say
\begin{equation*}
  H_0 = \begin{tikzpicture}[baseline]
    \matrix (A) [matrix of math nodes,nodes in empty cells,
        right delimiter={)}, left delimiter={(} ]{
        0 & \phantom{x} && {\text{\rm\LARGE0}} & \phantom{x}\\
        & \phantom{x}\scriptstyle{(1-n)\id_r} &&& \raisebox{-3ex}[0ex][0ex]{\text{\rm\LARGE0}} \\
        &&\scriptstyle{(3-n)\id_r}&& \\
        \phantom{x} &&&& \\
        \raisebox{3ex}[0ex][0ex]{\text{\rm\LARGE0}} & \raisebox{1ex}[0ex][0ex]{\text{\rm\LARGE0}}
        &
        && \scriptstyle{(n-1)\id_r} \\
      };
      \draw[thick,loosely dotted] (A-3-3)--(A-5-5); 
      \draw[thick] ($(A-1-1.north)!0.5!(A-1-2.north)$) --
        ($(A-5-1.south)!0.5!(A-5-2.south)$);
      \draw[thick] (A-1-1.south west) --
        (A-1-1.south west -| A-1-5.south east);
  \end{tikzpicture}
\end{equation*}
for the nilpotent element $X_0$. Then we define $\mathfrak h(\rho)$ as the sum of negative eigenspaces of $\operatorname{ad}(H_0)$, and 
set $H(\rho) = \exp\mathfrak h(\rho)$.
We view $\mathfrak h(\rho)^*$ as the sum of positive eigenspaces of $\operatorname{ad}(H_0)$ by the trace pairing.
Then $\Stab(X_0) = \exp \mathfrak h'(\rho)$, where $\mathfrak h'(\rho)$ 
is the sum of eigenspaces with eigenvalues $\le -2$.
The above $\overline{\mu}$ is the moment map with respect to $H(\rho)$-action,
that is the composite of the projection $T^*\GL_{\bv_2}\to \mathfrak{gl}(\bv_2)^*$
and the projection $\mathfrak{gl}(\bv_2)^* \to \mathfrak h(\rho)^*$.

In the framework of Gan-Ginzburg~\cite[(1.2)]{MR1876934}, we choose $0$ as
an isotropic subspace $\mathfrak l$ of the $(-1)$-eigenspace of $\operatorname{ad}(H_0)$.
Then $\mathfrak m_{\mathfrak l}$, $\mathfrak n_{\mathfrak l}$ in \cite{MR1876934}
are our $\mathfrak h'(\rho)$, $\mathfrak h(\rho)$ respectively.
Then use $\overline{\mu}^{-1}(\Ad H(\rho)X_0)/H(\rho)\cong \overline{\mu}^{-1}(X_0)/\Stab(X_0)$
to recover the above description.

The $\GL(V_2)$-action on $\mathbb M_\tri$ corresponds to the descent of the right multiplication action
on $T^*\GL(V_2)$ to $\overline{\mu}^{-1}(X_0)/\Stab(X_0)$.
The $\GL(V_1)\times \GL(W)$-action on $\mathbb M_\tri$ corresponds to the 
left multiplication, centralizing $\Stab(X_0)$, on $T^*\GL(V_2)$.
\end{Remark}

\subsection{Symplectic structure}\label{subsec:symplectic}

We have a symplectic form on $\mathbb M_\tri$ given by
\begin{equation*}
  \omega = \begin{cases}
  \tr(dX\wedge du\, u^{-1} + X du\, u^{-1}\wedge du\, u^{-1}) & \text{when } \bv_1 \neq \bv_2, \\
  \tr(dX\wedge du\, u^{-1} + X du\, u^{-1}\wedge du\, u^{-1} + dI\wedge dJ) & \text{when } \bv_1 = \bv_2
  \end{cases}
\end{equation*}
in terms of the second description in \cref{thm:1}. See \cite[(2.8)]{MR1438643}. 
The moment map for $\GL(V_1)\times\GL(V_2)$-action is given by $(-B_1,B_2)$
by \cite[(2.11)]{MR1438643}.

When $\bv_1 = \bv_2$, the moment map for the $\GL(W)$-action is given by $JI$ in the description of \cref{thm:1},
which is equal to $b A^{-1} a$ in the original description.
When $\bv_1\neq \bv_2$, it is $\pm e_n$ in the description of \cref{thm:1},
as it is given, up to sign, by the composite of the inclusion of $\mathcal S$ into $\gl_{\bv_2}\cong\gl_{\bv_2}^*$ 
and the projection to $\gl(W)^*$ induced from the embedding $\GL(W)\ni h\mapsto \tilde{h}\in \GL_{\bv_2}$.
\begin{NB}
  This is a left multiplication, hence the moment map is just the projection to $\gl_{\bv_2}^*$.
\end{NB}%
There is no simple expression in terms of
the original description, but it can be given by the inverse map to \cref{thm:1}.

\subsection{Comparison with the composition}\label{subsec:composition}

Let us suppose $r = r_1 + r_2$ for $r_1, r_2\in\ZZ_{>0}$ and consider a decomposition
of $W$ into a direct sum $W_1\oplus W_2$ with $\dim W_i = r_i$ ($i=1,2$).
We also introduce an auxiliary vector space $V'$ of dimension $\bv' = \bv_1 + \frac{\bv_2 - \bv_1}r r_1
= \bv_2 - \frac{\bv_2-\bv_1}r r_2$. 
Note $\frac{\bv' - \bv_1}{r_1} = \frac{\bv_2 - \bv'}{r_2} = \frac{\bv_2 - \bv_1}r$.
We then consider the following \emph{composition} of two triangle parts:
\begin{equation}\label{eq:3}
  \begin{gathered}
  \mathbb M_{\tri}(V_1, V', W_1)\times \mathbb M_{\tri}(V', V_2, W_2) \tslash \GL(V'):
  \\
   \begin{tikzcd}[column sep=small,baseline=(current  bounding  box.center),
    every node/.style={circle, minimum size=13.5ex, inner sep=0pt}]
    \makebox[0pt]{\phantom{$V'$}}V_1
    \arrow[rr, "A_1"]
    \arrow[out=120,in=60,loop,looseness=3, "B_1"]
    \arrow[dr, "b_1"']
    &&
    \arrow[out=120,in=60,loop,looseness=3, "B'"]
    V'
    \arrow[dr, "b_2"']  \arrow[rr, "A_2"]
    &&
    \makebox[0pt]{\phantom{$V'$}}V_2
        \arrow[out=120,in=60,loop,looseness=3, "B_2"]
    \\
    &
    W_1 \arrow[ur, "a_1"']
    && 
    W_2 \arrow[ur, "a_2"']
    &
  \end{tikzcd}
  \end{gathered}
\end{equation}
Here we impose the algebraic equation and the open condition \eqref{S} for each triangle, and
take the symplectic quotient by $\GL(V')$ at the middle vertex.
Let us denote the resulting symplectic manifold by $\mathbb M_\tri'$.
We should have two linear maps at the middle vertex, $B'$ and another one coming from
the left and right triangles, but we impose the condition that they coincide, when we
take the symplectic quotient, i.e., by the moment map equation. Therefore we only introduce
one linear map $B'$.
Since the $\GL(V')$-action is free, the quotient is the set-theoretical quotient.
It has a residual $\GL(V_1)\times\GL(V_2)$-action.

We define a morphism $\mathbb M_\tri'\to\mathbb M_\tri$ by sending the above data
(modulo $\GL(V')$) to the data in $\mathbb M_\tri$ by the formula
\begin{equation}\label{eq:7}
  (A,B_1,B_2,a,b) \defeq \left(A_2 A_1, B_1, B_2, 
  \begin{bmatrix}
    A_2 a_1 & a_2
  \end{bmatrix}, 
  \begin{bmatrix}
    b_1 \\ b_2 A_1
  \end{bmatrix}
  \right).
\end{equation}
One can check that it is well-defined, and satisfies the algebraic equation~\eqref{eq:2}
\begin{NB}
  \begin{equation*}
    B_2 A - A B_1 + ab = B_2 A_2 A_1 - A_2 A_1 B_1 + A_2 a_1 b_1 + a_2 b_2 A_1
    = A_2 B' A_1 - A_2 B' A_1 = 0
  \end{equation*}
\end{NB}%
and the open condition \eqref{S} for $\mathbb M_\tri$. See the proof below.

\begin{Theorem}\label{thm:2}
The morphism $\mathbb M_\tri'\to\mathbb M_\tri$ is an isomorphism. It respects
the $\GL(V_1)\times\GL(V_2)$-action and the symplectic structures. It also respects
the $\GL(W_1)\times\GL(W_2)$-action, where it is the restriction of the $\GL(W)$-action
on $\mathbb M_\tri$.
\end{Theorem}

\begin{proof}
  Let us suppose $\bv_1 < \bv_2$. 
  We apply \cref{thm:1} twice to describe $\mathbb M'_\tri$ as 
  $\GL(V_2)\times\mathcal S'$, where $\mathcal S'$ is the space of matrices of the form
  \begin{equation*}
    X =
  \begin{tikzpicture}[baseline]
    \matrix (A) [matrix of math nodes,nodes in empty cells,
        right delimiter={)}, left delimiter={(} ]{
      &&&&&& g_1 &&&& g'_1 \\
      &\raisebox{0ex}[0ex][0ex]{\scalebox{1.5}{$X'$}} &&&{\text{\rm\Huge0}}&&&&{\text{\rm\Huge0}}&& \\
      &&&&&& g_{\bv_1} &&&& g'_{\bv_1} \\
      f_1&&f_{\bv_1} & 0&&0&e_1 &&&& g'_{\bv_1+1}\\
      &&& \id_{r_1}&&\raisebox{-1ex}[0ex][0ex]{\text{\rm\LARGE0}}& e_2 &&&& g'_{\bv_1+2}\\
      &{\text{\rm\Huge0}}&& &&& &&{\text{\rm\Huge0}}&& \\
      &&& \raisebox{1ex}[0ex][0ex]{\text{\rm\LARGE0}}&& \id_{r_1} & e_n &&&& g'_{\bv_1+n}\\
      f'_1&&f'_{\bv_1} &\phantom{.} f'_{\bv_1+1}&&& f'_{\bv_1+n}\phantom{x} & 0&&0& e'_1\\
      &&&&&& & \id_{r_2}&& \raisebox{-1ex}[0ex][0ex]{\text{\rm\LARGE0}} & e'_2 \\
      & {\text{\rm\Huge0}} &&& {\text{\rm\Huge0}} && & &&& \\
      &&&&&& & \raisebox{2ex}[0ex][0ex]{\text{\rm\LARGE0}} && \id_{r_2} & e'_n\\
    };
    \draw[thick,loosely dotted] (A-4-1)--(A-4-3);
    \draw[thick,loosely dotted] (A-4-4)--(A-4-6);
    \draw[thick,loosely dotted] (A-8-1)--(A-8-3);
    \draw[thick,loosely dotted] (A-8-4)--(A-8-7);
    \draw[thick,loosely dotted] (A-8-8)--(A-8-10);
    \draw[thick,loosely dotted] (A-1-7)--(A-3-7);
    \draw[thick,loosely dotted] (A-1-11)--(A-3-11);
    \draw[thick,loosely dotted] (A-5-4) -- (A-7-6);
    \draw[thick,loosely dotted] (A-5-7) -- (A-7-7);
    \draw[thick,loosely dotted] (A-5-11) -- (A-7-11);
    \draw[thick,loosely dotted] (A-9-8) -- (A-11-10);
    \draw[thick,loosely dotted] (A-9-11) -- (A-11-11);
    \draw[thick] ($(A-1-3.north)!0.5!(A-1-4.north)$) --
      ($(A-11-3.south)!0.5!(A-11-4.south)$);
    \draw[thick] ($(A-1-7.north)!0.5!(A-1-8.north)$) --
      ($(A-11-7.south)!0.5!(A-11-8.south)$);
    \draw[thick] ($(A-3-1.west)!0.5!(A-4-1.west)$) --
      ($(A-3-11.east)!0.5!(A-4-11.east)$);
    \draw[thick] ($(A-7-1.west)!0.5!(A-8-1.west)$) --
      ($(A-7-11.east)!0.5!(A-8-11.east)$);
    \end{tikzpicture}
  \end{equation*}
  where $n = \frac{\bv_2 - \bv_1}r = \frac{\bv'-\bv_1}{r_1} =\frac{\bv_2 - \bv'}{r_2}$.
  Indeed, the above matrix $X$ is obtained by conjugating $B_2$ by
  \setcounter{MaxMatrixCols}{50}
  \begin{equation*}
    u' =
    \begin{bmatrix}
      -A_2 A_1 &\rvline & A_2 a_1 & A_2 (-B' a_1) & \cdots & A_2 (-B')^{n-1} a_1
      &\rvline& a_2 & - B_2 a_2 & \cdots & (-B_2)^{n-1}a_2  
    \end{bmatrix}^{-1}.
  \end{equation*}

  According to \cref{rem:slice}, we consider both $\mathbb M_\tri$ and $\mathbb M_\tri'$ as the symplectic quotient of
  $T^*\GL(V_2)$ by $H(\rho)$, the unipotent subgroup associated with an $\algsl_2$-triple $(X_0,Y_0,H_0)$ for the nilpotent element $X_0$ of type $(n^r 1^{\bv_1})$.
  We will show that the morphism $\mathbb M_\tri'\to\mathbb M_\tri$ is the identity map
  on the common reduction $\overline{\mu}^{-1}(X_0)/\Stab(X_0)$.
  Here $X_0$ is obtained from $X$ by setting $X' = 0$, $g_i = 0$, $g'_i = 0$, $f_i = 0$, $f'_i = 0$, $e_i = 0$, $e'_i = 0$ in the above matrix.
  It is different from one obtained by setting $X' = 0$, $g_i = 0$, $f_i = 0$, $e_i = 0$ in \eqref{eq:4}.
  But they are conjugate by a permutation matrix in $\GL(V_2)$, so it does not matter.
  We change our choice of $H_0$ accordingly.
  Indeed, if we replace $u$ in \eqref{eq:5} by
  \begin{equation*}
    u =
    \begin{bmatrix}
    -A_2 A_1 &\rvline & A_2a_1 & -B_2A_2 a_1 & \cdots & (-B_2)^{n-1} A_2 a_1
    &\rvline& a_2 & - B_2 a_2 & \cdots & (-B_2)^{n-1}a_2
    \end{bmatrix}^{-1}
  \end{equation*}
  according to the decomposition $a = 
  \begin{bmatrix}
    A_2 a_1 & a_2
  \end{bmatrix}$,
  the resulting matrix $X$ is of the above form, except the (2,3)-block,
  containing $f'_{\bv_1+1}$, \dots, $f'_{\bv_1+n}$, is of the form
  \begin{equation*}
    \begin{tikzpicture}[baseline]
      \matrix (A) [matrix of math nodes,nodes in empty cells,
        right delimiter={]}, left delimiter={[} ]{
          && * \\
          \raisebox{-1.5ex}[0ex][0ex]{\text{\rm\Huge0}}&&\\
          && *\\
        };
      \draw[thick,loosely dotted] (A-1-3)--(A-3-3); 
    \end{tikzpicture}.
  \end{equation*}

  The defining equation \eqref{eq:2} implies
  \begin{equation*}
    A_2 (-B')^k  = (-B_2)^k A_2 - \sum_{l=0}^{k-1} (-B_2)^l a_2 b_2 (-B')^{k-l-1}
  \end{equation*}
  for $k = 1,\dots, n-1$. Now two matrices $u$, $u'$ differ by a matrix in $\Stab(X_0)$,
  the assertion follows.

  The argument for $\bv_1 > \bv_2$ goes exactly the same way. Note that we
  can use \eqref{eq:6} instead of \eqref{eq:4} as well in the above argument.
  Therefore we do not use $u''$ in the inverse map in the case $\bv_1 > \bv_2$ in
  \cref{thm:1}(3).
  
  We omit the argument for $\bv_1 = \bv_2$ since it is much simpler.
\end{proof}

By a successive application of the above theorem, we obtain an isomorphism
between $\mathbb M_\tri$ and the composition of $r$ triangle parts:
\begin{equation}\label{eq:10}
  \begin{tikzcd}[column sep=small,baseline=(current  bounding  box.center),
    every node/.style={circle, minimum size=13.5ex, inner sep=0pt}]
    \makebox[0pt]{\phantom{$V_1^{(2)}$}}V_1
    \arrow[rr]
    \arrow[out=120,in=60,loop,looseness=3]
    \arrow[dr]
    &&
    \arrow[out=120,in=60,loop,looseness=3]
    V_1^{(2)}
    \arrow[dr]  
    &
    \arrow[rr,yshift=-3ex,no head,very thick,dotted]
    && {\phantom{\CC}}
    & V_1^{(r)}
    \arrow[out=120,in=60,loop,looseness=3]  \arrow[rr]
    \arrow[dr] & & 
    \makebox[0pt]{\phantom{$V_1^{(r)}$}}V_2
        \arrow[out=120,in=60,loop,looseness=3]
    \\
    &
    \CC \arrow[ur]
    && {\phantom{\CC}} && {\phantom{\CC}} \arrow[ur] &&
    \CC \arrow[ur]
  \end{tikzcd},
\end{equation}
where auxiliary vector spaces $V_1^{(2)}$, $\dots$, $V_1^{(r)}$ have dimensions $\bv_1 + \frac{\bv_2 - \bv_1}r$, $\dots$, $\bv_1 + (r-1)\frac{\bv_2 - \bv_1}r$ respectively.
%
%
Here the composition means the symplectic quotient of the product of $r$ triangle parts as above by
the action of $\GL(V_1^{(2)})\times\cdots\times\GL(V_1^{(r)})$.
One can check that the action is free and the quotient is smooth.
Let us denote the resulting symplectic manifold by $\mathbb M_\tri'$.
It has a residual $\GL(V_1)\times\GL(V_2)$-action.

\begin{Example}
  Consider Example~\ref{ex:cotangent}. Hence $\dim V_1 = 0$, $\dim V_2 = r$. We choose auxiliary vector spaces $V_1^{(2)}$, $\dots$, $V_1^{(r)}$ with dimensions $\dim V_1^{(2)} = 1$, $\dim V_1^{(3)} = 2$, \dots,
  $\dim  V_1^{(r)} = r-1$. Then triangle parts are $T^*\GL(1)$, $T^*\GL(2)$, \dots, $T^*\GL_r$ with $\{1\}\times \GL(1)$, $\GL(1)\times \GL(2)$,
  \dots, $\GL_{r-1}\times \GL_r$-actions respectively. The composition is the symplectic quotient of $T^*\GL(1)\times\cdots\times T^*\GL_r$ by the action of $\GL(1)\times\cdots\times \GL(r-1)$. It is isomorphic to $T^*\GL_r$ with $\{1\}\times \GL_r$-action.
\end{Example}

Therefore, the higher rank triangle part does \emph{not} give a new symplectic manifold, but it has an apparent
$\GL(W)$-action, while the composition has seemingly only $(\CC^*)^r$-action.

\begin{NB}
Suppose $\bv_1 \neq \bv_2$. Then $\mathbb M_\tri'$ is isomorphic to $\GL(\max(\bv_1,\bv_2))\times\mathcal S'$, where $\mathcal S'$ is the space of matrices of the form
\setcounter{MaxMatrixCols}{50}
\begin{equation*}
X = \begin{pmatrix}
    &&&\rvline&
    &&& * &\rvline &&&& * &\rvline &&&&& * & \rvline & \\
    &\raisebox{0ex}[0ex][0ex]{\scalebox{1.5}{$*$}} &&\rvline&
    &{\text{\rm\Huge0}}&& \vdots &\rvline &&{\text{\rm\Huge0}}&& \vdots &\rvline &&&{\text{\rm\Huge0}}&& \vdots & 
    \rvline & {\text{\Huge$\cdots$}} \\
    &&&\rvline&&&& * &\rvline &&&& * &\rvline &&&&& * & \rvline &
    \\
    \cline{1-20}
    *&\cdots&*&\rvline&
    0 & \cdots & 0 & * & \rvline &&&& * & \rvline &
    &&&& * & \rvline &\\
    &&&\rvline&
    1 && \raisebox{-1ex}[0ex][0ex]{\text{\rm\LARGE0}} & * & \rvline
    &&&& * &\rvline &
    &&&& * &\rvline & 
    \\
    &{\text{\rm\Huge0}}&&\rvline&
    & \ddots && \vdots & \rvline &&\raisebox{1ex}[0ex][0ex]{\text{\rm\Huge0}}
    && \vdots & \rvline &
    &&\raisebox{1ex}[0ex][0ex]{\text{\rm\Huge0}}
    && \vdots & \rvline &
    \raisebox{1ex}[0ex][0ex]{\text{\Huge$\cdots$}} \\
    &&&\rvline&
    \raisebox{1ex}[0ex][0ex]{\text{\rm\LARGE0}} && 1 & * & \rvline
    &&&& * & \rvline &&&&& * & \rvline &
    \\
    \cline{1-20}
    *&\cdots&*&\rvline&
    * & \cdots & * & * & \rvline &
    0 & \cdots & 0 & * & \rvline &
    &&&& * & \rvline &
    \\
    &&&\rvline&
    &&&& \rvline &
    1 && \raisebox{-1ex}[0ex][0ex]{\text{\rm\LARGE0}} & * & \rvline &
    &&&& * &\rvline &
    \\
    &{\text{\rm\Huge0}}&&\rvline&
    &&
    && \rvline &
    & \ddots && \vdots & \rvline &
    && \raisebox{1ex}[0ex][0ex]{\text{\rm\Huge0}} && \vdots & \rvline &
    \raisebox{1ex}[0ex][0ex]{\text{\Huge$\cdots$}}
    \\
    &&&\rvline&
    & \raisebox{2ex}[0ex][0ex]{\text{\rm\Huge0}} &&& \rvline &
    \raisebox{1ex}[0ex][0ex]{\text{\rm\LARGE0}} && 1 & * & \rvline
    &&&&& * & \rvline & \\
    \cline{1-20}
    *&\cdots&*&\rvline&
    * & \cdots & * & * & \rvline &
    * & \cdots & * & * & \rvline &&&&&&& \\
    &&&\rvline&
    &&&& \rvline &
    &&&& \rvline & && \multirow{2}{*}{$\Huge\ddots$}
    &&&&& \\
    &{\text{\rm\Huge0}}&&\rvline&
    &&&& \rvline &
    &&&& \rvline & &&&&&&& \\
    &&&\rvline&
    & \raisebox{2ex}[0ex][0ex]{\text{\rm\Huge0}} &&& \rvline &
    & \raisebox{2ex}[0ex][0ex]{\text{\rm\Huge0}} &&& \rvline & &&&&&&& \\
    \cline{1-15}
    & \multirow{2}{*}{$\Huge\vdots$} &&\rvline&
    & \multirow{2}{*}{$\Huge\vdots$} &&& \rvline && \multirow{2}{*}{$\Huge\vdots$} &&& \rvline \\
    &&&\rvline&
    &&&&\rvline &&&&& \rvline
    \end{pmatrix}
\end{equation*}
where rows and columns are divided as $\min(\bv_1,\bv_2) + \underbrace{n + \dots + n}_{\text{$r$ times}}$.
This follows from the multiple application of \cref{thm:1}(2,3).
This is $\GL(\max(\bv_1,\bv_2))$ times a normal slice to the nilpotent orbit of type $(n^r1^{\min(\bv_1,\bv_2)})$.
\end{NB}%

\subsection{Scaling \texorpdfstring{$\CC^\times$}{C*}-action}\label{subsec:scaling}

Following \cite[\S6.9.3]{2016arXiv160602002N}, we define a $\CC^\times$-action on $\mathbb M_\tri$ by
\begin{equation*}
   q\cdot (A,B_1,B_2,a,b) =
   (A, q^2 B_1, q^2 B_2, q^{1+\frac{\bv_1-\bv_2}r} a,
   q^{1-\frac{\bv_1-\bv_2}r} b).
\end{equation*}
This action is called the \emph{scaling} $\CC^\times$-action.
It is compatible with the isomorphism in \cref{thm:2}.

In the description of \cref{thm:1}(2),(3), it is given by
\begin{equation*}
  u \mapsto d(q) u, \quad X \mapsto q^2 d(q) X d(q)^{-1} \quad\text{with }
  d(q) = 
  \begin{tikzpicture}[baseline]
    \matrix (A) [matrix of math nodes,nodes in empty cells,
        right delimiter={)}, left delimiter={(} ]{
        \scriptstyle{\id_{\min(\bv_1,\bv_2)}} & \phantom{x} && {\text{\rm\LARGE0}} & \phantom{x}\\
        & \phantom{x}\scriptstyle{q^{n-1}\id_r} &&& \raisebox{-3ex}[0ex][0ex]{\text{\rm\LARGE0}} \\
        &&\scriptstyle{q^{n-3}\id_r}&& \\
        \phantom{x} &&&& \\
        \raisebox{3ex}[0ex][0ex]{\text{\rm\LARGE0}} & \raisebox{1ex}[0ex][0ex]{\text{\rm\LARGE0}}
        &
        && \scriptstyle{q^{1-n}\id_r} \\
      };
      \draw[thick,loosely dotted] (A-3-3)--(A-5-5); 
      \draw[thick] ($(A-1-1.north)!0.5!(A-1-2.north)$) --
        ($(A-5-1.south)!0.5!(A-5-2.south)$);
      \draw[thick] (A-1-1.south west) --
        (A-1-1.south west -| A-1-5.south east);
  \end{tikzpicture}
\end{equation*}
It is now clear that the scaling $\CC^\times$-action scales the symplectic form by $q^2$.

\subsection{Symmetry}

\begin{Proposition}[cf.~\protect{\cite[Cor.~3.5]{2016arXiv160602002N}}]\label{prop:symmetry}
  There is a $\GL(V_1)\times\GL(V_2)$-equivariant isomorphism
  ${\mathbb M}_\tri(V_1,V_2,W)\xrightarrow{\cong}{\mathbb M}_\tri(V_2,V_1,W)$ sending
  $B_1$, $B_2$ to $-B_1$, $-B_2$. The isomorphism is explicit, and is given 
  during the proof. It respects $\GL(W)$ and the scaling $\CC^\times$-action and the symplectic structure.
\end{Proposition}

\begin{proof}
Suppose $\bv_1 = \bv_2$.
We define $(A,B_1,B_2,a,b)\mapsto (A',-B_2,-B_1,a',b')$ by
\begin{equation*}
  A' = A^{-1}, \quad a' = A^{-1}a, \quad b' = bA^{-1}.
\end{equation*}
\begin{NB}
  $(-B_1)A' - A'(-B_2) + a'b' = -B_1 A^{-1} + A^{-1} B_2 + A^{-1}ab A^{-1}
  = A^{-1}(B_2 A - A B_1 + ab) A^{-1}$.
\end{NB}%

If $\bv_1 \neq \bv_2$, both of ${\mathbb M}_\tri$ are isomorphic to the same
variety by \cref{thm:1}(2),(3). Moreover $B_1$, $B_2$ change their sign
by explicit formulas of $B_1$, $B_2$ in \cref{thm:1}(2),(3).

Let us give the isomorphism concretely by looking at the proof of
\cref{thm:1}.

Take $(A,B_1,B_2,a,b)\in{\mathbb M}_\tri(V_1,V_2,W)$ and consider the
corresponding $(A',-B_2,-B_1,a',b')$.
Suppose $\bv_1 < \bv_2$. Then $A'$, $a'$, $b'$ are given by the formula
\begin{gather*}
  \begin{bmatrix}
    A' \\ b'
  \end{bmatrix}
  \begin{bmatrix}
    -A & a & -B_2 a & \cdots & (-B_2)^{n-1}a
  \end{bmatrix}
  =
  \begin{bmatrix}
    \id_{\bv_1} & 0 & \cdots & 0 & 0 \\
    0   & 0 & \cdots & 0 & \id_r
  \end{bmatrix},
  \\
  a' = A'(-B_2)^{n}a.
\end{gather*}
\begin{NB}
  In fact, we have
  \begin{equation*}
    \begin{split}
      & \left((-B_1)A' - A'(-B_2) + a'b'\right) A
      = B_1 + A' B_2 A = B_1 + A' (AB_1 - ab) = B_1 - B_1 = 0,\\
      & \left((-B_1)A' - A'(-B_2) + a'b'\right) a = \dots
      = \left((-B_1)A' - A'(-B_2) + a'b'\right) (-B_2)^{n-2}a = 0,\\
      & \left((-B_1)A' - A'(-B_2) + a'b'\right) (-B_2)^{n-1}a
      = - A'(-B_2)^{n}a + a'b'(-B_2)^{n-1}a = -a'a + a'a = 0.
    \end{split}
  \end{equation*}
\end{NB}%

Next suppose $\bv_1 > \bv_2$. We similarly have
\begin{equation*}
  \begin{bmatrix}
    A \\ b B_1^{n - 1} \\ \vdots \\ bB_1 \\ b 
  \end{bmatrix}
  \begin{bmatrix}
    -A' & a'
  \end{bmatrix}
  =
  \begin{bmatrix}
    \id_{\bv_2} & 0 \\ 0 & \id_r \\ 0 & 0 \\ \vdots & \vdots \\ 0 & 0
  \end{bmatrix},
  \quad b' = b B_1^{n}A'.
\end{equation*}
The last assertion is clear from the above construction of the isomorphism.
\end{proof}

\subsection{Shift}\label{subsec:shift}

Note that $\CC$ acts on $\mathbb M_\tri$ by $(B_1,B_2)\mapsto (B_1+\zeta,B_2+\zeta)$ for $\zeta\in\CC$,
and $A$, $a$, $b$ are unchanged. The algebraic equation \eqref{eq:2} is preserved, and the condition \eqref{S} is
also preserved. Therefore we have a $\CC$-action on $\mathbb M_\tri$. The moment map $(-B_1,B_2)$ is shifted
as $(-B_1-\zeta \id_{V_1}, B_2+\zeta \id_{V_2})$. See \cite[\S{}3.1.4]{2016arXiv160602002N}.

The moment map of the $\GL(W)$-action is identified with the component $e_n$ of $X$ up to sign under \cref{thm:1}(2),(3) when $\bv_1\neq\bv_2$.
The component $e_n$ is shifted to $e_n - n\zeta\id_r$ if $\bv_1 < \bv_2$, and to $e_n + n\zeta\id_r$ if $\bv_1 > \bv_2$, as
$B_2 = -u^{-1}Xu$ in (2) and $B_1 = u^{-1}Xu$ in (3).
The moment map is preserved when $\bv_1 = \bv_2$.

\section{Based maps to partial flag varieties}\label{sec:maps}

This section is a detour to explain the motivation of the condition \eqref{S} for higher rank triangle parts.
We will see that \eqref{S} is stronger than naive conditions \eqref{S1},\eqref{S2} in general.

\begin{Example}
Let us start with the following example, originally due to Dancer \cite[Def.~3.1]{MR1315458}.
Consider $\mathbb M_\tri(0,\CC^2,\CC)\times \mathbb M_\tri(\CC^2,0,\CC^2)\tslash \GL(2)$:
\begin{equation}\label{eq:13}
  \begin{tikzcd}[column sep=small,baseline=(current  bounding  box.center),
    every node/.style={circle, minimum size=13.5ex, inner sep=0pt}]
    & \CC^2 \arrow[out=120,in=60,loop,looseness=3,"B"]
    \arrow[dr,"b"]
    &
    \\
    \CC \arrow[ur,"a"] &&
    \CC^2
  \end{tikzcd}
\end{equation}
where we impose the condition \eqref{S2} for the left triangle (i.e., for $B$, $a$)
and the condition \eqref{S} for the right higher rank triangle (i.e., for $B$, $b$).
As in \cref{ex:cotangent}, \eqref{S} for the right triangle means $b$ is an isomorphism, and it gives $T^*\GL(2)$.
Therefore the symplectic reduction by $\GL(2)$ is isomorphic to the space, which we do not take quotient and forgetting $b$, 
i.e., the space of $(B,a)$ satisfying \eqref{S2}.
(Dancer used $w$ instead of $a$.)
Based on the argument originally due to Donaldson, Dancer showed that the space above is
isomorphic to the moduli space of solutions of Nahm's equations on the interval $(0,3]$ with simple
poles at $t=0$ of residue given by the Pauli matrices and regular at $t=3$ \cite[Th.~2.7, Th.~3.2]{MR1315458}.
(This result gives a motivation of our definition, but not necessary for the rest of the paper.)
Furthermore, the space is isomorphic to the space of
based maps from $\mathbb P^1$ to $\mathbb P^2$ of degree $2$, whose image does not lie in a $\mathbb P^1$.
The isomorphism is given by defining a map $[1: f_1(z): f_2(z)]$ by
$\begin{bmatrix}
f_1(z) \\ f_2(z)
\end{bmatrix} = b(z - B)^{-1} a
$. See \cite[Th.~3.4]{MR1315458}.

By \cref{thm:2}, we can identify the above space with
\begin{equation}\label{eq:14}
  \begin{tikzcd}[column sep=small,baseline=(current  bounding  box.center),
    every node/.style={circle, minimum size=13.5ex, inner sep=0pt}]
    & \CC^2 \arrow[out=120,in=60,loop,looseness=3,"B"]
    \arrow[dr,"b_1"]
    \arrow[rr,"A"]
    &&
    \makebox[0pt]{\phantom{$\CC^2$}}\CC 
    \arrow[out=120,in=60,loop,looseness=3,"B_2"]
    \arrow[dr,"b_2"] 
    &
    \\
    \CC \arrow[ur,"a"] &&
    \CC \arrow[ur,"a_2"] &&
    \CC
  \end{tikzcd}
\end{equation}
where we impose the algebraic equation and conditions \eqref{S1}, \eqref{S2} for each triangle.
Indeed, the isomorphism is given by defining the previous $b$ as $\begin{bmatrix}
  b_1 \\ b_2 A
\end{bmatrix}$ and keeping $B$, $a$ the same.
The space of based maps from $\mathbb P^1$ to $\mathbb P^2$ of degree $2$ is 
given by the space \eqref{eq:13} with the conditions \eqref{S1}, \eqref{S2} for the left and right triangles, but without the condition \eqref{S} for the right triangle.
(This result will be recalled below.)
It is the union of the above space with \eqref{S} (= \eqref{eq:14}) and the complement, that is the space of based maps, whose image lies in a $\mathbb P^1$.
If the image $\mathbb P^1$ is the standard one $[*:*:0]$, the latter space is described as
\begin{equation*}
  \begin{tikzcd}[column sep=small,baseline=(current  bounding  box.center),
    every node/.style={circle, minimum size=13.5ex, inner sep=0pt}]
    & \CC^2 \arrow[out=120,in=60,loop,looseness=3,"B"]
    \arrow[dr,"b_1"]
    \arrow[rr,"A"]
    &&
     \makebox[0pt]{\phantom{$\CC^2$}}0
    \arrow[out=120,in=60,loop,looseness=3,"B_2"]
    \arrow[dr,"b_2"] 
    &
    \\
    \CC \arrow[ur,"a"] &&
    \CC \arrow[ur,"a_2"] &&
    \CC
  \end{tikzcd}
\end{equation*}
where we impose the same conditions as above, but use a different dimension vector space.
The space of based maps from $\mathbb P^1$ to $\mathbb P^2$ of degree $2$, whose image \emph{lie} in a $\mathbb P^1$,
is a fiber bundle over $\mathbb P^1$, where the fiber is the above space.
\end{Example}

Thus \eqref{S} is stronger than \eqref{S1},\eqref{S2} in general.
This example can be generalized to more general cases.

Let us consider the composition of higher rank triangles:
\begin{equation*}
  \begin{tikzcd}[column sep=small,baseline=(current  bounding  box.center),
    every node/.style={circle, minimum size=13.5ex, inner sep=0pt}]
    &
    \makebox[0pt]{\phantom{$V_{n-1}$}}V_1
    \arrow[rr,"A_1"]
    \arrow[out=120,in=60,loop,looseness=3,"B_1"]
    \arrow[dr,"b_1"']
    &&
    \arrow[out=120,in=60,loop,looseness=3,"B_2"]
    V_2
    \arrow[dr,"b_2"']  
    &
    \arrow[rr,yshift=-3ex,no head,very thick,dotted]
    && {\phantom{\CC}}
    & V_{n-2}
    \arrow[out=120,in=60,loop,looseness=3,"B_{n-2}"]  \arrow[rr,"A_{n-2}"]
    \arrow[dr,"b_{n-2}"] 
    && 
    V_{n-1}
    \arrow[out=120,in=60,loop,looseness=3,"B_{n-1}"]
    \arrow[dr,"b_{n-1}"]
    &
    \phantom{x}
    \\
    W_1 \arrow[ur,"a_1"']
    &&
    W_2 \arrow[ur,"a_2"']
    && {\phantom{\CC}} && {\phantom{\CC}} \arrow[ur,"a_{n-2}"'] &&
    W_{n-1} \arrow[ur,"a_{n-1}"']
    && 
    W_n
  \end{tikzcd}
\end{equation*}
Here we do not impose the condition on dimensions of vector spaces. We impose the algebraic defining
equation~\eqref{eq:2}, i.e., $B_{i+1} A_i - A_i B_i + a_{i+1} b_i = 0$ for $i=0,\dots, n-1$, where
we set $A_0 = 0$, $B_0 = 0$, $b_0 = 0$, $a_n = 0$, $A_{n-1} = 0$, $B_n = 0$ for convenience.
This is nothing but a handsaw quiver variety introduced in \cite{fra}. See also \cite{handsaw}.

We impose the conditions \eqref{S1},\eqref{S2} for each triangle including the leftmost and rightmost ones, with
the further convention $V_0 = 0$, $V_n = 0$.
Thanks to $\eqref{S1}\Longleftrightarrow\eqref{S1'}$, $\eqref{S2}\Longleftrightarrow\eqref{S2'}$
(and obvious constraint $\dim S_n = 0$, $\codim T_0 = 0$), we impose equivalently the following conditions:
\begin{align}
  & \begin{aligned}
  & \text{If a collection of subspaces } S_0, S_1, \dots, S_n
  \text{ of } V_0, V_1, \dots, V_n \text{ satisfies } \\
  & B_i(S_i) \subset S_i,A_i(S_i) \subset S_{i+1},
  S_i\subset\Ker b_i,
  \text{then }
    S_i = 0 \text{ for all $i$},
  \end{aligned}
  \tag{HS1} \label{HS1}\\
  & 
  \begin{aligned}
    & \text{If a collection of subspaces } T_0, T_1, \dots, T_n
    \text{ of } V_0, V_1, \dots, V_n \text{ satisfies }\\
  & B_i(T_i)\subset T_i,A_i(T_i)\subset T_{i+1},
   T_i \supset \Ima a_i, 
    \text{then }
    T_i = V_i \text{ for all $i$}.
  \end{aligned}
    \tag{HS2}\label{HS2}
\end{align}

If we impose both \eqref{HS1} and \eqref{HS2}, the corresponding moduli space is
isomorphic to the space of based maps from $\mathbb P^1$ to a partial flag variety of type $\mathrm{A}$,
where the type of the partial flag variety is given by $(\dim W_1,\dots,\dim W_n)$.
Pulling back tautological bundles on the partial flag variety by maps, we can identify
the space of based maps with the moduli space of flags
\begin{equation*}
  0 = E_0 \subset E_1 \subset \cdots \subset E_{n-1} \subset E_n = W\otimes\cO_{\mathbb P^1}
\end{equation*}
of locally free sheaves on $\mathbb P^1$ such that 
$E_i$ is a subbundle of $E_{i+1}$,
$\operatorname{rank} E_i = \sum_{j\le i}\dim W_j$ and $\langle c_1(E_i), [\mathbb P^1]\rangle = -\dim V_i$ for $i=1,\dots, n$,
and are equal to 
$W_\bullet = (0\subset W_1\subset W_1\oplus W_2\subset \cdots \subset
W_1\oplus\cdots\oplus W_{n-1} \subset W)$ at $z=\infty\in\mathbb P^1$.
Here $W = W_1\oplus\cdots\oplus W_n$.
%
If we only impose the condition \eqref{HS2}, the corresponding moduli space is isomorphic to
a parabolic Laumon space, i.e., we only require $E_i$ is a subsheaf of $E_{i+1}$,
not necessarily a subbundle.
It gives a certain partial compactification of the space of based maps from $\mathbb P^1$ to
a partial flag variety of type $\mathrm{A}$. See \cite{fra} and \cite{handsaw}.
We are interested in the first case, and denote the moduli space by
$\mathscr Q_0^\reg(\bv_\bullet,\bw_\bullet)$, following \cite[Def.~2.2]{handsaw}.
Here $\bv_\bullet = (\bv_1,\dots, \bv_{n-1})$, $\bw_\bullet = (\bw_1,\dots, \bw_n)$ are the dimension vectors.

By \cite[\S3]{handsaw}, $E_i$ is defined as $\Ker\alpha_i$, where $\alpha_i
\colon (\bigoplus_{j\le i} W_j\oplus V_i)\otimes\shfO_{\mathbb P^1}
\to V_i\otimes\shfO_{\mathbb P^1}(1)$ is
\begin{equation*}
  \alpha_i = \begin{bmatrix}
    A_{i-1}\cdots A_1 a_1 & A_{i-1}\cdots A_2 a_2 & \cdots & a_i &
    B_i - z 
  \end{bmatrix}.
\end{equation*}
The inclusion is induced by $\beta_i\colon
(\bigoplus_{j\le i} W_j\oplus V_i)\otimes\shfO_{\mathbb P^1}
\to (\bigoplus_{j\le i+1} W_j\oplus V_{i+1})\otimes\shfO_{\mathbb P^1}$ given by
\begin{equation*}
  \beta_i = \bigoplus_{j\le i}\id_{W_j}\oplus
  \begin{bmatrix}
    b_i \\ A_i
  \end{bmatrix}.
\end{equation*}
Indeed, we have $\alpha_{i+1}\beta_i = A_i\alpha_i$ by the defining equation \eqref{eq:2}, hence $\beta_i$ induces a morphism $E_i\to E_{i+1}$.
\begin{NB}
  \begin{equation*}
  \alpha_{i+1}\beta_i =
  \begin{bmatrix}
    A_i\cdots A_1 a_1 & \cdots & A_i a_i & a_i b_i + (B_{i+1}-z)A_i
  \end{bmatrix}
  = \begin{bmatrix}
    A_i A_{i-1}\cdots A_1 a_1 & \cdots & A_ia_i & - A_i z
    + A_i B_{i} 
  \end{bmatrix}
  = A_i\alpha_i.
  \end{equation*}
\end{NB}%

We decompose $W_i$ as $W_i'\oplus W_i''$ and replace the triangle part containing $W_i$ by the composite of two triangle parts as before:
\begin{equation}\label{eq:8}
  \begin{tikzcd}[column sep=small,baseline=(current  bounding  box.center),
    every node/.style={circle, minimum size=13.5ex, inner sep=0pt}]
    \arrow[rr,yshift=-3ex,no head,very thick,dotted]
    &&
    V_{i-1}
    \arrow[rr,"A_i'"]
    \arrow[out=120,in=60,loop,looseness=3, "B_{i-1}"]
    \arrow[dr, "b_{i-1}'"']
    &&
    \arrow[out=120,in=60,loop,looseness=3, "B'"]
    V'
    \arrow[dr,"b_{i-1}''"']  \arrow[rr,"A_i''"]
    &&
    V_{i}
    \arrow[out=120,in=60,loop,looseness=3, "B_i"]  
    \arrow[rr,yshift=-3ex,no head,very thick,dotted]
    &&
    \phantom{x}
    \\
    &&&
    W_i' \arrow[ur,"a_i'"']
    &&
    W_i'' \arrow[ur,"a_i''"']
    &&&
  \end{tikzcd}
\end{equation}
Here we do not impose the condition on dimensions of vector spaces, but we impose the algebraic defining equation~\eqref{eq:2} for each triangle part.
We define new linear data by \eqref{eq:7} as before, i.e.,
\begin{equation}\label{eq:9}
  A_i = A_i'' A_i',\quad 
  a_i = \begin{bmatrix}
    A_i'' a_i' & a_i ''
  \end{bmatrix}, \quad
  b_{i-1} = \begin{bmatrix} b_{i-1}' \\ b_{i-1}'' A_i'\end{bmatrix}
\end{equation}
while we keep $B_{i-1}$, $B_i$.

\begin{Lemma}
  Suppose that two triangles in \eqref{eq:8} satisfy the condition \eqref{S1} \textup(respectively \eqref{S2}\textup).
  Then their composition \eqref{eq:9} also satisfies the condition \eqref{S1} \textup(respectively \eqref{S2}\textup) as well.
\end{Lemma}

\begin{proof}
  %
  Let us suppose that there is a subspace $S_1\subset V_{i-1}$ such that $B_{i-1}(S_1)\subset S_1$, $A_i(S_1) = 0 = b_{i-1}(S_1)$.
  We define a subspace of $V'$ by $S_2 = A_i'(S_1)$. Then $A_i''(S_2) = A_i(S_1) = 0$, $b_{i-1}''(S_2) \subset b_{i-1}(S_1) = 0$, and
  $B'(S_2) = B' A_i'(S_1) = (A_i' B_{i-1} + a_i' b_{i-1}')(S_1) \subset S_2$. The condition \eqref{S1} for the right
  triangle implies $S_2 = 0$. Now we use \eqref{S1} for the left triangle to conclude $S_1 = 0$. Thus \eqref{S1} for
  the composition is satisfied.

  Let us suppose that there is a subspace $T_2\subset V_i$ such that $B_i(T_2)\subset T_2$, 
  $\operatorname{Im} A_i + \operatorname{Im} a_i \subset T_2$. We define a subspace of $V'$ by
  $T' = A_i^{\prime\prime-1}(T_2)$. Then $A_i''(\Ima A_i') \subset T_2$ implies $\Ima A_i'\subset T'$. Similarly,
  $A_i''(\Ima a_i') \subset T_2$ implies $\Ima a_i' \subset T'$. We also have
  $A_i'' B'(v) = (B_i A_i'' + a_i'' b_{i-1}'')(v)\in T_2$ for $v\in T'$. Thus $B'(T')\subset T'$.
  The condition \eqref{S2} for the left triangle implies $T' = V'$. Now we have $\Ima A_i'' \subset T_2$, hence
  the condition \eqref{S2} for the right triangle implies $T_2 = V_2$. Thus \eqref{S2} for the composition is satisfied.
\end{proof}

We thus have a well-defined morphism from the moduli space $\lsp{\prime}{\mathscr Q}_0^\reg(\bv_\bullet',\bw_\bullet')$
defined for \eqref{eq:8} to the original space $\mathscr Q_0^\reg(\bv_\bullet,\bw_\bullet)$ defined for \eqref{eq:9}.
Here $\bv_\bullet'$, $\bw_\bullet'$ are the dimension vectors obtained from $\bv_\bullet$, $\bw_\bullet$
by adding $\dim V'$, and replacing $\dim W_i$ by $\dim W_i'$, $\dim W_i''$ respectively.
In terms of moduli spaces of flags of locally free sheaves on $\mathbb P^1$, it is given by
\begin{equation*}
  \left(\cdots \subset E_{i-1} \subset E' \subset E_i \subset \cdots\right)
  \mapsto
  \left(\cdots \subset E_{i-1} \subset E_i \subset \cdots\right),
\end{equation*}
by forgetting $E'$. Indeed, $\alpha_j$ for the composition is the same as $\alpha_j$ for \eqref{eq:8} including
the case $j=i$. We have one more $\alpha'$ given by
\begin{equation*}
  \alpha' = \begin{bmatrix}
    A_i' A_{i-1}\cdots A_1 a_1 & \cdots & A_i'a_{i-1} &
    a'_i & B' - z 
  \end{bmatrix},
\end{equation*}
which gives $E' = \Ker\alpha'$.
We have $\beta_{i-1}'$, $\beta_{i-1}''$ for \eqref{eq:8} given by
\begin{equation*}
  \beta_{i-1}' = \bigoplus_{j\le i-1}\id_{W_j} 
  \oplus\begin{bmatrix}
    b_{i-1}' \\ A_i'
  \end{bmatrix},\quad
    \beta_{i-1}'' = \bigoplus_{j\le i-1}\id_{W_j} \oplus\id_{W_i'}
  \oplus\begin{bmatrix}
    b_{i-1}'' \\ A_i''
  \end{bmatrix},
\end{equation*}
which induce $E_{i-1} \subset E'\subset E_i$. Since
$\beta_{i-1}'' \beta_{i-1}' = \beta_{i-1}$ defined for \eqref{eq:9},
\begin{NB}
  See the formula for $b_{i-1}$.
\end{NB}%
the inclusion $E_{i-1}\subset E_i$ is the same as the composition of two inclusions.

By a successive application of the above construction with a choice of
decomposition of each $W_i$ into one-dimensional subspaces,
we have a morphism $\Pi$ from the space with
all framing vector spaces decomposed into one-dimensional ones, i.e., the space of based maps from $\mathbb P^1$ to the full flag variety, 
to the original space $\mathscr Q_0^\reg(\bv_\bullet,\bw_\bullet)$.
Let us index intermediate vector spaces as $V_i^{(j)}$ for $j=2,\dots, r=\dim W_i$ as in \eqref{eq:10}.
We also set $V_i^{(1)} = V_{i-1}$, $V_i^{(\dim W_i+1)} = V_{i}$ for convenience.
Let us use the notation $\lsp{\prime}{\mathscr Q}_0^\reg$ for the moment. 
%
%
It is the moduli space of flags
\begin{equation*}
  E_\bullet^\bullet = (\cdots \subset E_{i-1} = E_{i}^{(1)} \subset E_i^{(2)}
  \subset\cdots \subset E_i^{(\dim W_i)} \subset E_i^{(\dim W_i+1)} = E_{i}
  \subset\cdots).
\end{equation*}

\begin{Lemma}[\protect{\cite[Lemma~5]{MR1682218}}]
  The morphism $\Pi$ is an immersion if
  \begin{equation}\label{eq:11}
    2\dim V_i^{(j)} \le \dim V_i^{(j-1)} + \dim V_i^{(j+1)}\quad
    \text{for $i=0,\dots, n-1$, $j=2,\dots, \dim W_i$}.
  \end{equation}
\end{Lemma}

\begin{NB}
\begin{proof}
The tangent space of $\mathscr Q_0^\reg$ at a point corresponding to $E_\bullet = (E_0\subset E_1\subset\cdots \subset E_n)$ is given by
\begin{equation*}
  H^0(\mathbb P^1, \mathfrak{gl}(E_n)/\mathfrak p(E_\bullet) \otimes \shfO_{\mathbb P^1}(-1)),
\end{equation*}
where $\mathfrak{gl}(E_n)$ the trivial vector bundle with fiber $\mathfrak{gl}(W) = \End(W)$,
and $\mathfrak p(E_\bullet)$ is the bundle of homomorphisms preserving the flag $E_\bullet$.
Similarly, the tangent space of $\lsp{\prime}{\mathscr Q}_0^\reg$ at a point corresponding to $E_\bullet^\bullet$ is given by
$
H^0(\mathbb P^1, \mathfrak{gl}(E_n)/\mathfrak b(E_\bullet^\bullet) \otimes \shfO_{\mathbb P^1}(-1))
$,
where $\mathfrak b(E_\bullet^\bullet)$ is the bundle of homomorphisms preserving the full flag $E_\bullet^\bullet$.
The differential of $\Pi$ at $E_\bullet^\bullet$ is induced by the natural homomorphism
$\mathfrak{gl}(E_n)/\mathfrak b(E_\bullet^\bullet) \to \mathfrak{gl}(E_n)/\mathfrak p(E_\bullet)$.
Thus the kernel of the differential of $\Pi$ is given by
$
H^0(\mathbb P^1, \mathfrak p(E_\bullet)/\mathfrak b(E_\bullet^\bullet) \otimes \shfO_{\mathbb P^1}(-1))
$.
Now, $\mathfrak p(E_\bullet)/\mathfrak b(E_\bullet^\bullet)$ has a filtration with the successive quotients
of the form $\Hom(E_i^{(j)}/E_i^{(j-1)}, E_i^{(k)}/E_i^{(k-1)})$ for $j < k$.
Since $E_i^{(j)}/ E_i^{(j-1)}\cong\shfO_{\mathbb P^1}(- \dim V_i^{(j)} + \dim V_i^{(j-1)})$,
$H^0(\mathbb P^1, \Hom(E_i^{(j)}/E_i^{(j-1)}, E_i^{(k)}/E_i^{(k-1)}))$ vanishes
if $\dim V_i^{(j)} - \dim V_i^{(j-1)} \le \dim V_i^{(k)} - \dim V_i^{(k-1)}$ for all $j < k$.
Namely the sequence $\dim V_i^{(j)} - \dim V_i^{(j-1)}$ is nondecreasing in $j$.
\end{proof}
\end{NB}%

Note that $E_{i}/E_{i-1}$ has a filtration with the successive quotients $E_i^{(j+1)}/E_i^{(j)}$
with degree $- \dim V_i^{(j+1)} + \dim V_i^{(j)}$ for $j=1,\dots, \dim W_i$.
The condition \eqref{eq:11} means that the sequence of degrees is nonincreasing.
%
Conversely, for a given flag $E_\bullet$, we decompose $E_{i}/E_{i-1}$ into a direct sum of line bundles by Grothendieck's theorem,
and we order them so that the sequence of degrees is nonincreasing. 
Then we can construct a refinement $E_\bullet^\bullet$ of flags of $E_\bullet$.
The refinement is not unique, but the ambiguity only arises for those parts
$E_i^{(j+1)}/ E_i^{(j)}$ with the same degree, by understanding the remaining parts of the flag as
the Harder-Narasimhan filtration of $E_{i}/E_{i-1}$.
Indeed, in view of the isomorphism between the higher rank triangle part and the composition \eqref{eq:10},
it is more natural to take the Harder-Narasimhan filtration \emph{only}, thus the flag $E_\bullet^\circ = (E_i^{(k)})$
is defined so that slope (degree divided by rank
) of $E_i^{(k+1)}/E_i^{(k)}$ is \emph{decreasing} in $k$.
We change the conditions \eqref{S1}, \eqref{S2} to \eqref{S} for the higher rank triangle part, hence
$\lsp{\prime}{\mathscr Q}_0^\reg$ is unchanged thanks to a generalization of
\cref{thm:2} in the situation of \eqref{eq:10}.
Let us denote the corresponding decomposition of $W$ by $W_\bullet^\circ$, refining the decomposition 
$W = W_1\oplus W_2\oplus\cdots \oplus W_n$.
Now we put dimension vectors in the notation, and denote the moduli space by
$\lsp{\prime}{\mathscr Q}_0^\reg(\bv_\bullet^\circ,\bw_\bullet^\circ)$.

The partially refined flag $E_\bullet^\circ$ may not coincide, at $z=\infty$, with the flag 
given by the decomposition $W_\bullet^\circ$.
Thus $\lsp{\prime}{\mathscr Q}_0^\reg(\bv_\bullet^\circ,\bw_\bullet^\circ)$ with various choices of
$\bv_\bullet^\circ$, $\bw_\bullet^\circ$ do not
cover $\mathscr Q_0^\reg(\bv_\bullet,\bw_\bullet)$. 
We need to consider the larger space
$\lsp{\prime\prime}{\mathscr Q}_0^\reg(\bv_\bullet^\circ,\bw_\bullet^\circ)$,
which allow arbitrary flags at $z=\infty$.
We have a morphism
\begin{equation}\label{eq:12}
  \lsp{\prime\prime}{\mathscr Q}_0^\reg(\bv_\bullet^\circ,\bw_\bullet^\circ) \to 
  \operatorname{Flag}(\bw_\bullet^\circ,\bw_\bullet),
\end{equation}
where $\operatorname{Flag}(\bw_\bullet^\circ,\bw_\bullet)$ is the product of
partial flag varieties of $W_i$ of type given by the decomposition $W_i = \bigoplus W_i^{(k)}$
corresponding to $\bw_\bullet^\circ$. It is a fiber bundle whose fiber
is $\lsp{\prime}{\mathscr Q}_0^\reg(\bv_\bullet^\circ,\bw_\bullet^\circ)$.

\begin{Theorem}[\protect{\cite{MR808386}}, \protect{\cite[\S4]{MR1024933}},\footnote{
  $m_p + k_i\ge 0$ in \cite[(2.11)]{MR1024933} for $i=n_1+\cdots+n_p+1$ is equivalent to $\dim V_p^{(2)}\ge 0$ in our notation.
  \cite[(2.11)]{MR1024933} for other $i$ is superfluous by \cite[(2.10)]{MR1024933}.
  One should impose $m_p + k_{n_1+\cdots + n_p+1} + \cdots + k_i\ge 0$
  for $i=n_1+\cdots + n_p+1$, \dots, $n_1+\cdots + n_p + n_{p+1}$, which is equivalent to $\dim V_p^{(j)}\ge 0$ for $j=2,\dots, \dim W_p+1$ in our notation.
} \protect{\cite[\S4]{MR1682218}}]\label{thm:basedmaps}
$\mathscr Q_0^\reg(\bv_\bullet,\bw_\bullet)$ has a stratification whose strata are
$\lsp{\prime\prime}{\mathscr Q}_0^\reg(\bv_\bullet^\circ,\bw_\bullet^\circ)$ for various $\bv_\bullet^\circ$, $\bw_\bullet^\circ$.
Each stratum is a fiber bundle over $\operatorname{Flag}(\bw_\bullet^\circ,\bw_\bullet)$ with
fiber $\lsp{\prime}{\mathscr Q}_0^\reg(\bv_\bullet^\circ,\bw_\bullet^\circ)$,
which is isomorphic to the space of based maps to the full flag variety with appropriate degree.
\end{Theorem}

Indeed, it was shown that $\mathscr Q_0^\reg$ is a Poisson variety, and various fibers of
\eqref{eq:12} are symplectic leaves in \cite[Th.~2]{MR1682218}.

The argument in \cite{MR808386} is based on the space of solutions of Nahm's equations, rather than the space of based maps.
Nevertheless, our triangles arose as description of solutions of Nahm's equations originally in \cite{Takayama}.
Therefore, \cite{MR808386} is the closest to our description, though we present a proof based on based maps
by \cite{MR1024933,MR1682218}.

\begin{NB}
The following is an email to MF on 2026-03-04:

Let me try to explain my confusion on Murray’s (2.11).

Let us look at Section 4 of Murray.

We first identify Murray’s $N = \dim W_1+\dots + \dim W_n$, $q = n$, $n_1$,\dots,$n_q$ with $\dim W_1$,\dots,$\dim W_n$. The magnetic charges $m_1$,\dots,$m_{q-1}$ are degrees of maps, hence we identify them with $\dim V_1$,\dots,$\dim V_{n-1}$.

Looking at (4.5) of Murray, I identify his $k_{n_1+...+n_{i-1} + 1}$,\dots,$k_{n_1+\dots+n_{i-1}+n_i}$ with $\dim V_i^{(j)} - \dim V_i^{(j-1)}$ with $j=2$,\dots,$\dim W_i+1$.

Condition (2.10) is translated to $\dim V_i^{(2)} - \dim V_i^{(1)} \le \dim V_i^{(3)} - \dim V_i^{(2)} \le \cdots$. This is nothing but my \eqref{eq:11}, or anti-dominant condition of your paper \cite{MR1682218}.

The condition (2.11), first of all, is redundant. Under (2.10), it is enough to assume $m_p + k_i \ge 0$ for $i = n_1+\cdots+n_p+1$. This looks already strange to me.

Anyway, I translate $m_p + k_i \ge 0$ for the above $i$ as $\dim V_i^{(2)} \ge 0$. Note that $V_i^{(2)}$ is the first vector space (counted from the left) between $V_i$ and $V_{i+1}$ inserted by lifting maps.

Then it is not clear to me why other vector spaces $V_i^{(3)}$, $V_i^{(4)}$,\dots have nonnegative dimensions. The condition can be translated to

\[ m_p + k_i + k_{i+1} + \cdots + k_j \ge 0,\]

where $i = n_1 + \cdots + n_p + 1$ as above, and $j \le n_1 + \cdots + n_p + n_{p+1}$.

Since $k_j$ could be negative, I do not think that the above inequality follows from (2.11).
\end{NB}%

\section{Hanany-Witten transition}\label{sec:HW}

Bow varieties, originally introduced by Cherkis \cite{MR2525636} and described by quiver description as here
by Takayama and the author \cite{2016arXiv160602002N} are symplectic reductions of products of triangle parts
and two-way parts. The triangle parts are those explained in \cref{subsec:def} with $r=1$. Two-way parts
are symplectic vector spaces of the form ${\mathbb M}_\two = \Hom(V_1,V_2)\oplus \Hom(V_2,V_1)$ with hamiltonian
$\GL(V_1)\times\GL(V_2)$-action by conjugation. By \eqref{eq:10}, we do not have new bow varieties even
if we include higher rank triangles. Nevertheless, we will gradually see that higher rank triangles are meaningful
generalization. In this section, we revisit Hanany-Witten transition, formulated as an isomorphism
between bow varieties in \cite[Prop.~7.1]{2016arXiv160602002N}. We will show that it is equivariant
under a larger group $\GL(W)$ acting on the bottom of the higher rank triangle.

\subsection{Definition}

Consider the following composition of a higher rank triangle part and a two-way part:
\begin{equation*}
  \begin{tikzcd}[column sep=small,baseline=(current  bounding  box.center)]
    V_1 \arrow[shift left=1,rr,"C"]
    \arrow[out=120,in=60,loop,looseness=3, "B_1"]
    &&
    V_2 \arrow[shift left=1,ll,"D"] \arrow[rr,"A"]
    \arrow[out=120,in=60,loop,looseness=3, "B_2"]
    \arrow[dr,"b"']
    &&
    V_3 
    \arrow[out=120,in=60,loop,looseness=3, "B_3"] \\
    &&&
    W \arrow[ur,"a"']
    &
  \end{tikzcd}
\qquad
\begin{aligned}
    & CD + B_2 = 0,
    \quad DC + B_1 = 0,
    \\
    & B_3A - AB_2 + ab = 0.
\end{aligned}
\end{equation*}
Let $\cM$ be the quotient by $\GL(V_2)$. (The quotient is a principal
bundle since the action is free.) 

On the other hand, let $\cM^\tn$ be another composition
\begin{equation*}
  \begin{tikzcd}[column sep=small,baseline=(current  bounding  box.center)]
    V_1 \arrow[rr,"A^\tn"]
    \arrow[out=120,in=60,loop,looseness=3, "B_1"]
    \arrow[dr,"b^\tn"']
    &&
    V_2^\tn \arrow[shift left=1,rr,"C^\tn"] 
    \arrow[out=120,in=60,loop,looseness=3, "B_2^\tn"]
    &&
    V_3 \arrow[shift left=1,ll,"D^\tn"] 
    \arrow[out=120,in=60,loop,looseness=3, "B_3"]
    \\
    & W \arrow[ur,"a^\tn"']
  \end{tikzcd}
\qquad
\begin{aligned}
    & C^\tn D^\tn + B_3 = 0,
    \quad D^\tn C^\tn + B_1 = 0,
    \\
    & B_2^\tn A^\tn - A^\tn B_1 + a^\tn b^\tn = 0,
\end{aligned}
\end{equation*}
where we take the quotient by $\GL(V_2^\tn)$. 

We suppose $\dim V_2 + \dim V_2^\tn = \dim V_1 + \dim V_3 + \dim W$.

\begin{Proposition}[\protect{\cite[Prop.~7.1]{2016arXiv160602002N}}]\label{prop:HW}
  There is an explicitly defined $\GL(V_1)\times \GL(V_3)$-isomorphism
  of symplectic manifolds $\cM\cong \cM^\tn$. It respects $B_1$, $B_3$.
\end{Proposition}

\begin{NB}
The vector space $V_2^\tn$ is defined as $\Coker \alpha$, where
$\alpha$ is
\begin{equation*}
  V_2 \xrightarrow{\alpha=
    \begin{bmatrix}
       D \\ A \\ b
    \end{bmatrix}}
  V_1 \oplus V_3\oplus W.
\end{equation*}
See the original paper for the definition of other linear maps.
\end{NB}%

The new linear maps and the original linear maps are defined so that
they fit in a commutative diagram with the exact middle row:
\begin{equation*}
    \begin{CD}
        @. V_2 @>\alpha =\left[
          \begin{smallmatrix}
              D \\ A \\ b
          \end{smallmatrix}\right]>>
        \begin{matrix}
        q V_1
        \oplus
        V_3\\
        \oplus\\
        q^{1+\frac{\bv_3-\bv_2}r} W
        \end{matrix}
        @>{\beta
        = \left[
          \begin{smallmatrix}
              AC & B_3 & a
            \end{smallmatrix}\right]}>> q^2 V_3 @.
        \\
        @. @| @| @AA{C^\tn}A 
        \\
        0 @>>> V_2 @>\alpha
        >>
        \begin{matrix}
        q V_1
        \oplus
        V_3\\
        \oplus\\
        q^{1+\frac{\bv_3-\bv_2}r} W
        \end{matrix}
        @>{\beta^\tn
        }>> q V_2^\tn @>>> 0
        \\
           @. @A{C}AA @| @|
        \\
                @. q^{-1} V_1 @>\alpha^\tn =\left[
          \begin{smallmatrix}
              - B_1 \\ C^\tn A^\tn \\ b^\tn
            \end{smallmatrix}\right]>>
         \begin{matrix}
        q V_1
        \oplus
        V_3\\
        \oplus\\
        q^{1+\frac{\bv_3-\bv_2}r} W
        \end{matrix}
        @>{\beta^\tn
        = \left[
          \begin{smallmatrix}
              A^\tn & -D^\tn & a^\tn
            \end{smallmatrix}\right]}>> q V_2^\tn @.
    \end{CD}
\end{equation*}
Here $q$ is the character of the scaling $\CC^\times$ with
weight $1$. (Therefore, $C$ and $D$ have degree $1$.)And $r = \dim W$. 
We introduce it so that all arrows are $\CC^\times$-equivariant. 

Note that the above commutative diagram says that $V_2^\tn$ is $\Coker\alpha$, and
$C^\tn$ at the right end of the second row is the induced map $\Coker\alpha\to V_3$ from $\beta$. 
Other linear maps can be also read off from the diagram. 
In the same way, $V_2$ is recovered from new linear maps as $\Ker\beta^\tn$, and
$C$ at the left end of the fourth row is the induced map from $\alpha^\tn$.
Other linear maps can be also read off from the diagram.
\begin{NB}
  $D$, $A$, $b$ are given by restriction of projections to $V_1$, $V_3$, $W$ to $\Ker\beta^\tn$,
  $a = C^\tn a^\tn$, $B_2 = - CD$.
\end{NB}%

The check of the defining equations can be done in the same way as in the case when $\dim W = 1$ given in \cite[Prop.~7.1]{2016arXiv160602002N}.
Instead of directly checking that \eqref{S} is satisfied, we switch to the description in \cref{thm:1} and
compute the Hanany-Witten transition as in \cite[Appendix~A]{2016arXiv160602002N}.
Then it is clear that both $\cM$ and $\cM^\tn$ are built from equivariant slices in \cref{thm:1},
hence \eqref{S} is satisfied.

For the sake of readers, let us reproduce the computation in \cite[Appendix~A]{2016arXiv160602002N} in our notation.

Consider first the case $\bv_2 = \bv_3$. Both spaces are isomorphic to
$T^*(\Hom(V_1, V_2)\oplus \Hom(V_2,W))$ in this case.  
The Hanany-Witten transition is illustrated as
\begin{equation*}
  \begin{tikzcd}[column sep=small,baseline=(current  bounding  box.center)]
  V_1 \arrow[shift left=1,rr,"C"]
  \arrow[out=120,in=60,loop,looseness=3, "-DC"]
  &&
  V_2 \arrow[shift left=1,ll,"D"] \arrow[rr,"\id"]
  \arrow[out=120,in=60,loop,looseness=3, "-CD"]
  \arrow[dr,"b"']
  &&
  V_2 
  \arrow[out=120,in=60,loop,looseness=3, "-CD-ab"] \\
  &&&
  W \arrow[ur,"a"']
  &
  \end{tikzcd}
  \leadsto 
  \begin{tikzcd}[ampersand replacement=\&,column sep=small,baseline=(current  bounding  box.center)]
  V_1 \arrow[rr,"\protect{\left[\begin{smallmatrix} \id \\ 0\end{smallmatrix}\right]}"]
  \arrow[out=120,in=60,loop,looseness=3, "-DC"]
  \arrow[dr,"bC"']
  \&\&
  V_1\oplus W \arrow[shift left=1,rr,"\protect{\left[
    \begin{smallmatrix}
        C & a
    \end{smallmatrix}\right]}"] 
  \arrow[out=120,in=60,loop,looseness=3, "\protect{
    - \left[\begin{smallmatrix}
      DC & Da \\ Cb & ab
    \end{smallmatrix}\right]
  }"]
  \&\&
  V_2 \arrow[shift left=1,ll,"\protect{
    \left[\begin{smallmatrix}
      D \\ b
    \end{smallmatrix}\right]
  }"] 
  \arrow[out=120,in=60,loop,looseness=3, "B_3"]
  \\
  \& W \arrow[ur,"\protect{
    \left[\begin{smallmatrix} 0 \\ \id \end{smallmatrix}\right]
  }"'] \&\&\&
  \end{tikzcd}.
\end{equation*}

Next consider the case $\bv_2 < \bv_3$. 
The first reduction $\cM$ is isomorphic to
\begin{equation*}
  \{ (C,D,X,u)\in\Hom(V_1, V_2)\times\Hom(V_2,V_1)\times\mathcal S\times \GL(V_3) \mid CD = X' \} / \GL(V_2),
\end{equation*}
where $g\in \GL(V_2)$ acts on $X$, $u$ as in $g_1$ in \cref{thm:1}(2).
\begin{NB}
  $(g\oplus\id_{nr}) u$, $(g\oplus\id_{nr}) X (g\oplus\id_{nr})^{-1}$. Hence
  $X'$ is changed to $g X' g^{-1}$. Therefore $CD = X'$ is changed to $gCD g^{-1} = g X' g^{-1}$.
\end{NB}%
The second reduction $\cM^\tn$ is isomorphic to
\begin{equation*}
  \{ (X^\tn, C^\tn, D^\tn) \in \mathcal S^\tn\times \Hom(V_2^\tn, V_3)\times\Hom(V_3, V_2^\tn) \mid 
  X^\tn = D^\tn C^\tn\},
\end{equation*}
where $\mathcal S^\tn$ is the slice obtained from the triangle for $V_1$, $V_2^\tn$.

The Hanany-Witten transition is illustrated as
  \begin{equation*}
    \begin{tikzcd}[ampersand replacement=\&,column sep=small,baseline=(current  bounding  box.center)]
    V_1 \arrow[shift left=1,rr,"C"]
    \arrow[out=120,in=60,loop,looseness=3, "-DC"]
    \&\&
    V_2 \arrow[shift left=1,ll,"D"] \arrow[rr,"-u^{-1}\protect{
      \left[
    \begin{smallmatrix}
      \id \\ 0
    \end{smallmatrix}\right]}"]
    \arrow[out=120,in=60,loop,looseness=3, "-CD"]
    \arrow[dr,"-f"']
    \&\&
    V_2\oplus \CC^{nr}
    \arrow[out=120,in=60,loop,looseness=3, "-u^{-1}Xu"] \\
    \&\&\&
    \CC^r \arrow[ur,"u^{-1}\protect{\left[\begin{smallmatrix}
      \raisebox{.3ex}{$0$} \\ \hline \\ \id_r \\ 0
    \end{smallmatrix}\right]}"']
    \&
    \end{tikzcd}
  \leadsto 
    \begin{tikzcd}[ampersand replacement=\&,column sep=small,baseline=(current  bounding  box.center)]
    V_1 \arrow[rr,"\protect{-\left[\begin{smallmatrix} \id \\ 0\end{smallmatrix}\right]}"]
    \arrow[out=120,in=60,loop,looseness=3, "-DC"]
    \arrow[dr,"-fC"']
    \&\&
    V_1\oplus \CC^{r+nr} \arrow[shift left=1,rr,"C^\tn"] 
    \arrow[out=120,in=60,loop,looseness=3, "-X^\tn = - D^\tn C^\tn"]
    \&\&
    V_2 \oplus \CC^{nr}\arrow[shift left=1,ll,"D^\tn"] 
    \arrow[out=120,in=60,loop,looseness=3, "- C^\tn D^\tn"]
    \\
    \& \CC^r \arrow[ur,"\protect{
      \left[\begin{smallmatrix} \raisebox{.3ex}{$0$} \\ \hline \\ \id_r \\ 0 \end{smallmatrix}\right]
    }"'] \&\&\&
    \end{tikzcd}
  \end{equation*}
with
  \begin{gather*}
    X = \left[\begin{array}{c|cc}
      CD & 0 & g \\ \hline
      f & 0 &  \\
      0 & \id_{(n-1)r} & \raisebox{1ex}[0ex][0ex]{$e$}
    \end{array}\right],
    \\
    C^\tn = - u^{-1}\left[\begin{array}{c|ccc}
      C & \multicolumn{2}{c}{0} & g \\
        & -\id_r & 0 & \\
      \raisebox{1ex}{$0$} & 0 & \id_{(n-1)r} & \raisebox{1ex}[0ex][0ex]{$e$}
    \end{array}\right],
    \qquad
    D^\tn = -\begin{bmatrix}
      D & 0 \\ \hline
      -f & 0 \\
      0 & \id_{nr}
    \end{bmatrix}u.
  \end{gather*}
\begin{NB}
  Indeed, $\Coker\left[V_2 \xrightarrow{\alpha} V_1\oplus \CC^r\oplus V_2\oplus\CC^{nr}\right]$ can be identified with
  $V_1\oplus \CC^{r+nr}$ by eliminating $V_2$. Here $\alpha = \begin{bmatrix}
  D \\ -f \\ -u^{-1} \left[\begin{smallmatrix}
    \id \\ 0
  \end{smallmatrix}\right]
  \end{bmatrix}$. 
  A bit more precisely, we send $V_1\oplus\CC^{r+nr}$ to $V_1\oplus\CC^r\oplus V_2\oplus \CC^{nr}$ by
  setting $V_2$-component to $0$. Then we compose with the natural projection to $\Coker\alpha$.
  The inverse map is given by sending $(v_1, w, u^{-1}(v_2\oplus w'))\bmod\Ima\alpha$ 
  to $(v_1 + D v_2, w - f v_2, w')$ in $V_1\oplus\CC^{r+nr}$.
  The linear map $D^\tn$ is $(-1)$ times the induced map from
  $V_2\oplus \CC^{nr}$ to $\Coker\left[V_2 \xrightarrow{\alpha} V_1\oplus \CC^r\oplus V_2\oplus\CC^{nr}\right]$.
  By the elmination process, we have the left entries of $D^\tn$ as above.
  The linear map $C^\tn$ is the induced map from 
  $V_1\oplus \CC^r\oplus V_2\oplus \CC^{nr}$ to $V_2\oplus \CC^{nr}$, given by 
  $\beta = \begin{bmatrix}
    -u^{-1} \left[\begin{smallmatrix}
      \id \\ 0
    \end{smallmatrix}\right] C & -u^{-1} X u & u^{-1}\left[\begin{smallmatrix}
      0 \\ \hline \id_r \\ 0
    \end{smallmatrix}\right]
  \end{bmatrix}$.

  Now we can check that $C^\tn D^\tn = u^{-1} X u$ as expected.
\end{NB}%
We see $D^\tn C^\tn = \begin{bmatrix}
  DC & 0 & Dg \\
  -fC & 0 & -fg \\
  0 & \id_{nr} & e
\end{bmatrix}$. It is the form in \cref{thm:1}.
\begin{NB}
  $\beta^\tn = \begin{bmatrix}
    A^\tn & - D^\tn & a^\tn
  \end{bmatrix}$. Then $\Ker\beta^\tn$ is isomorphic to $\Ker p D^\tn$, where $p$ is the projection
  from $V_2^\tn = V_1 \oplus \CC^{r+nr}\to \CC^{nr}$ as $A^\tn = - \begin{bmatrix}
    \id \\ 0
  \end{bmatrix}$, $a^\tn = \begin{bmatrix}
    0 \\ \id \\ 0
  \end{bmatrix}$. In particular, $\Ker\beta^\tn$ is isomorphic to $V_2$ (via $-u$) and 
  $V_2$ is identified with a subspace of $V_3$, as in the original $\cM$.
  Then $C$ is induced from $\alpha^\tn =
  \begin{bmatrix}
    -B_1 \\ C^\tn A^\tn \\ b^\tn 
  \end{bmatrix}$. Looking at the above form of $C^\tn$, it is identified with $C$.
  Now $A$ is given by the projection from $\Ker\beta^\tn$ to $V_3$, which is identified with the inclusion.
  Also, $D$, $b$ are projections from $\Ker\beta^\tn$, and they are the original data, as
  the isomorphism $V_2 \cong \Ker\beta^\tn$ composed with the projections to $V_1$, $\CC^r$ are given by
  components of $D^\tn$, which are $D$ and $-f$ respectively.
\end{NB}%

Since $\frac{\bv_3 - \bv_2}{r} + 1 = \frac{\bv_2^\tn - \bv_1}{r}$, the equivariant
structure of the bottom row coincides with one defined as $\cM^\tn$.

\begin{Proposition}\label{prop:hanany-witt-action}
  The Hanany-Witten transition respects the $\GL(W)$
  and the scaling $\CC^\times$-action.
\end{Proposition}

\subsection{Composition of Hanany-Witten transitions}

We consider the composition of higher rank triangles as in \cref{subsec:composition},
and apply the Hanany-Witten transition twice:
\begin{equation}\label{eq:15}
  \begin{tikzcd}[column sep=small,baseline=(current  bounding  box.center)]
    V_1 \arrow[shift left=1,rr,"C"]
    \arrow[out=120,in=60,loop,looseness=3, "B_1"]
    &&
    V_2 \arrow[shift left=1,ll,"D"] \arrow[rr,"A_1"]
    \arrow[out=120,in=60,loop,looseness=3, "B_2"]
    \arrow[dr,"b_1"']
    &&
    V'_2 \arrow[rr,"A_2"]
    \arrow[out=120,in=60,loop,looseness=3, "B'"]
    \arrow[dr,"b_2"']
    &&
    V_3 
    \arrow[out=120,in=60,loop,looseness=3, "B_3"] 
    \\
    &&&
    W' \arrow[ur,"a_1"']
    &&
    W'' \arrow[ur,"a_2"'] &
  \end{tikzcd}
\end{equation}

\begin{equation*}
  \begin{tikzcd}[column sep=small,baseline=(current  bounding  box.center)]
    V_1 \arrow[rr,"A_1^\tn"]
    \arrow[out=120,in=60,loop,looseness=3, "B_1"]
    \arrow[dr,"b_1^\tn"']
    &&
    \lsp{\prime}{V}^\tn_2 \arrow[shift left=1,rr,"\lsp{\prime}C^\tn"]
    \arrow[out=120,in=60,loop,looseness=3, "\lsp{\prime}B^\tn"]
    &&
    V'_2 \arrow[rr,"A_2"]
    \arrow[shift left=1,ll,"\lsp{\prime}D^\tn"]
    \arrow[out=120,in=60,loop,looseness=3, "B'"]
    \arrow[dr,"b_2"']
    &&
    V_3 
    \arrow[out=120,in=60,loop,looseness=3, "B_3"] 
    \\
    &
    W' \arrow[ur,"a_1^\tn"']
    &&&&
    W'' \arrow[ur,"a_2"'] &
  \end{tikzcd}
\end{equation*}

\begin{equation*}
  \begin{tikzcd}[column sep=small,baseline=(current  bounding  box.center)]
    V_1 \arrow[rr,"A_1^\tn"]
    \arrow[out=120,in=60,loop,looseness=3, "B_1"]
    \arrow[dr,"b_1^\tn"']
    &&
    \lsp{\prime}{V}^\tn_2 \arrow[rr,"A_2^\tn"]
    \arrow[out=120,in=60,loop,looseness=3, "\lsp{\prime}B^\tn"]
    \arrow[dr,"b_2^\tn"']
    &&
    V^\tn_2 \arrow[shift left=1,rr,"C^\tn"]
    \arrow[out=120,in=60,loop,looseness=3, "B^\tn_2"]
    &&
    V_3 
    \arrow[out=120,in=60,loop,looseness=3, "B_3"] 
    \arrow[shift left=1,ll,"D^\tn"]
    \\
    &
    W' \arrow[ur,"a_1^\tn"']
    &&
    W'' \arrow[ur,"a_2^\tn"'] &&&
  \end{tikzcd}
\end{equation*}

Note that two higher rank triangle parts in the last diagram can be composed to
a single higher rank triangle part as in \cref{subsec:composition}.

\begin{Theorem}\label{thm:HW}
  The composition of two Hanany-Witten transitions is equal to the
  single Hanany-Witten transition applied to the composition of two higher rank triangle parts. 
\end{Theorem}

\begin{proof}
From the definition of the Hanany-Witten transition, we compute $V_2^\tn$ from
$\lsp{\prime}{V}^\tn_2$, $W''$, $V_3$, and then $\lsp{\prime}V_2^\tn$ from $V_1$, $W'$, $V'_2$.
Combining two definitions, we have
\begin{equation*}
    V_2^\tn = \Coker\left[
    V_2\oplus V'_2 \xrightarrow{\alpha'}
        V_1 \oplus V_2' \oplus W' \oplus V_3 \oplus W''
  \right],\quad
  \alpha' = \left[\begin{smallmatrix}
      D & 0 \\
      A_1 & -\id \\
      b_1 & 0 \\
      0 & A_2 \\
      0 & b_2
    \end{smallmatrix}\right].
\end{equation*}
We can eliminate $V'_2$ as the (2,2)-entry of $\alpha'$ is $-\id$. Thus
\begin{equation*}
V_2^\tn \cong \Coker\left[
  V_2\xrightarrow{\alpha} V_1 \oplus W'\oplus V_3 \oplus W''
\right], \qquad
\alpha = \left[\begin{smallmatrix}
      D \\
      b_1 \\
      A_2 A_1\\
      b_2 A_1
    \end{smallmatrix}\right].
\end{equation*}
\begin{NB}
  We have a commutative diagram
  \begin{equation*}
  \begin{CD}
    V_2\oplus V'_2 @>\alpha' >> V_1 \oplus V_2' \oplus W' \oplus V_3 \oplus W'' \\
    @A{\id\oplus A_1}AA @AA{\text{set $V_2'$ component to 0}}A \\
    V_2 @>\alpha >> V_1 \oplus W'\oplus V_3 \oplus W''
  \end{CD}
  \end{equation*}
  Any element in $V_1 \oplus V_2' \oplus W' \oplus V_3 \oplus W''$ is coming from
  an element in $V_1 \oplus W'\oplus V_3 \oplus W''$ modulo an image of $\alpha'$.
  Therefore the natural map $\Coker\alpha\to\Coker\alpha'$ is surjective.
  If an element in $\Coker\alpha$ is sent to $0$ in $\Coker\alpha'$, it means that
  its representative is in the image of $\alpha'$. But it is also in the image of $\alpha$,
  as the second row of $\alpha$ is $\left[\begin{smallmatrix}
      A_1 & -\id
  \end{smallmatrix}\right]$. Thus the natural map is also injective.
\end{NB}%
This $\alpha$ is nothing but $\alpha$ defined for the composition of two higher rank triangle parts in \eqref{eq:15}
by \cref{subsec:composition}.
Now, we see that $A_2^\tn A_1^\tn$, $\begin{bmatrix}
  A_2^\tn a_1^\tn & a_2^\tn 
\end{bmatrix}$ are compositions of inclusions of $V_1$, $W'\oplus W''$ to
$V_1\oplus W'\oplus V_3\oplus W''$ and the projection to $\Coker\alpha = V_2^\tn$.
Similarly, $D^\tn$ is the composition of the inclusion of $V_3$ and the projection,
but we change the sign.
Therefore those linear maps are equal to the ones defined by the single Hanany-Witten transition. 

Next consider
\begin{equation*}
  \begin{bmatrix}
    b_1^\tn \\ b_2^\tn A_1^\tn
  \end{bmatrix}
    = \begin{bmatrix}
      b_1 C \\
      b_2 \lsp{\prime}C^\tn A_1^\tn
    \end{bmatrix}
  \colon V_1 \to W'\oplus W''.
\end{equation*}
From the definition of $\lsp{\prime}C^\tn$, $A_1^\tn$, the second component is equal to
$b_2 A_1 C$. Therefore this is nothing but 
$\begin{bmatrix}
  b_1 \\ b_2 A_1
\end{bmatrix}C$, which is the corresponding linear map defined in the single Hanany-Witten transition.

Finally, we check $C^\tn$. By the definition of the Hanany-Witten transition,
$C^\tn$ is induced from
\begin{equation*}
  \begin{bmatrix}
    A_2 \lsp{\prime}C^\tn & B_3 & a_2
  \end{bmatrix}
  \colon \lsp{\prime}{V}^\tn_2 \oplus V_3 \oplus W'' \to V_3.
\end{equation*}
We use the definition of $\lsp{\prime}{V}^\tn_2$ and $\lsp{\prime}C^\tn$ to see that
it is induced from
\begin{equation*}
  \beta' \defeq
  \begin{bmatrix}
    A_2 A_1 C & A_2 B' & A_2 a_1 & B_3 & a_2
  \end{bmatrix}
  \colon V_1 \oplus V_2' \oplus W' \oplus V_3 \oplus W'' \to V_3. 
\end{equation*}
Indeed, we have $\beta'\alpha' = 0$, hence an induced map
$V_2^\tn = \Coker\alpha' \to V_3$.
\begin{NB}
\begin{equation*}
  \begin{split}
  \beta'\alpha' &= \begin{bmatrix}
    A_2 A_1 CD + A_2 B' A_1 + A_2 a_1 b_1 & -A_2 B' + B_3 A_2 + a_2 b_2
  \end{bmatrix}
  \\
  &= \begin{bmatrix}
    A_2 (-A_1 B_2 + B' A_1 + a_1 b_1) & 0
  \end{bmatrix}
  = 0.
  \end{split}
\end{equation*}
\end{NB}%
We eliminate $V_2'$ as above, we see that $C^\tn$ is induced from
\begin{equation*}
  \beta \defeq
  \begin{bmatrix}
    A_2 A_1 C & A_2 a_1 & B_3 & a_2
  \end{bmatrix}
  \colon V_1 \oplus W' \oplus V_3 \oplus W'' \to V_3.
\end{equation*}
This $\beta$ is nothing but $\beta$ defined for the composition of two higher rank triangle parts in \eqref{eq:15}.
Therefore $C^\tn$ is equal to the one defined by the single Hanany-Witten transition.
\end{proof}

Let us consider an application of higher rank triangles and Hanany-Witten transition to
description of quiver varieties of type $\mathrm{A}$. Let us consider the quiver variety
associated with the framed quiver:
\begin{equation}\label{eq:17}
    \begin{tikzpicture}[xscale=-1.5,baseline=(current  bounding  box.center)]
      \node[GL,circle] at (0,1) (vn) {};
      \node[above] at (vn.north) {$\bv_{n-1}$};
      \node[GL,rectangle] at (0,0) (wn) {};
      \node[below] at (wn.south) {$\bw_{n-1}$};
      \draw[thick] (vn) -- (wn);
      \node[GL,circle] at (1,1) (vn-1) {};
      \node[above] at (vn-1.north) {$\bv_{n-2}$};
      \node[GL,rectangle] at (1,0) (wn-1) {};
      \node[below] at (wn-1.south) {$\bw_{n-2}$};
      \draw[thick] (vn-1) -- (wn-1);
      \draw[thick] (vn) -- (vn-1);
      \node[GL,circle] at (2.5,1) (v2) {};
      \node[above] at (v2.north) {$\bv_{2}$};
      \node[GL,rectangle] at (2.5,0) (w2) {};
      \node[below] at (w2.south) {$\bw_{2}$};
      \draw[-,thick,dotted] (vn-1.west) -- (v2.east);
      \draw[thick] (v2) -- (w2);
      \node[GL,circle] at (3.5,1) (v1) {};
      \node[above] at (v1.north) {$\bv_1$};
      \node[GL,rectangle] at (3.5,0) (w1) {};
      \node[below] at (w1.south) {$\bw_1$};
      \draw[thick] (v1) -- (w1);
      \draw[thick] (v2) -- (v1);
    \end{tikzpicture}
\end{equation}
We introduce $\mathbf M = \bigoplus_{i=1}^{n-2} T^*\Hom(\CC^{\bv_i}, \CC^{\bv_{i+1}})
\oplus\bigoplus_{i=1}^{n-1} T^*\Hom(\CC^{\bv_i}, \CC^{\bw_i})$, $\mathbf G = \prod_{i=1}^{n-1} \GL(\bv_i)$,
and define $\mathfrak M_0(\underline{\bv},\underline{\bw})$ as the symplectic reduction:
$\mathbf M \tslash\mathbf G = \bmu^{-1}(0)\dslash \mathbf G$, where
$\bmu\colon\mathbf M\to \operatorname{Lie}\mathbf G^*$ is the moment map with the normalization
$\bmu(0) = 0$ and $\dslash$ is the categorical quotient, i.e.,
$\CC[\bmu^{-1}(0)\dslash\mathbf G] = \CC[\bmu^{-1}(0)]^{\mathbf G}$. We define $\lambda$, $\mu$ by
\begin{equation}\label{eq:19}
  \lambda_i = \sum_{j\ge i} \bw_j, \quad
  \mu_i = \bv_{i-1} - \bv_i + \sum_{j\ge i} \bw_j \qquad (i=1,\dots, n),
\end{equation}
with the convention $\bv_0 = \bw_n = \bv_n = 0$.

\begin{Corollary}\label{cor:nil_slice}
  Assume $\mu$ is dominant, i.e., $\mu_1\ge\mu_2\ge\dots\ge\mu_n$. We regard
  $\lambda$, $\mu$ as partitions and consider their transpose $\lsp{t}\lambda$,
  $\lsp{t}\mu$.
  Consider the isomorphism $\mathfrak M_0(\underline{\bv},\underline{\bw})
  \cong \overline{\mathcal N}(\lsp{t}\mu)\cap \mathcal S(\lsp{t}\lambda)$ 
  between a quiver variety of type $\mathrm{A}$ and a nilpotent slice
  in \cite[Th.~7.10]{2016arXiv160602002N}. The isomorphism is equivariant 
  with respect to $\prod \GL(\bw_i)$.
\end{Corollary}

\begin{proof}
Recall that $\lsp{t}\lambda$ is given by $(1^{\bw_1} 2^{\bw_2} \cdots)$ (see \cite[(7.7)]{2016arXiv160602002N}).
Therefore $\prod\GL(\bw_i)$ is the reductive part of the centralizer of a nilpotent element of type $\lsp{t}\lambda$,
hence the statement makes sense.

The isomorphism in \cite[Th.~7.10]{2016arXiv160602002N} is given by the composition of Hanany-Witten transitions.
We represent the quiver variety $\mathfrak M_0(\underline{\bv},\underline{\bw})$ as a bow variety
by replacing the part containing the framing vector space $W_i$ of dimension $\bw_i$ 
by composition of $\bw_i$ triangle parts with cobalanced condition. See \cite[Th.~2.15]{2016arXiv160602002N}.
Then we move all triangle parts to the right by successive applications of the Hanany-Witten transition, and 
the resulting bow variety is the symplectic reduction of the product of the left part consisting only of two-way parts, and
the right part consisting only of triangle parts, with respect to the action of the middle $\GL(|\lambda|)$ group. 
The left part is identified with the nilpotent orbit closure $\overline{\mathcal N}(\lsp{t}\mu)$,
while the right part is identified with the equivariant Slodowy slice $\GL(|\lambda|)\times\mathcal S(\lsp{t}\lambda)$.
Hence the bow variety is identified with $\overline{\mathcal N}(\lsp{t}\mu)\cap \mathcal S(\lsp{t}\lambda)$.
In the first step, we can replace the composition by a single higher rank triangle part as in \cref{subsec:composition}.
Then we can use Hanany-Witten transition for higher rank triangle parts thanks to \cref{thm:HW}.
Since the Hanany-Witten transition is $\prod \GL(\bw_i)$-equivariant by \cref{prop:hanany-witt-action}, we conclude that the isomorphism is equivariant.
\end{proof}

\begin{Remark}
  There are several constructions of isomorphisms $\mathfrak M_0(\underline{\bv},\underline{\bw})
  \cong \overline{\mathcal N}(\lsp{t}\mu)\cap \mathcal S(\lsp{t}\lambda)$ with different choices of $\mathcal S(\lsp{t}\lambda)$:
  \cite[Th.~8.4]{Na-quiver}, \cite{MR2130242}, \cite{MR1968260,MR4452665}. The $\prod\GL(\bw_i)$-equivariance is manifest in these constructions.
\end{Remark}

\begin{Remark}
  As remarked in \cite[Rem.~7.12]{2016arXiv160602002N}, we have isomorphisms between deformations and resolutions
  of quiver varieties and nilpotent slices. They are given by deformed moment map equations, and by the GIT quotients with respect to
  nontrivial characters respectively. The above argument works as well, where
  the deformation and resolution of the nilpotent orbit closure are given by conjugacy classes
  and the cotangent bundle of the corresponding partial flag variety respectively.
  Since the argument is the same, the isomorphisms are also $\prod \GL(\bw_i)$-equivariant.
\end{Remark}

\section{Higher rank triangles in orthosymplectic bow varieties}\label{sec:OS}

Following \cite[\S{}Involution on triangles]{FHN}, we define an involution on a higher rank triangle part, and consider the fixed point locus of the involution. 
It gives a higher rank triangle part in orthosymplectic bow varieties, which will be discussed elsewhere.

In \cite{FHN}, the authors considered only the case when $r = \dim W = 1$, as the definition of
higher rank triangle parts was not available at that time.
From the construction below, it will be clear that we need more general cases of $r > 1$ if we want to 
describe slices to nilpotent orbits in orthogonal and symplectic Lie algebras, when corresponding
partitions have even and odd parts respectively. Those parts have even multiplicities by the classification
of nilpotent orbits in orthogonal and symplectic Lie algebras \cite[\S5.1]{MR1251060}.
Therefore, we need at least the $r=2$ case, even if we consider composites of triangle parts.

\subsection{The case \texorpdfstring{$\bv_1 = \bv_2$}{v1=v2}}\label{subsec:1=2}

Choose $\ve\in\{ \pm 1\}$.
We equip $V_1$ and $V_2$ with $\ve$-forms.
They are the same type for $V_1$, $V_2$, i.e., either both orthogonal or both symplectic. 
%
%
If $\bv_1 = \bv_2$ is odd, then the form is orthogonal (i.e., $\ve=1$) automatically. If $\bv_1$ is even, then the form can be either orthogonal or symplectic.
We equip $W$ with a nondegenerate bilinear form of the opposite type to the one on $V_1$ and $V_2$.
In other words, we put a $(-\ve)$-form on $W$ when we put $\ve$-forms on $V_1$ and $V_2$.

By \cref{thm:1}, ${\mathbb M}_\tri$ is isomorphic to
$\GL(V_2)\times\mathfrak{gl}(V_2)\times\Hom(W, V_2)\times\Hom(V_2,W)$. Let us choose $\si\in\{\pm 1\}$. We define an involution $\iota\equiv \iota_\si$ in terms of
$(u,X,I,J)$ by
\begin{equation*}
  \iota(u,X,I,J) = ((u^*)^{-1}, -X^*, \si J^*, -\si I^*),
\end{equation*}
where $J^*$ is the adjoint of $J$ with respect to the bilinear forms on $V_2$ and $W$, given by
$(J v, w)_W = (v, J^* w)_{V_2}$ for $v\in V_2$, $w\in W$. The other adjoints are defined similarly.
Since $W$ and $V_2$ are of the opposite type, we have $(J^*)^* = -J$. Therefore $\iota$ is an involution.
It is $\GL(V_1)\times \GL(V_2)\times \GL(W)$-equivariant if we twist the action by the involutive homomorphism
$\iota\colon (g_1, g_2, h)\mapsto (g_1^{*-1}, g_2^{*-1}, h^{*-1})$.

The involution $\iota$ preserves the symplectic form on ${\mathbb M}_\tri$ in \cref{subsec:symplectic}.

The fixed point locus ${\mathbb M}_\tri^\iota$ is
$G_\ve(V_2)\times \mathfrak{g}_{\ve}(V_2)\times\Hom(W, V_2)$, where
$G_\ve(V_2)$ is the group of linear automorphisms of $V_2$ preserving the $\ve$-form, and
$\mathfrak{g}_{\ve}(V_2)$ is its Lie algebra.
(In other words, $G_\ve(V_2)$ is $\grpO(V_2)$ if $\ve = 1$, and $\grpSp(V_2)$ if $\ve = -1$.)

We have an action of $G_\ve(V_1)\times G_\ve(V_2)\times G_{(-\ve)}(W)$ on ${\mathbb M}_\tri^\iota$.
The symplectic form on ${\mathbb M}_\tri$ induces a symplectic form on ${\mathbb M}_\tri^\iota$. The moment map
is the composite of the restriction of the moment map on ${\mathbb M}_\tri$ to ${\mathbb M}_\tri^\iota$ and the natural projection
$\gl(V_1)^*\to \mathfrak{g}_{\ve}(V_1)^*$, etc.

\subsection{Other cases}\label{subsec:other}

Next we consider the case $\bv_1\neq \bv_2$. Our goal is to define an equivariant slice
$\grpSp(\bv_2)\times\mathcal S$ or $\grpO(\bv_2)\times\mathcal S$ as ${\mathbb M}_\tri^\iota$
in the situation of \cref{thm:1}(2), and similarly for \cref{thm:1}(3).

We equip $V_1$ and $V_2$ with $\ve$-forms of the same type, i.e., both orthogonal or both symplectic.
When we choose $\ve=-1$, we need to assume that $\bv_1$ and $\bv_2$ are even.
Since the partition for which we take the slice $\mathcal S$ is of type $(n^r 1^{\min(\bv_1,\bv_2)})$ with $n= \frac{|\bv_2 - \bv_1|}{r}$,
a corresponding nilpotent element in $\gl(V_2)$ must be contained in $\mathfrak{g}_{\ve}(V_2)$.
We equip $W$ with a $((-1)^{n-1}\ve)$-form, i.e., with a $(-\ve)$-form when $n$ is even, and with a $\ve$-form when $n$ is odd.
\begin{NB}
If we equip $V_2$ with a symplectic form, then we need to equip $W$ with an orthogonal form when $n$ is even,
and with a symplectic form when $n$ is odd.
If we equip $V_2$ with an orthogonal form, then we need to equip $W$ with a symplectic form when $n$ is even,
and with an orthogonal form when $n$ is odd.
\end{NB}%
This is because a nilpotent element of type $(n)$ (in $\gl(n)$) is in $\algsp(n)$ if $n$ is even, and in $\so(n)$ if $n$ is odd.
Then $W$ appears as $W\otimes \CC^n$ for parts $(n^r)$, and the type of the bilinear form there is the same as the one on $V_2$,
i.e., the $\ve$-form.
Note also that this rule recovers the rule for the case $\bv_1 = \bv_2$, as $n=0$ in that case.

Assume $\bv_1 < \bv_2$.
Recall that ${\mathbb M}_{\tri}$ is isomorphic to $\GL(V_2)\times\mathcal S$ in \cref{thm:1}(2).
Matrices of the form \eqref{eq:4} in $\mathcal S$ are not suitable for the involution. 
Following \cite[\S{}Modification of slice]{FHN}, we modify the form as:
\begin{equation}\label{eq:16}
  X = 
  \begin{tikzpicture}[baseline]
    \matrix (A) [matrix of math nodes,nodes in empty cells,
        right delimiter={)}, left delimiter={(} ]{
          \scalebox{1.5}{$X'$} && \text{\rm\Huge0} && 
          \raisebox{1ex}[0ex][0ex]{$g$}\\
          f & e_n && e_2 & e_1 \\
          & \id_r &&& e_2 \\
          \raisebox{-1ex}[0ex][0ex]{\text{\rm\Huge0}}&&&& \\
          &\raisebox{.5ex}[0ex][0ex]{\text{\rm\Large0}}&& \id_r & e_n \\
      };
      \draw[thick,loosely dotted] (A-3-2)--(A-5-4); 
      \draw[thick,loosely dotted] (A-2-2)--(A-5-5); 
      \draw[thick,loosely dotted] (A-2-2)--(A-2-4); 
      \draw[thick,loosely dotted] (A-3-5)--(A-5-5); 
      \draw[thick] ($(A-1-1.north)!0.5!(A-1-2.north)$) --
        ($(A-5-1.south)!0.5!(A-5-2.south)$);
      \coordinate (H) at ($(A-1-1.west)!0.5!(A-2-1.west)$);
      \draw[thick] (H) -- (H -| A-1-5.east);
    \end{tikzpicture}.
\end{equation}
Here $f = \begin{bmatrix} f_1 & \dots & f_{\bv_1} \end{bmatrix}$,
$g = \begin{bmatrix} g_1 \\ \vdots \\ g_{\bv_1}\end{bmatrix}$, and considered as
elements in $\Hom(V_1,W)$, $\Hom(W, V_1)$ respectively.
By \cref{rem:slice}, one sees that ${\mathbb M}_{\tri}$ is isomorphic to $\GL(V_2)\times\mathcal S'$ with $\mathcal S'$ being the space
of matrices of the above form.
We take the decomposition $V_2 = V_1 \oplus \underbrace{W\oplus\dots\oplus W}_{\text{$n$ times}}$ accordingly.
We equip $V_2$ with an $\ve$-form so that $V_1\perp \left(W\oplus\dots\oplus W\right)$, and
the form on $W\oplus\dots\oplus W$ is given by
\begin{equation*}
  \begin{tikzpicture}[baseline]
    \matrix (A) [matrix of math nodes,nodes in empty cells,
      right delimiter={)}, left delimiter={(} ]{
        &&&&&& (-1)^{n-1}\si(\ ,\ )_W \\
        &\raisebox{-1ex}[0ex][0ex]{\text{\rm\Huge0}}&&&               && \\
        &&& -\si(\ ,\ )_W &&& \\
        && \si(\ ,\ )_W &&&& \\
        & -\si(\ ,\ )_W &&&&\raisebox{-1ex}[0ex][0ex]{\text{\rm\Huge0}}& \\
        \si(\ ,\ )_W &&&&&& \\
    };
    \draw[thick,loosely dotted] (A-3-4.north east)--(A-1-7.south west);
  \end{tikzpicture},
\end{equation*}
where $(\ ,\ )_W$ is a $((-1)^{n-1}\ve)$ form on $W$. Together with an $\ve$-form on $V_1$,
it gives an $\ve$-form on $V_2$.

We define an involution $\iota\equiv\iota_\si$ on ${\mathbb M}_{\tri} = \GL(V_2)\times\mathcal S'$
by
\begin{equation*}
  (u,X)\mapsto \left((u^*)^{-1}, -X^*\right).
\end{equation*}
We see that $-X^*$ is again of the form \eqref{eq:16}, and the involution is well-defined.
In terms of $X'$, $f$, $g$, $e_i$ ($i=1,\dots,n$) of \eqref{eq:16}, the involution is given by
\begin{equation*}
  X' \mapsto -X^{\prime *}, \quad 
  f \mapsto -\si g^*, \quad 
  g \mapsto (-1)^{n}\si f^*, \quad
  e_i \mapsto (-1)^{n-i-1} e_i^*.
\end{equation*}

We see that the fixed point set ${\mathbb M}_{\tri}^\iota$ is 
$G_\ve(V_2)\times\mathcal S'_{\mathfrak{g}_\ve(V_2)}$, where $\mathcal S'_{\mathfrak{g}_\ve(V_2)}$
is the intersection of $\mathcal S'$ and $\mathfrak{g}_\ve(V_2)$, in other words, the
space of matrices of the form \eqref{eq:16} with $X' = -X^{\prime *}$,
$f = -\si g^*$, $e_i = (-1)^{n-i-1} e_i^*$ ($i=1,\dots, n$).

When $\bv_1 > \bv_2$, we define an $\ve$-form on $V_1$ in the same way as above by exchanging
roles of $V_1$ and $V_2$.

\begin{Remark}
  When $\ve = 1$, ${\mathbb M}_{\tri}^\iota$ has two connected components, as $G_\ve(V_2) = \grpO(V_2)$ has two connected components when $\bv_1 < \bv_2$.
  (The same is true for $\bv_1 > \bv_2$.) By \eqref{eq:5}, its connected component $\SO(V_2)\times\mathcal S'_{\mathfrak{g}_\ve(V_2)}$ is characterized by
  the equation 
  \[
  \det\begin{bmatrix}
    -A & a & -B_2a & \cdots & (-B_2)^{n-1} a
  \end{bmatrix} = 1.
  \]
\end{Remark}

\subsection{Alternative description}

Again following \cite[\S{}Involution on triangles]{FHN}, we give an alternative description of the involution.

Suppose $\bv_1\le \bv_2$. For a given quintuple $(A,B_1,B_2,a,b)\in{\mathbb M}_\tri$, we define
$\iota(A,B_1,B_2,a,b) = (A^\iota,B_1^\iota,B_2^\iota,a^\iota,b^\iota)$ by the following equations:
\begin{equation*}
  \begin{gathered}
    \begin{bmatrix}
      A^\iota & \si a^\iota
    \end{bmatrix} =
    \begin{bmatrix}
      A^* \\ a^* (B_2^*)^{n-1} \\ \vdots \\ a^*
    \end{bmatrix}^{-1}
    \begin{bmatrix}
      \id & 0 \\ 0 & (-1)^{n-1} \\ 0 & 0 \\ \vdots & \vdots \\ 0 & 0
    \end{bmatrix},\\
    B_1^\iota = - B_1^*, \quad B_2^\iota = - B_2^*, \quad
    b^\iota = \si(-1)^{n-1} a^* (B_2^*)^{n}A^\iota.
  \end{gathered}
\end{equation*}
By \eqref{S}, the matrix in the first equation is invertible. Moreover,
$\begin{bmatrix}
  A^\iota & a^\iota & B_2^\iota a^\iota & \cdots & (B_2^\iota)^{n-1} a^\iota
\end{bmatrix}$
is also invertible by the construction. Therefore \eqref{S} is satisfied. It is also 
straightforward to check that $B_2^\iota A^\iota - A^\iota B_1^\iota + a^\iota b^\iota = 0$.
One can also check that this definition coincides with one in \cref{subsec:1=2,subsec:other}.

If $\bv_1\ge \bv_2$, we change the formula as
\begin{equation*}
  \begin{gathered}
    \begin{bmatrix}
      A^\iota \\ \si b^\iota
    \end{bmatrix} =
    \begin{bmatrix}
      \id & 0 & 0 & \cdots & 0 \\ 0 & (-1)^{n-1} & 0 & \cdots & 0
    \end{bmatrix}
    \begin{bmatrix}
      A^* & (B_1^*)^{n-1}b^* & \cdots & b^*
    \end{bmatrix}^{-1},\\
    B_1^\iota = - B_1^*, \quad B_2^\iota = - B_2^*, \quad
    a^\iota = \si(-1)^{n} A^\iota(B_1^*)^{n} b^*.
  \end{gathered}
\end{equation*}

\subsection{Orthosymplectic bow varieties}

Let $V_1$, $V_2$ be complex vector spaces.
We consider ${\mathbb M}_{\two} = \Hom(V_1,V_2)\oplus \Hom(V_2,V_1)$. This is a symplectic vector space
with hamiltonian action of $\GL(V_1)\times\GL(V_2)$ by conjugation.
When we want to emphasize vector spaces, we use the notation ${\mathbb M}_{\two}(V_1,V_2)$.

We equip vector spaces $V_1$, $V_2$ with an $\ve$-form and a $(-\ve)$-form respectively. We also choose $\si\in\{ \pm 1\}$. We define an involution $\iota \equiv \iota_\si$ by
\begin{equation*}
  {\mathbb M}_{\two} \ni (C,D)\mapsto (C^\iota,D^\iota) = (\si D^*, -\si C^*).
\end{equation*}
Since forms of $V_1$, $V_2$ are of opposite type, we have $(C^*)^* = - C$. Therefore $\iota$ is an involution indeed. It intertwines $\GL(V_1)\times\GL(V_2)$-action if we twist
the action by the involutive homomorphism $\iota\colon \GL(V_1)\times \GL(V_2)\ni (g_1,g_2)\mapsto (g_1^{*-1}, g_2^{*-1})$ as $\si (g_1 Dg_2^{-1})^* = g_2^{*-1} (\si D^*) g_1^*$.

The fixed point locus ${\mathbb M}_{\two}^\iota$ is $\Hom(V_1,V_2) \cong V_1\otimes V_2$. The $\GL(V_1)\times \GL(V_2)$-action induces
$G_\ve(V_1)\times G_{-\ve}(V_2)$ action on ${\mathbb M}_{\two}^\iota$.

We define the scaling $\CC^\times$ action by multiplying a scalar $q\in\CC^\times$ to both $C$ and $D$ with weight $1$.

Orthosymplectic bow varieties introduced and studied in \cite{FHN} are symplectic reductions of products of ${\mathbb M}_{\two}^\iota$ and ${\mathbb M}_{\tri}^\iota$ of various dimensions.
(There is a delicate issue when we identify them with Coulomb branches. We need to modify the definition. Here we ignore such an issue.) 
We can include higher rank triangles in the definition.
For example,
\begin{equation}\label{eq:18}
  \HNahm{r} \grpO(V_1) \Bif \grpSp(V_2) \Bif \grpO(V_3) \HNahm{s} \grpO(V_4)
  \Bif\grpSp(V_5) \Bif
\end{equation}
is the symplectic reduction of
${\mathbb M}_{\tri}^\iota(0,V_1,\CC^r)\times{\mathbb M}_{\two}^\iota(V_1,V_2)
\times {\mathbb M}_{\two}^\iota(V_2,V_3) \times{\mathbb M}_{\tri}^\iota(V_3,V_4,\CC^s)
\times {\mathbb M}_{\two}^\iota(V_4,V_5) \times{\mathbb M}_{\two}^\iota(V_5,0)$
by $\grpO(V_1)\times \grpSp(V_2)\times \grpO(V_3)\times \grpO(V_4)\times\grpSp(V_5)$,
i.e., we take the categorical quotient of $\mu^{-1}(0)$ by the group.
We assume the leftmost and rightmost groups, which are not written above, are trivial group. In other words,
the associated vector spaces are $0$-dimensional.
We can draw a diagram also on the circle: we take ${\mathbb M}_{\tri}^\iota$ and ${\mathbb M}_{\two}^\iota$
according to the diagram and take the symplectic reduction in the same manner.

Let us consider an orthosymplectic quiver variety (see e.g., \cite[\S{}A.2]{2015arXiv150303676N}), which is 
associated with a variant of a framed quiver in \eqref{eq:17}:
\begin{equation*}
    \begin{tikzpicture}[baseline=(vn.base),xscale=-1.5]
      \node[pm,circle] at (0,1) (vn) {};
      \node[above] at (vn.north) {$\bv_{n-1}$};
      \node[mp,rectangle] at (0,0) (wn) {};
      \node[below] at (wn.south) {$\bw_{n-1}$};
      \draw[thick] (vn) -- (wn);
      \node[mp,circle] at (1,1) (vn-1) {};
      \node[above] at (vn-1.north) {$\bv_{n-2}$};
      \node[pm,rectangle] at (1,0) (wn-1) {};
      \node[below] at (wn-1.south) {$\bw_{n-2}$};
      \draw[thick] (vn-1) -- (wn-1);
      \draw[thick] (vn) -- (vn-1);
      \node[pm,circle] at (2.5,1) (v2) {};
      \node[above] at (v2.north) {$\bv_{2}$};
      \node[mp,rectangle] at (2.5,0) (w2) {};
      \node[below] at (w2.south) {$\bw_{2}$};
      \draw[-,thick,dotted] (vn-1.west) -- (v2.east);
      \draw[thick] (v2) -- (w2);
      \node[mp,circle] at (3.5,1) (v1) {};
      \node[above] at (v1.north) {$\bv_1$};
      \node[pm,rectangle] at (3.5,0) (w1) {};
      \node[below] at (w1.south) {$\bw_1$};
      \draw[thick] (v1) -- (w1);
      \draw[thick] (v2) -- (v1);
    \end{tikzpicture}
\end{equation*}
where each vertex $i$ has either type $\ve_i = +1$ or $-1$, and
types are opposite when two vertices are connected by an edge, as indicated above. 
The same is true for $i$ and the framed vertex under $i$. 
The type of the vertex $n-1$ is determined accordingly as
$(-1)^{n-1}\pm$. We assume $n$ is odd in the above diagram.
We put $\ve_i$ and $-\ve_i$ forms on $\CC^{\bv_i}$, $\CC^{\bw_i}$ according to $\ve_i = \pm 1$. Then we
introduce $\bM^\iota = \bigoplus_{i=1}^{n-2} \CC^{\bv_i}\otimes\CC^{\bv_{i+1}}\oplus
\bigoplus_{i=1}^{n-1} \CC^{\bv_i}\otimes\CC^{\bw_i}$,
$\bG^\iota = \prod_{i=1}^{n-1} G_{\ve_i}(\bv_i)$. An orthosymplectic quiver variety 
$\mathfrak M_0^{\iota}(\underline{\bv},\underline{\bw})$
is defined as the symplectic reduction $\bM^\iota\tslash \bG^\iota$.
Both $\bM^\iota$, $\bG^\iota$ are the fixed point loci of corresponding $\bM$, $\bG$ as in \eqref{eq:17}
with respect to the involution introduced above for ${\mathbb M}_{\two}$.
By \cite[\S{}Fixed point set in the ordinary bow variety]{FHN},
$\mathfrak M_0^{\iota}(\underline{\bv},\underline{\bw})$ is homeomorphic to
the fixed point set with respect to
the involution induced on the categorical quotient $\mathfrak M_0(\underline{\bv},\underline{\bw})$,
introduced a few lines below \eqref{eq:17}.
Therefore, the notation is justified.

Because of the description in \cref{thm:1}(1) and \cref{subsec:1=2}, we have the following
analog of \cite[Th.~2.15]{2016arXiv160602002N}:
\begin{Theorem}
  Suppose that an orthosymplectic bow variety is cobalanced, that is, two groups $G_\ve(V_i)$, $G_\ve(V_{i+1})$
  joined by $\HNahm{r}$ in \eqref{eq:18} are isomorphic. Then it is isomorphic to
  an orthosymplectic quiver variety, which is defined by identifying $V_i$ with $V_{i+1}$ and
  putting the framing vector space $\CC^r$ with the opposite form.
  Conversely, any orthosymplectic quiver variety is isomorphic to a cobalanced orthosymplectic
  bow variety.
\end{Theorem}

In \cite{FHN}, we only considered the case when the bottom vector spaces of triangle parts are all
$1$-dimensional.
In particular, forms on bottom vector spaces are all orthogonal.
Therefore, we can only treat orthosymplectic quiver varieties with no symplectic framing in the above theorem,
if we stay in the framework of \cite{FHN}.

\subsection{Commutativity with Hanany-Witten transition}

We consider the setting in \cref{sec:HW}. We define involutions on $\cM$ and $\cM^\tn$ induced from
${\mathbb M}_{\two}(V_1,V_2)$, ${\mathbb M}_{\tri}(V_2,V_3,W)$ and
${\mathbb M}_{\tri}(V_1, V_2^\tn,W)$, ${\mathbb M}_{\two}(V_2^\tn,V_3)$.
Since involutions depend on the choice of $\si$, we have choices of signs $\si_\two$, $\si_\tri$ for $\cM$
and $\si_\tri^\tn$, $\si_\two^\tn$ for $\cM^\tn$.

\begin{Theorem}
  Assume $\si_\two^\tn = \si_\two$, $\si_\tri^\tn = \si_\tri \si_\two$. Then involutions $\iota$
  on $\cM$ and $\cM^\tn$ are intertwined by the isomorphism $\cM\cong\cM^\tn$ in \cref{prop:HW}.
\end{Theorem}

The proof is the same as the one in \cite[\S{}Hanany-Witten transition]{FHN} word by word. Hence we omit it.

As an application, we have the following analog of \cref{cor:nil_slice} for classical Lie
algebras:
\begin{Corollary}\label{cor:nilslice}
  Define $\lambda$, $\mu$ by the same formula in \eqref{eq:19}. Set $N = |\lambda|$. 
  Assume $\mu$ is dominant.
  Then orthosymplectic quiver variety $\fM_0^\iota(\underline{\bv},\underline{\bw})$ is
  isomorphic to 
  $\overline{\mathcal N}_{\mathfrak{g}_\ve(N)}(\lsp{t}\mu)\cap 
  \mathcal S_{\mathfrak{g}_\ve(N)}(\lsp{t}\lambda)$, where the type $\ve$ of Lie algebra
  $\mathfrak{g}_\ve(N)$ for the nilpotent slice is the same as the type of the first framing vertex
  \textup(attached with $\bw_1$\textup).  
\end{Corollary}

This is basically \cite[Th.~8.3.3]{MR3900699}:  
The definition of $\mathfrak S_1(\bv,\bw)$
in \cite[(26)]{MR3900699} is different from $\fM_0^\sigma(\underline{\bv},\underline{\bw})$ here.
Li used $\mathfrak S_\zeta(\bv,\bw)$, defined as the fixed point set in a \emph{smooth} quiver variety
$\fM_\zeta(\bv,\bw)$ with respect to a generic stability condition $\zeta$ \cite[3rd displayed equation
after Prop.~4.1.1]{MR3900699}. But it is because \cite[Th.~8.3.3]{MR3900699} involves a statement
about $\mathfrak S_\zeta(\bv,\bw)$, which is \emph{not} discussed here. The proof of the isomorphism
$\mathfrak S_1(\bv,\bw)$ with the nilpotent slice still works, if we understand
$\mathfrak S_1(\bv,\bw)$ as a fixed point subscheme in $\fM_1(\bv,\bw)$.

\section{Type \texorpdfstring{$\mathrm{D}$}{D} bow varieties}\label{sec:typeD}

\subsection{Type \texorpdfstring{$\mathrm{D}$}{D} with same dimensional framing vector spaces
at spin vertices}\label{subsec:typeD_with_no_framing}

Let us consider the higher rank triangle with $\bv_2 = 0$, $n = 2$, i.e., 
${\mathbb M}_\tri({2r},0,r)$ where $2r = \dim V_1$, $r = \dim W$ as before. We have an action of $\GL_r$
induced from the conjugation action on $W$. We consider the symplectic reduction
\begin{equation*}
  {\mathbb M}_{\compoundcircdotted} \defeq {\mathbb M}_\tri({2r},0,r)\tslash \GL_r.
\end{equation*}
Since $\GL_r$ acts freely by \cref{thm:1}, it is a good quotient of the zero set of the moment map by $\GL_r$.
It is a smooth affine algebraic variety of dimension $4r^2$ by \eqref{eq:20}.
When we want to emphasize the vector spaces or their dimensions, we use the notations
${\mathbb M}_{\compoundcircdotted}(V_1)$ or ${\mathbb M}_{\compoundcircdotted}(2r)$.

We regard this symplectic manifold as one of building blocks of type $\mathrm{D}$ bow varieties, which we will propose later.
Roughly, we take a product of ${\mathbb M}_{\compoundcircdotted}(2r)$ and building blocks of type $\mathrm{A}$ bow varieties and
the symplectic reduction by $\GL$'s. We place ${\mathbb M}_{\compoundcircdotted}(2r)$ at the rightmost end of the type $\mathrm{A}$ diagram, as
there is no more $\GL$-action on ${\mathbb M}_{\compoundcircdotted}(2r)$.
Let us explain why this has something to do with type $\mathrm{D}$ Dynkin diagram. 
For example, consider
\begin{equation*}
    \cdots \Bif {v_3}\Bif {v_2}\HNahm{w} {v_2}\Bif {2r} \HNahmcircled{r},
\end{equation*}
where the notation is as in \eqref{eq:18}, but we only write dimensions of vector spaces as all groups
involved are $\GL$. We circle $r$ to indicate that we take the symplectic reduction by $\GL_r$.
We allow the case $w=0$, understanding the corresponding higher rank triangle part as $T^*\GL_{v_2}$.

We apply the Hanany-Witten transition to exchange the rightmost $\Bif$ 
and the higher rank triangle part before taking the symplectic reduction. We have:
\begin{equation*}
    \cdots \Bif {v_3}\Bif {v_2}\HNahm{w} {v_2} \HNahm{r} {(v_2-r)}\Bif.
\end{equation*}
The left higher rank triangle part gives $T^*(\GL_{v_2}\times\Hom(\CC^w,\CC^{v_2}))$,
as it connects equal numbers.
On the other hand, the right higher rank triangle part gives $T^*\GL_{v_2}$, as $(v_2 - (v_2-r))/r = 1$,
hence the nilpotent orbit for the slice is trivial. The natural action is
$\GL_{v_2}\times\GL_{v_2-r}\times\GL_r$.
Therefore, we can replace this with a quiver variety:
\begin{equation*}
  \begin{tikzpicture}[baseline=(T.base), xscale=1.2]
      \node at (0,1) (A) {};
      \node at (1.5,1) (vn) {};
      \node[GL,circle] at (2,1) (vn-1) {};
      \node[above] at (vn-1.north) {$v_3$};
      \node[GL,rectangle] at (2,0) (wn-1) {};
      \node[below] at (wn-1.south) {$r$};
      \draw[thick] (vn-1) -- (wn-1);
      \draw[thick] (vn.west) -- (vn-1);
      \draw[dotted,thick] (A) -- (vn.east);
      \node[GL,circle] (vn-2) at (3,1) {};
      \node[above] at (vn-2.north) {$v_2-r$};
      \draw[thick] (vn-1) -- (vn-2);
      \node[GL,rectangle] at (4,1) (vn) {};
      \node[above] at (vn.north) {$w$};
      \draw[thick] (vn-2) -- (vn);
      \node[GL,rectangle] at (3,0) (wn) {};
      \node[below] at (wn.south) {$w$};
      \draw[thick] (wn-1) -- (wn);
  \end{tikzpicture}
\end{equation*}
Note that $\Hom(\CC^w,\CC^{v_2}) = \Hom(\CC^w, \CC^{v_2-r})\oplus \Hom(\CC^w,\CC^{r})$ when the acting group
$\GL_{v_2}$ is changed to $\GL_{v_2-r}\times\GL_r$.
Now we take the symplectic reduction by $\GL_r$. It means that we change the framing vertex as the usual gauge vertex:
\begin{equation*}
  \begin{tikzpicture}[baseline=(T.base), xscale=1.2]
      \node at (0,1) (A) {};
      \node at (1.5,1) (vn) {};
      \node[GL,circle] at (2,1) (vn-1) {};
      \node[above] at (vn-1.north) {$v_3$};
      \node[GL,circle] at (2,0) (wn-1) {};
      \node[below] at (wn-1.south) {$r$};
      \draw[thick] (vn-1) -- (wn-1);
      \draw[thick] (vn.west) -- (vn-1);
      \draw[dotted,thick] (A) -- (vn.east);
      \node[GL,circle] (vn-2) at (3,1) {};
      \node[above] at (vn-2.north) {$v_2-r$};
      \draw[thick] (vn-1) -- (vn-2);
      \node[GL,rectangle] at (4,1) (vn) {};
      \node[above] at (vn.north) {$w$};
      \draw[thick] (vn-2) -- (vn);
      \node[GL,rectangle] at (3,0) (wn) {};
      \node[below] at (wn.south) {$w$};
      \draw[thick] (wn-1) -- (wn);
  \end{tikzpicture}
\end{equation*}
We thus get a quiver gauge theory of type $\mathrm{D}$. Since the Hanany-Witten transition
is $\GL_r$-equivariant, we have an isomorphism of the symplectic reductions by $\GL_r$.

By \cref{thm:1}, we have an isomorphism
\begin{equation*}
  {\mathbb M}_{\compoundcircdotted} \cong \mathrm{GL}_{2r}\times\mathcal S(2^{r})
    \tslash \mathrm{GL}_{r},
\end{equation*}
and $\mathcal S(2^{r})$ is the affine space of matrices of form
\(
 \left[\begin{smallmatrix}
    0 & e_1 \\
    \id_r & e_2
  \end{smallmatrix}\right]
\).
By the moment map equation for $\GL_r$-action, we have $e_2 = 0$. See \cref{subsec:symplectic}.
Therefore the remaining nontrivial part is $e_1$, which is arbitrary.
Let us denote $\left[\begin{smallmatrix}
    0 & e_1 \\
    \id_r & 0
  \end{smallmatrix}\right]$ by $X(e_1)$.
The $\GL_r$-action is given by $h e_1 h^{-1}$ for $h\in\GL_r$. Therefore, we have an isomorphism
\begin{equation}\label{eq:22}
  {\mathbb M}_{\compoundcircdotted} \cong \mathrm{GL}_{2r}\times^{\GL_r} \gl_{r},
  \quad\text{or}\quad
  \Iso(W\oplus W, V_1)\times^{\GL(W)}\gl(W),
\end{equation}
where $\GL_r$ acts on $\GL_{2r}$ by $u\mapsto \tilde{h} u = 
\left[\begin{smallmatrix}
    h & 0 \\
    0 & h
\end{smallmatrix}\right] u$. 
Then $X$ in \cref{thm:1} is $X(e_1)$, hence $B_1 = u^{-1} X(e_1) u$, $b = \left[
  \begin{smallmatrix}
    0 & \id_r
  \end{smallmatrix}
\right]u$. Conversely, for $[B_1,b]\in {\mathbb M}_{\tri}(2r,0,r)\tslash\GL_r$,
we define $e_1$ so that $e_1 b = b B_1^2$, as well as $u=\left[
  \begin{smallmatrix}
    b B_1 \\ b
  \end{smallmatrix}
\right]$. 
The moment map equation $e_2 = 0$ is satisfied if and only if $b B_1^2|_{\Ker b} = 0$.
Therefore, $e_1$ is well-defined.

In the second notation, $\Iso(W\oplus W, V_1)$ is the space of linear isomorphisms from $W\oplus W$ to $V_1$, and $\GL(W)$ acts on $\Iso(W\oplus W,V_1)$ by $h\cdot f = f\circ (h\oplus h)^{-1}$ for $h\in\GL(W)$, $f\in\Iso(W\oplus W,V_1)$, and
on $\gl(W)$ by the adjoint action.
See \eqref{eq:21}.
\begin{NB}
  In \eqref{eq:21}, $\GL_{2r}$-action is given by the right multiplication, contrary to the above notation. Therefore,
  $u = f^{-1}$.
\end{NB}%
We choose bases of $W$ and $V_1$ to switch from the second notation to the first.

\subsection{Factorization}\label{subsec:factor}

Consider $B_1$, an endomorphism of $V_1$, in ${\mathbb M}_{\compoundcircdotted}$. It is given by $u^{-1} X(e_1) u$ for $u\in\GL_{2r}$ and $e_1\in\gl_r$. The characteristic polynomial of $B_1$ is $p(t^2)$, where $p(t) = \det(t\id_r - e_1)$.
In particular, eigenvalues of $B_1$ appear as $\pm w_1, \pm w_2, \dots, \pm w_r$, counted with multiplicities.
The eigenvalues of $e_1$ are $w_1^2, w_2^2, \dots, w_r^2$.
\begin{NB}
  Assume that $e_1$ is a diagonal matrix with diagonal entries $w_1^2,\dots, w_r^2$. Then it is easy to see that
  $X(e_1)$ is conjugate to $\bigoplus_{i=1}^r \left[\begin{smallmatrix}
  0 & w_i^2 \\ 1 & 0
\end{smallmatrix}\right]$. Each block has characteristic polynomial $t^2 - w_i^2$, hence the characteristic polynomial of $B_1$ is $\prod_{i=1}^r (t^2 - w_i^2) = p(t^2)$.
\end{NB}%

We define
\begin{equation}\label{eq:29}
  \tilde\Psi\colon {\mathbb M}_{\compoundcircdotted} \to \mathbb A^{(r)}
\end{equation}
given by eigenvalues $\{ w_1^2,\dots, w_r^2\}$ of $e_1$, counted with multiplicities. Here $\mathbb A^{(r)}$ is the $r$-th symmetric product of $\mathbb A^1$.

For $r = r' + r''$, let $(\mathbb A^{(r')}\times\mathbb A^{(r'')})_\mathrm{disj}$ be the open subset of $\mathbb A^{(r')}\times\mathbb A^{(r'')}$ consisting of pairs $(\{(w_1')^2,\dots, (w_{r'}')^2\}, \{(w_{r'+1}'')^2,\dots, (w_{r}'')^2\})$ such that $(w_k')^2\neq (w_l'')^2$ for any $k$,$l$. 
Note that this is \emph{stronger} than the usual disjointness condition $w_k'\neq w_l''$ for any $k,l$, 
applied for eigenvalues of $B_1$ used e.g., in \cite[\S3.1.2]{2016arXiv160602002N}.
We have a natural map $(\mathbb A^{(r')}\times\mathbb A^{(r'')})_\mathrm{disj}\to \mathbb A^{(r)}$.

\begin{Proposition}\label{prop:factor}
  We have a factorization isomorphism
  \begin{multline*}
    \left[\GL_{2r}\backslash{\mathbb M}_{\compoundcircdotted}(2r)\right]\times_{\mathbb A^{(r)}}
    (\mathbb A^{(r')}\times\mathbb A^{(r'')})_\mathrm{disj}
    \\
    \cong \left[
      \GL_{2r'}\times \GL_{2r''}\backslash{\mathbb M}_{\compoundcircdotted}(2r')
    \times
      {\mathbb M}_{\compoundcircdotted}(2r'')\right]
      \times_{\mathbb A^{(r')}\times\mathbb A^{(r'')}}
      (\mathbb A^{(r')}\times\mathbb A^{(r'')})_\mathrm{disj},
  \end{multline*}
  where $\left[\ \backslash\ \right]$ denotes a quotient stack.
\end{Proposition}

\begin{proof}
  We decompose $V$ as $V'\oplus V''$ according to grouping of eigenspaces of $B_1$ into
  $\{\pm w_1',\dots, \pm w_{r'}'\}$, $\{\pm w_{r'+1}'',\dots, \pm w_{r}''\}$. We have the corresponding decomposition
  $W\cong W'\oplus W''$ by grouping of eigenvalues of $e_1$. Then the statement follows.
\end{proof}

\begin{Remark}\label{rem:factor_symplectic}
  The factorization in \cref{prop:factor} respects symplectic structures in the following sense.
  Let $L = \GL_{2r'}\times\GL_{2r''}$. After the base change to
  $(\mathbb A^{(r')}\times\mathbb A^{(r'')})_{\mathrm{disj}}$, \cref{prop:factor} means
  ${\mathbb M}_{\compoundcircdotted}(2r)\cong \GL_{2r}\times^{L} Y$, where $Y$ is the base change of
  ${\mathbb M}_{\compoundcircdotted}(2r')\times{\mathbb M}_{\compoundcircdotted}(2r'')$.
  The symplectic form on ${\mathbb M}_{\compoundcircdotted}(2r)$ is induced from
  $d\tr(X(e_1)\, du\, u^{-1})$ by \cref{subsec:symplectic}. On $Y$, both $u$ and $X(e_1)$ are
  block diagonal up to a \emph{constant} permutation matrix, as $W$ is decomposed together with $V_1$.
  Hence its restriction to $Y$ is the sum of the symplectic forms of the two factors.
  Moreover, the tangent space of ${\mathbb M}_{\compoundcircdotted}(2r)$ at a point of $Y$ is the
  orthogonal direct sum of $TY$ and the off-diagonal part of $\gl_{2r}$, where the form on the latter
  is $\pm\tr(B_1[\xi,\eta])$, as $B_1$ is the moment map up to sign. It is nondegenerate, as $B_1$ has no common
  eigenvalues on the two summands. Therefore the symplectic form on
  ${\mathbb M}_{\compoundcircdotted}(2r)$ is determined by those of the factors.

  This is in contrast with the factorization of the usual triangle part in
  \cite[Prop.~3.6]{2016arXiv160602002N}, where $W=\CC$ is not decomposed. Let $w_{i,k}'$, $w_{i,l}''$
  be eigenvalues of $B_i$ on $V_i'$, $V_i''$ \textup($i=1,2$\textup). Then the symplectic form is the sum
  of those of the two factors and
  \begin{equation*}
    -\sum_{i=1,2}\sum_{k,l} \frac{dw_{i,k}'\wedge dw_{i,l}''}{w_{i,k}'-w_{i,l}''}
    +\sum_{k,l} \frac{dw_{1,k}'\wedge dw_{2,l}''}{w_{1,k}'-w_{2,l}''}
    +\sum_{k,l} \frac{dw_{2,k}'\wedge dw_{1,l}''}{w_{2,k}'-w_{1,l}''}.
  \end{equation*}

  When there are no two-way parts, the sum of these $2$-forms over triangle parts is compatible with the
  formula of the Poisson brackets in the coordinates $(w_{i,k},y_{i,k})$ in
  \cite[Prop.~2]{MR1682218}, \cite[Prop.~3.5]{fra}:
  the coefficient of $dw_{i,k}'\wedge dw_{j,l}''/(w_{i,k}'-w_{j,l}'')$ is
  the negative of the $(i,j)$-entry of the Cartan matrix.
  Note that $y_{i,k}$ and $y_{i,l}$ Poisson commute, as the contribution of the terms with $i=j$ is
  absorbed in the factors $w_{i,k}'-w_{i,l}''$ relating $y_{i,k}$ to the coordinates $y'_{i,k}$,
  $y''_{i,l}$ of the factors. See \cite[Lemma~6.11]{2016arXiv160602002N}.
  \begin{NB}
    Consider the case $\mathbb M_{\tri}(0,2)\times\mathbb M_{\tri}(2,0)\tslash \GL_2$. We have eigenvalues $w_1$, $w_2$. Let $u_1$, $u_2$ be the coordinates
    after the factorization, $u_1 = y'$, $u_2 = y''$. The symplectic form is $dw_1 \wedge d\log u_1 + dw_2 \wedge d\log u_2
    -2dw_1\wedge dw_2/(w_1 - w_2)$. We have $2$, as there are two triangle parts. We have
    $\log u_k = \log y_k - \log(w_k - w_l)$, hence we have additional terms
    $-dw_1\wedge d\log(w_1 - w_2) = dw_1 \wedge dw_2/(w_1 - w_2)$ and $-dw_2\wedge d\log(w_2 - w_1) = -dw_2\wedge (-dw_1)/(w_2 - w_1)
    = dw_1 \wedge dw_2/(w_1 - w_2)$. Therefore we have $-2 + 1 + 1 = 0$.
  \end{NB}%
\end{Remark}

\subsection{Second factorization}

Let $\tilde{\mathbb A}^{(r)}$ be a copy of $\mathbb A^{(r)}$, 
and define $\tilde{\mathbb A}^{(r)}\to\mathbb A^{(r)}$ by
$\{ w_1,\dots,w_r\} \mapsto \{ w_1^2,\dots,w_r^2\}$.

Let $\tilde{U}$ be an open subset of $\tilde{\mathbb A}^{(r)}$ given by
\begin{equation}\label{eq:32}
  \tilde{U} \defeq \left\{ \{ w_1,\dots,w_r\} \mid \text{$-w_k \neq w_l$ for any pair $(k,l)$}
  \right\}.
\end{equation}
In particular, $w_k\neq 0$ for any $k$. We consider the restriction
$\tilde{U}\to \mathbb A^{(r)}$ of $\tilde{\mathbb A}^{(r)}\to\mathbb A^{(r)}$.
It can be regarded as choices of square roots of $w_k^2$ for each $k=1$, \dots, $r$
so that we choose the same $w_k$ and $w_l$ when $w_k^2 = w_l^2$, instead of
pairs of the opposite sign.
The map $\tilde{U}\to \mathbb A^{(r)}$ is \'etale, and the fiber is the set of
all possible choices.
We consider the base change ${\mathbb M}_{\compoundcircdotted}(2r)\times_{\mathbb A^{(r)}}\tilde U$.

We fix a decomposition $V_1 = V_1'\oplus V_1''$ with $\dim V_1' = \dim V_1'' = r$,
and an isomorphism $V_1'\cong W$. (Recall $\dim V_1 = 2r = 2\dim W$.)
Let
\begin{equation*}
    \cT \defeq \Iso(V_1', V_1'')\times\gl(V_1'),\quad
    L \defeq \GL(V_1')\times\GL(V_1'').
\end{equation*}
We consider $L$ as a subgroup of $\GL(V_1)$.
It acts on $\cT$ by $(h',h'')\cdot (g,X) = (h'' g h^{\prime-1}, h' X h^{\prime-1})$
for $(h',h'')\in L$, $(g,X)\in\cT$. We have a map
$\cT\to \tilde{\mathbb A}^{(r)}$ by taking eigenvalues of $X$. 
%

We consider the base change
\begin{equation*}
  \cT\times_{\tilde{\mathbb A}^{(r)}}\tilde U
  = \{(g,X)\in\cT \mid \Spec X\cap \Spec(-X)=\emptyset\},
\end{equation*}
where $\tilde U$ is as above, and $\tilde{U}\to\tilde{\mathbb A}^{(r)}$ is the inclusion.

\begin{Proposition}\label{prop:2ndfactor}
  We have a $\GL(V_1)$-equivariant isomorphism
  \begin{equation*}
    \GL(V_1)\times^L \cT
      \times_{\tilde{\mathbb A}^{(r)}}\tilde{U}
    \xrightarrow{\cong}{\mathbb M}_{\compoundcircdotted}(2r)\times_{\mathbb A^{(r)}}
      \tilde{U}
  \end{equation*}
  \begin{NB}
    original version:
  \begin{equation*}
    \Iso(W\oplus W,V_1)\times^L \cT
      \times_{\tilde{\mathbb A}^{(r)}}\tilde{U}
    \xrightarrow{\cong}{\mathbb M}_{\compoundcircdotted}(2r)\times_{\mathbb A^{(r)}}
      \tilde{U}
  \end{equation*}
  \end{NB}%
  given by $[f, (g,X)] \mapsto [B_1, b] = \left[f \left[\begin{smallmatrix}
    X & 0 \\ 0 & - gXg^{-1}
  \end{smallmatrix}\right] f^{-1}, 
  \begin{bmatrix}
    1 & -g^{-1}  
  \end{bmatrix} f^{-1}\right]$.
\end{Proposition}

This is not a \emph{factorization} in the sense that the left hand side is
not a product like \cref{prop:factor}. However, it is an analog of
\cref{prop:factor} as it is induced from grouping of eigenvalues of $B_1$
into $\{ w_k \} \cup \{ -w_k\}$.

\begin{proof}
    We have 
    \begin{equation*}
    \begin{bmatrix}
      b B_1 \\ b
    \end{bmatrix} B_1
    \begin{bmatrix}
      b B_1 \\ b
    \end{bmatrix}^{-1} =
    \begin{bmatrix}
      0 & X^2 \\ \id_r & 0
    \end{bmatrix}.  
    \end{equation*}
    Therefore $(B_1,b)$ is in ${\mathbb M}_{\compoundcircdotted}(2r)$ by \cref{thm:1}. Moreover, eigenvalues of
    $X^2$ are $\{ w_1^2,\dots, w_r^2\}$, hence coincide with the image under $\tilde{U}\to \mathbb A^{(r)}$.
    Moreover, the map is well-defined: the action of $(h',h'')\in L$ on $(f,(g,X))$ gives
    the action of $h'$ on $b$.
    \begin{NB}
      $[f, (g,X)] = [f\circ(h'\oplus h'')^{-1}, (h',h'')\cdot (g,X)]
      \mapsto (f\circ(h'\oplus h'')^{-1}\left[
        \begin{smallmatrix}
          h' X h^{\prime-1} & 0 \\ 0 & - h''gXg^{-1}h^{\prime\prime-1} 
        \end{smallmatrix}\right]
        (h'\oplus h'')\circ f^{-1},
        \begin{bmatrix}
          1 & -h'g^{-1} h^{\prime\prime-1}
        \end{bmatrix}
        (h'\oplus h'')\circ f^{-1})
        = (f\left[\begin{smallmatrix}
        X & 0 \\ 0 & - gXg^{-1}
        \end{smallmatrix}\right] f^{-1},
        h'
        \begin{bmatrix}
        1 & -g^{-1}  
        \end{bmatrix} f^{-1})$. Since we take the quotient by $\GL(W)$ on ${\mathbb M}_{\compoundcircdotted}$,
        this means that the map is well-defined.
    \end{NB}%
    
    Conversely, we define $\left[\begin{smallmatrix}
      0 & e_1 \\ \id & 0
    \end{smallmatrix}\right]$ from a given $(B_1,b)$ as above by \cref{thm:1},
    i.e., $\left[\begin{smallmatrix}
      b B_1 \\ b
    \end{smallmatrix}\right] B_1
    = \left[\begin{smallmatrix}
      0 & e_1 \\ \id & 0
    \end{smallmatrix}\right]
    \left[\begin{smallmatrix}
      b B_1 \\ b
    \end{smallmatrix}\right]$. 
    Then we take the unique square root $X$ of $e_1$ 
    such that $\Spec X$ is given by the $\tilde{U}$-component of the right hand side.
    This is possible by our choice of square roots of eigenvalues of $e_1$.
    \begin{NB}
      Write the generalized eigenspace decomposition $W = \bigoplus W_\lambda$,
      where $\lambda$ is an eigenvalue of $e_1$. Because $c\cap (-c)=\emptyset$, we have
      exactly one of square roots of $\lambda$ is in $c$. We call it $\sqrt{\lambda}$.
      On $W_\lambda$, $e_1$ is $\lambda(1+N)$ where $N$ is nilpotent. Then we set
      $X$ as $\sqrt{\lambda}\sqrt{1+N}$. Since $N$ is nilpotent, it is well-defined.
      Since any square root $X$ commutes with $e_1 = X^2$, $X$ respects each $W_\lambda$.
      By our choice of spectrum, $\sqrt{\lambda}^{-1}X|_{W_\lambda}$ is a unipotent square root
      of the unipotent matrix $1+N$. Such a square root is unique.
    \end{NB}%
    
    \begin{NB}
      Original argument:

    Then we send $(B_1, b)$ to $[f, (1, X)]$ where $f = \begin{bmatrix}
      b B_1 \\ b
    \end{bmatrix}^{-1}$.
    \begin{NB2}
      $\begin{bmatrix}
      b B_1 \\ b
    \end{bmatrix}$ is in $\Iso(V_1, W\oplus W)$. 
    \end{NB2}%
    \begin{NB2}
      Recall $\GL(W)$ action on $(B_1, b)$ is given by $(B_1, hb)$.
      Then $h X h^{-1}$ is the unique square root of $h e_1 h^{-1}$. Therefore,
      $(B_1,hb)$ is sent to $[f (h^{-1}\oplus h^{-1}), (1, h X h^{-1})]
      = [f, (h^{-1}h, X)] = [f, (1, X)]$. Therefore, it is well-defined.
    \end{NB2}%
    \end{NB}%
  We regard $X\in\gl(V_1')$ by the fixed isomorphism $V_1'\cong W$.
  By \cref{thm:1} $\left[\begin{smallmatrix}
    b B_1 \\ b
  \end{smallmatrix}\right]$ is an isomorphism from $V_1$ to $W\oplus W = V_1'\oplus V_1'$.
  Since $X$ is invertible by our assumption, 
  $\left[\begin{smallmatrix}
    X^{-1} & \id \\ X^{-1} & -\id 
  \end{smallmatrix}\right]
  \left[\begin{smallmatrix}
    b B_1 \\ b
  \end{smallmatrix}\right]$
  is an isomorphism.
  We further choose an isomorphism $g\in\Iso(V_1',V_1'')$, hence
  $\frac12\left[\begin{smallmatrix}
    X^{-1} & \id \\ gX^{-1} & -g 
  \end{smallmatrix}\right]
  \left[\begin{smallmatrix}
    b B_1 \\ b
  \end{smallmatrix}\right]$
  is an isomorphism from $V_1$ to $V_1'\oplus V_1'' = V_1$.
  Let $f$ be its inverse, and we define the map by $[B_1,b]\mapsto [f, (g,X)]$.
  Since we take the quotient by $L$, it does not matter which $g$ we choose.
  \begin{NB}
    Let us replace $g$ by $h'' g$ for $h''\in\GL(V_1)$. Then $f$ is replaced
    by $f \left[\begin{smallmatrix}
      \id & 0 \\ 0 & h^{\prime\prime-1}
    \end{smallmatrix}\right]$. Then $[f,(g,X)] = [f\left[\begin{smallmatrix}
      \id & 0 \\ 0 & h^{\prime\prime-1}
    \end{smallmatrix}\right], (h'' g, X)]$.
  \end{NB}%
  We have
  \begin{equation*}
    \begin{split}
    & f^{-1} B_1 =
      \begin{bmatrix}
        X & 0 \\ 0 & -g X g^{-1}
      \end{bmatrix} f^{-1},
    \\
    & 
      \begin{bmatrix}
        1 & -g^{-1}
      \end{bmatrix}f^{-1} = b.
    \end{split}
  \end{equation*}
  \begin{NB}
    \begin{equation*}
      \begin{split}
        f^{-1} B_1
        &= \frac12
          \begin{bmatrix}
            X^{-1} & \id \\ gX^{-1} & -g
          \end{bmatrix}
          \begin{bmatrix}
            b B_1 \\ b
          \end{bmatrix}
          B_1 \\
        &= \frac12
          \begin{bmatrix}
            X & 0 \\ 0 & -g X g^{-1}
          \end{bmatrix}
          \begin{bmatrix}
            X^{-1} & \id \\ gX^{-1} & -g
          \end{bmatrix}
          \begin{bmatrix}
            bB_1 \\ b
          \end{bmatrix} \\
        &= \begin{bmatrix}
          X & 0 \\ 0 & -g X g^{-1}
        \end{bmatrix} f^{-1}.
      \end{split}
    \end{equation*}
    \begin{equation*}
      \begin{split}
        \begin{bmatrix}
          1 & -g^{-1}
        \end{bmatrix}f^{-1}
        &= \begin{bmatrix}
          1 & -g^{-1}
        \end{bmatrix}
          \frac12
          \begin{bmatrix}
            X^{-1} & \id \\ gX^{-1} & -g
          \end{bmatrix}
          \begin{bmatrix}
            b B_1 \\ b
          \end{bmatrix} \\
        &= b.
      \end{split}
    \end{equation*}
  \end{NB}%
  Therefore, $[B_1,b]\mapsto [f, (g,X)]$ is the inverse to the map defined above.
\end{proof}

\begin{Remark}\label{rem:2ndfactor_symplectic}
  The isomorphism in \cref{prop:2ndfactor} respects symplectic structures as in \cref{rem:factor_symplectic}.
  We write $u = \left[\begin{smallmatrix} bB_1 \\ b\end{smallmatrix}\right]
  = \left[\begin{smallmatrix} X & X \\ \id & -\id\end{smallmatrix}\right]
  \left[\begin{smallmatrix} \id & 0 \\ 0 & g^{-1}\end{smallmatrix}\right] f^{-1}$. Then we have
  \begin{equation*}
    \tr(X(e_1)\,du\,u^{-1}) = \tr(X g^{-1}dg)
    - \tr\left(\left[\begin{smallmatrix} X & 0 \\ 0 & -gXg^{-1}\end{smallmatrix}\right] f^{-1}df\right).
  \end{equation*}
  Here the contribution of the first matrix 
  $\left[\begin{smallmatrix} X & X \\ \id & -\id\end{smallmatrix}\right]$
  is $\frac12\tr(dX) - \frac12\tr(dX) = 0$.
  \begin{NB}
    Note $\left[\begin{smallmatrix} X & X \\ \id & -\id\end{smallmatrix}\right]^{-1} X(e_1)
    \left[\begin{smallmatrix} X & X \\ \id & -\id\end{smallmatrix}\right] = 
    \left[\begin{smallmatrix} X & 0 \\ 0 & -X\end{smallmatrix}\right]$. 
  \end{NB}%
  Therefore the restriction of the symplectic form to $\cT$ \textup($f=\id$\textup) is the standard one
  $d\tr(X g^{-1}dg)$ on $\cT\cong T^*\GL_r$, and the symplectic form is determined by it and the moment map
  $B_1$, as $B_1$ has no common eigenvalues on $V_1'$ and $V_1''$ over $\tilde U$.
\end{Remark}

\subsection{Fibers of the moment map}

Let $\psi\colon{\mathbb M}_{\compoundcircdotted}(2r)\to\gl_{2r}$ given by $B_1$.

\begin{Proposition}\label{prop:fiber_dim}
  Let $\mathbb O$ be a conjugacy class in $\gl_{2r}$. Then $\dim \psi^{-1}(\mathbb O) = 
  \frac12 (\dim {\mathbb M}_{\compoundcircdotted}(2r)+\dim\mathbb O)$.
\end{Proposition}

\begin{proof}
  If eigenvalues of $B_1\in\mathbb O$ can be grouped into several parts as in \cref{subsec:factor}, 
  we can reduce the computation of dimension of $\psi^{-1}(\mathbb O)$
  to computation for each factor in \cref{prop:factor}. Therefore, we may assume either (a) eigenvalues of $B_1$ are $\{ w, -w\}$ with $w\neq 0$,
  or (b) $B_1$ is nilpotent.

  Recall that $B_1$ is conjugate to $X(e_1)$ by \cref{thm:1}, and the characteristic polynomial of $B_1$ is $p(t^2)$ if $p(t)$ is the characteristic polynomial of $e_1$.
  In particular, $p(t) = (t - w^2)^r$ in case (a) and $p(t) = t^r$ in case (b). 
  
  Set $w=0$ in case (b) for brevity.
  Let $\lambda$ denote the partition of $r$ corresponding to $e_1$ in either case. 
  \begin{Claim}
    Both $w$ and $(-w)$-generalized eigenspaces of $X(e_1)$ have the partition $\lambda$ in case (a). In case (b),  $X(e_1)$ is nilpotent and has the partition $2\lambda = (2\lambda_1,2\lambda_2,\dots)$ if $\lambda = (\lambda_1,\lambda_2,\dots)$.
  \end{Claim}

  We consider $W$ as a $\CC[s]$-module by letting $s$ act by $e_1$. Then $W\cong \bigoplus \CC[s]/(s-w^2)^{\lambda_i}$ if $\lambda = (\lambda_1,\lambda_2,\dots)$.
  On the other hand, we consider $W\oplus W$ as a $\CC[t]$-module by letting $t$ act by $X(e_1)$. Then $W\oplus W \cong W\otimes_{\CC[s]}\CC[t]$ where $s = t^2$.
  \begin{NB}
    $w\oplus 0\mapsto w\otimes 1$, $0\oplus w \mapsto w\otimes t$.
  \end{NB}%
  Then 
  \begin{equation*}
    W\oplus W\cong \bigoplus \CC[t]\otimes_{\CC[s]} \CC[s] / (s-w^2)^{\lambda_i}
    \cong \bigoplus \CC[t]/(t-w)^{\lambda_i}(t+w)^{\lambda_i}.
  \end{equation*}
  If $w\neq 0$, i.e., in case (a), this is isomorphic to 
  $\bigoplus \CC[t]/(t-w)^{\lambda_i}\oplus \CC[t]/(t+w)^{\lambda_i}$. If $w=0$, this is nothing but
  $\bigoplus \CC[t]/t^{2\lambda_i}$. The claim is clear from this description.

  Let us continue the proof of \cref{prop:fiber_dim}. Let $\mathbb O^W$ be the conjugacy class of $e_1$ so that
  the conjugacy class $\mathbb O$ is obtained from $\mathbb O^W$ as in the claim. We have
  \begin{equation*}
    \psi^{-1}(\mathbb O) \cong 
    \GL_{2r}\times^{\GL_r}\, \mathbb O^W.
  \end{equation*}
  Therefore $\dim\psi^{-1}(\mathbb O) = \dim \mathbb O^W + 3r^2$.

  In both cases, the dimension of the
  stabilizer of $e_1$ is $\sum_j (\lsp{t}\lambda_j)^2$, where $\lsp{t}\lambda = (\lsp{t}{\lambda_1},\lsp{t}\lambda_2,\dots)$ is the transposed partition.
  See e.g., \cite[6.1.3]{MR1251060}.
  We have $\dim\psi^{-1}(\mathbb O) = 4r^2 - \sum_j (\lsp{t}\lambda_j)^2$.

  Let us consider the dimension of the stabilizer of $X(e_1)$. In case (a), it is the sum of contributions from $w$-generalized eigenspace and $(-w)$-generalized eigenspace.
  Both contribute by $\sum_j (\lsp{t}\lambda_j)^2$, hence $2\sum_j (\lsp{t}\lambda_j)^2$ in total.
  In case (b), the corresponding partition is $2\lambda$. Its transpose is $(\lsp{t}\lambda_1,\lsp{t}\lambda_1, \lsp{t}\lambda_2, \lsp{t}\lambda_2,\dots)$. 
  Therefore, the dimension of the stabilizer is again $2\sum_j (\lsp{t}\lambda_j)^2$.
  Since $\dim {\mathbb M}_{\compoundcircdotted} = 4r^2$, we have
  $\dim {\mathbb M}_{\compoundcircdotted} + \dim\mathbb O = 8r^2 - 2\sum_j (\lsp{t}\lambda_j)^2$.
  Hence the assertion follows.
\end{proof}

\subsection{Type \texorpdfstring{$\mathrm{D}_\ell$}{Dl} surface}\label{subsec:Dell}

We consider the bow variety given by the following diagram
\begin{equation}\label{eq:23}
  \begin{tikzcd}[column sep=small,baseline=(current  bounding  box.center)]
    &
    V_0 \arrow[shift left=1,rr,"C_1"]
    \arrow[out=120,in=60,loop,looseness=3, "B_0"]
    &&
    V_1 \arrow[shift left=1,ll,"D_1"] \arrow[shift left=1,rr,"C_2"]
    &&
    \cdots \arrow[shift left=1,ll,"D_2"] \arrow[shift left=1,rr,"C_\ell"]
    &&
    V_\ell \arrow[shift left=1,ll,"D_\ell"]
    \arrow[out=120,in=60,loop,looseness=3, "B_\ell"]
    \arrow[dr,"b"']
    &
    \\
    \CC \arrow[ur,"a"'] &&&&&&&& |[draw,circle,inner sep=.8pt]| W
  \end{tikzcd}
\end{equation}
with $\dim V_i = 2$ ($i=0,\dots,\ell$), $\dim W = 1$.

Let $\cM$ be the symplectic reduction of
${\mathbb M}_{\tri}(0,V_0,\CC)\times\prod_{i=1}^\ell {\mathbb M}_{\two}(V_{i-1},V_i)\times
{\mathbb M}_{\tri}(V_\ell,0,W)$  
by $\prod_{i=0}^\ell \GL(V_i)\times\GL(W)$.
In other words, $\cM = {\mathbb M}_{\tri}(0,V_0,\CC)\times\prod_{i=1}^\ell {\mathbb M}_{\two}(V_{i-1},V_i)\times
{\mathbb M}_{\compoundcircdotted}(V_\ell)\tslash\prod_{i=0}^\ell \GL(V_i)$.
We circled $W$ in the diagram to indicate that we take the symplectic reduction with respect to $\GL(W)$ as well.

It is known that the Coulomb branch $\cM_C(\SL_2,\bN)$ associated with the direct sum $\bN=(\CC^2)^{\oplus \ell}$ of $\ell$ copies
of the vector representation of $\SL_2$ is the symplectic reduction of the Coulomb branch $\cM_C(\GL_2, \bN)$
of the corresponding $\GL_2$ gauge theory by the $\CC^\times$-action, where $\CC^\times$ is the dual of
$\GL_2/\SL_2 \xrightarrow[\det]{\cong} \CC^\times$ \cite[Prop.~3.18]{2016arXiv160103586B}. By the identification of
$\cM_C(\GL_2, \bN)$ with a bow variety in \cite[Th.~6.18]{2016arXiv160602002N} together with the identification
of $\CC^\times$-action in \cite[Prop.~6.21]{2016arXiv160602002N}, we see that the above bow variety is isomorphic to
$\cM_C(\SL_2,\bN)$.
It is known that this Coulomb branch is the type $\mathrm{D}_\ell$ surface \cite[Lemma~6.9]{2016arXiv160103586B}.
When $\ell\ge 4$, we apply the Hanany-Witten transition as in \cref{subsec:typeD_with_no_framing}
to identify $\cM$ with a quiver variety of type $\mathrm{D}_\ell$:
\begin{equation*}
  \begin{tikzpicture}[baseline=(v1.base), xscale=1.2]
    \node[GL,circle] at (0,1) (v1) {};
    \node[above] at (v1.north) {$1$};
    \node[GL,circle] at (1,1) (v2) {};
    \node[above] at (v2.north) {$2$};
    \draw[thick] (v1) -- (v2);
    \node[GL,rectangle] at (1,0) (w2) {};
    \node[below] at (w2.south) {$1$};
    \draw[thick] (v2) -- (w2);
    \node at (1.5,1) (v2') {};
    \draw[thick] (v2) -- (v2'.east);
      \node[GL,circle] at (3,1) (vn-2) {};
      \node[above] at (vn-2.north) {$2$};
      \node at (2.5,1) (vn-2') {};
      \draw[thick] (vn-2.west) -- (vn-2'.west);
      \draw[dotted,thick] (vn-2'.west) -- (v2'.east);
      \node[GL,circle] at (3,0) (vn-1) {};
      \node[below] at (vn-1.south) {$1$};
      \draw[thick] (vn-1) -- (vn-2);
      \node[GL,circle] (vn) at (4,1) {};
      \node[above] at (vn.north) {$1$};
      \draw[thick] (vn) -- (vn-2.east);
  \end{tikzpicture}
\end{equation*}
It is known that this gives the type $\mathrm{D}_\ell$ surface \cite{Kr}.

Let us see the isomorphism with the type $\mathrm{D}_\ell$ surface directly.

%
We have
\begin{equation*}
  \begin{gathered}
    B_0 = - D_1 C_1, \quad C_i D_i = D_{i+1} C_{i+1} \quad (i=1,\dots,\ell-1),\\
    C_\ell D_\ell = - B_\ell,\qquad
    \tr B_\ell = 0,  
  \end{gathered}
\end{equation*}
from the moment map equations. Note that $B_\ell = u^{-1}X u$ with $X = \left[\begin{smallmatrix}
    0 & e_1 \\ 1 & e_2
\end{smallmatrix}\right]$ by \cref{thm:1}, hence $\tr B_\ell = e_2$.
We denote by $\widetilde{\cM}$ the symplectic reduction, as above, but without the $\GL(W)$-action,
and imposing the remaining moment map equation $\tr B_\ell = 0$.

Suppose that $\delta \defeq \det B_\ell$ is nonzero. Then $B_\ell$ has two distinct eigenvalues $\pm w$ with $w^2 = -\delta$.
Let $\tilde{\mathbb A}
\to \mathbb A$ be the branched double cover given by $w\mapsto \delta = -w^2$.
We define functions $y^-$, $y^+$ on $\widetilde{\cM}\times_{\mathbb A}\tilde{\mathbb A}$ by
\begin{equation}\label{eq:24}
  y^- \begin{NB}
    = y (\text{original})
  \end{NB}%
  = b (B_\ell - w) C_\ell \dots C_1 a, \qquad 
  y^+ \begin{NB}
    = y' (\text{original})
  \end{NB}%
  = b (B_\ell + w) C_\ell \dots C_1 a.
\end{equation}
These definitions are motivated by a similar modification in \cite[\S{}Model]{FHN}
of $y$-coordinates in \cite[\S6.5]{2016arXiv160602002N}.
The ratio $y^-/y^+$ is invariant under the $\GL(W)$-action, hence descends to a rational function on $\cM\times_{\mathbb A}{\tilde{\mathbb A}}$.
We set
\begin{equation*}
  (\xi,\eta) \defeq 
  \left(\frac1{4w}\left(
    w^\ell \frac{y^+}{y^-} - (-w)^\ell \frac{y^-}{y^+}
  \right),
    \frac1{4w^2}\left(
      w^\ell\frac{y^+}{y^-} + (-w)^\ell \frac{y^-}{y^+} - 2\delta_{0\ell}
    \right)
  \right)
\end{equation*}
Since $\xi$, $\eta$ are invariant under the exchange of $w\leftrightarrow -w$ and $y^-\leftrightarrow y^+$,
they descend to rational functions on $\cM$.

If $\ell > 0$
, we have $\xi^2 \begin{NB}
= \frac{w^{2\ell-2}}{16}\left(\frac{y^{+ 2}}{(y^-)^2} + \frac{(y^-)^2}{y^{+ 2}}
 - 2(-1)^\ell\right)
 = \frac{w^{2\ell-2}}{16}\left(\left(\frac{y^+}{y^-} + (-1)^\ell\frac{y^-}{y^+}\right)^2
  - 4 (-1)^\ell\right)
\end{NB}%
= -\delta \eta^2 + \frac14\delta^{\ell-1}$.
%
If $\ell = 0$, we have $\xi^2
\begin{NB}
  = \frac1{16w^{2}} \left(\frac{y^{+ 2}}{(y^-)^2} + \frac{(y^-)^2}{y^{+ 2}} - 2\right)
  = \frac1{16w^{2}} \left(\frac{y^+}{y^-} + \frac{y^-}{y^+} - 2\right)\left(\frac{y^+}{y^-} + \frac{y^-}{y^+} + 2\right)
\end{NB}%
= \eta(- \delta \eta + 1)$.

\begin{NB}
  By factorization, $\frac{y^+}y^-$ might be changed to $\frac{y^+}{y^-} f$ for an
  invertible function $f$. The above computation still works with $f$, putting
  $f$ to $\frac{y^+}y^-$, $f^{-1}$ to $\frac{y^-}{y^+}$. Moreover $\xi^2 = - \delta\eta^2 + \frac14\delta^{\ell-1}$
  holds for original if and only if it holds after introducing $f$. 
\end{NB}%

\begin{Proposition}\label{prop:Dell}
  Functions $\xi$, $\eta$, $\delta$ define an isomorphism between $\cM$ and
  the type $\mathrm{D}_\ell$ surface, given by $\xi^2 = -\delta\eta^2 + \eta$ \textup($\ell=0$\textup) and
  $\xi^2 = -\delta\eta^2 + \frac14\delta^{\ell-1}$ \textup($\ell> 0$\textup). 
\end{Proposition}

\begin{proof}
%
By the action of $\GL(V_0)$ and $\GL(V_\ell)$, we can normalize $B_0$ and $B_\ell$ as
$X = \left[\begin{smallmatrix}
  0 & -\delta \\ 1 & 0
\end{smallmatrix}\right]$ and
$a = \left[\begin{smallmatrix}
    1 \\ 0
\end{smallmatrix}\right]$, $b = \left[\begin{smallmatrix}
    0 & 1
\end{smallmatrix}\right]$.
Thus $\cM$ is the space of $\{(\delta,C_i,D_i)_{i=1}^\ell\}$ satisfying
$C_i D_i = D_{i+1} C_{i+1}$ ($i=1,\dots,\ell-1$), $D_1 C_1 = -X$, $C_\ell D_\ell = -X$, up to the action of 
$\prod_{i=1}^{\ell-1} \GL(V_i)\times \CC^\times$, where $\CC^\times$ is the center of $\GL(V_\ell)$.
When $\ell = 0$, $\cM = \{ (\delta, g)\in\CC\times\GL(V_0) \mid gX = Xg\}/\CC^\times$, where $g$ appears
as coordinate change of $V_0$ between the left and right triangles.

We define $C_{\ell\cdots 1} \defeq C_\ell C_{\ell-1}\dots C_1$ and $D_{1\cdots\ell} \defeq D_1 D_2\dots D_\ell$ when $\ell > 0$,
and $C_{\ell\cdots 1} = g$, $D_{1\cdots\ell} = g^{-1}$ when $\ell = 0$. Then we have $X C_{\ell\cdots 1} = C_{\ell\cdots 1} X$ and $X D_{1\cdots\ell} = D_{1\cdots\ell} X$.
Since $X$ is a regular matrix, $C_{\ell\cdots 1}$ and $D_{1\cdots\ell}$ are polynomials in $X$, i.e., of the form
$u + v X = \left[\begin{smallmatrix}
    u & -v\delta \\ v & u
  \end{smallmatrix}\right]$ for some constants $u$, $v$.

When $\delta = -w^2\neq 0$, we have $b C_{\ell\cdots 1} a = \frac1{2w}(y^+- y^-)$, $b B_\ell C_{\ell\cdots 1} a = \frac12(y^- + y^+)$.
Since $C_{\ell\cdots 1}$ is a polynomial in $X$, we have
\begin{equation}\label{eq:33}
  C_{\ell\cdots 1} = \begin{bmatrix}
    b B_\ell C_{\ell\cdots 1} a & - \delta b C_{\ell\cdots 1} a\\
    b C_{\ell\cdots 1} a & b B_\ell C_{\ell\cdots 1} a
  \end{bmatrix} 
   = \begin{bmatrix}
    \frac12(y^- + y^+) & \frac{w}2(y^+ - y^-) \\ \frac1{2w}(y^+ - y^-) & \frac1{2}(y^- + y^+)
  \end{bmatrix}.
\end{equation}
Note that $\det C_{\ell\cdots 1} = y^- y^+$.
\begin{NB}
We can write
\begin{equation*}
  C_{\ell\cdots 1} = u + v X = \begin{bmatrix}
    u & -v\delta \\ v & u
  \end{bmatrix}, \quad 
  D_{1\cdots\ell} = u' + v' X = \begin{bmatrix}
    u' & -v'\delta \\ v' & u'
  \end{bmatrix}
\end{equation*}
for functions $u,v,u',v'$, which are regular everywhere in $\widetilde{\cM}$.
The space of functions invariant under $\prod_{i=1}^{\ell-1} \GL(V_i)$ is
generated by $\delta$ and matrix entries of $C_{\ell\cdots 1}$ and $D_{1\cdots\ell}$, i.e., $u$, $v$, $u'$, $v'$ from the moment map equations.
The action of $h\in\CC^\times$ is given by $(u,v,u',v') \mapsto (h u, h v, h^{-1} u', h^{-1} v')$.
Therefore, $\CC[\cM]$ is generated by $\delta$, $u u'$, $v v'$, $u v'$, $v u'$.
\end{NB}%

From the moment map equations, we have $C_{\ell\cdots 1} D_{1\cdots\ell} = (C_\ell D_\ell)^\ell = (-X)^\ell$, i.e., 
\begin{equation*}
  \begin{bmatrix}
    \frac12(y^- + y^+) & \frac{w}2(y^+ - y^-) \\ \frac1{2w}(y^+ - y^-) & \frac1{2}(y^- + y^+)
  \end{bmatrix}
  D_{1\cdots\ell}
  = \begin{cases}
    \begin{bmatrix}
      (-\delta)^{\ell/2} & 0 \\ 0 & (-\delta)^{\ell/2}
    \end{bmatrix} & \text{if $\ell$ is even},\\
    - \begin{bmatrix}
      0 & (-\delta)^{(\ell+1)/2} \\ (-\delta)^{(\ell-1)/2} & 0
    \end{bmatrix} & \text{if $\ell$ is odd}.  
  \end{cases} 
\end{equation*}
Therefore
\begin{equation}\label{eq:34}
    D_{1\cdots\ell} = 
    \begin{cases}
    \frac1{2y^-y^+}\begin{bmatrix}
      w^{\ell}(y^-+y^+) & -w^{\ell+1}(y^+-y^-)
      \\
      -w^{\ell-1}(y^+-y^-) & w^{\ell}(y^-+y^+)
    \end{bmatrix} & \text{if $\ell$ is even}
    \\
    \frac1{2y^-y^+}\begin{bmatrix}
      w^{\ell}(y^+-y^-)& -w^{\ell+1}(y^-+y^+)
      \\
      -w^{\ell-1}(y^-+y^+)& w^{\ell}(y^+-y^-)
    \end{bmatrix} & \text{if $\ell$ is odd}.
    \end{cases}
\end{equation}

Note that matrix elements of $C_{\ell\cdots 1}$, $D_{1\cdots\ell}$ are regular functions on $\widetilde{\cM}$.
By Le~Bruyn-Procesi \cite{MR958897}, we can check that $\CC[\widetilde{\cM}]$ is generated by $\delta$ and those matrix entries.
Under the $\GL(W)=\CC^\times$-action, matrix elements of $C_{\ell\cdots 1}$ have weight $1$, those of $D_{1\cdots\ell}$ have weight $-1$,
and $\delta$ is invariant. Thus $\CC[\cM]$ is generated by $\delta$ and products of matrix elements of
$C_{\ell\cdots 1}$ and $D_{1\cdots\ell}$. Looking at entries of $C_{\ell\cdots 1}$ and $D_{1\cdots\ell}$, we see that $\delta$, $\eta$ and $\xi$ are
defined everywhere on $\cM$, and moreover, they generate $\CC[\cM]$:
\begin{NB}
  $(C_{\ell\cdots 1})_{11}(D_{1\cdots\ell})_{11} = \frac{w^\ell}{4y^-y^+}(y^-+y^+)^2$ ($\ell$ even),
  $=\frac{w^\ell}{4y^-y^+}(y^{+ 2}-(y^-)^2)$ ($\ell$ odd),
  $(C_{\ell\cdots 1})_{11}(D_{1\cdots\ell})_{21} = -\frac{w^{\ell-1}}{4y^-y^+}(y^{+ 2}-(y^-)^2)$ ($\ell$ even),
  $=-\frac{w^{\ell-1}}{4y^-y^+}(y^-+y^+)^2$ ($\ell$ odd),
  $(C_{\ell\cdots 1})_{21}(D_{1\cdots\ell})_{11} = \frac{w^{\ell-1}}{4y^-y^+}(y^{+ 2}-(y^-)^2)$ ($\ell$ even),
  $=\frac{w^{\ell-1}}{4y^-y^+}(y^{+}-y^-)^2$ ($\ell$ odd),
  $(C_{\ell\cdots 1})_{21}(D_{1\cdots\ell})_{21} = -\frac{w^{\ell-2}}{4y^-y^+}(y^+-y^-)^2$ ($\ell$ even),
  $=-\frac{w^{\ell-2}}{4y^-y^+}(y^{+ 2} - (y^-)^2)$ ($\ell$ odd).
\end{NB}%
\begin{equation*}
  \renewcommand{\arraystretch}{1.4}
  \begin{array}{c|c|c|c}
    & \ell=0 & \ell>0\ \text{even} & \ell\ \text{odd}\\ \hline
    (C_{\ell\cdots 1})_{11}(D_{1\cdots\ell})_{11} & 1-\delta\eta & -\delta\eta+\tfrac12(-\delta)^{\ell/2} & -\delta\eta\\
    (C_{\ell\cdots 1})_{11}(D_{1\cdots\ell})_{21} & -\xi & -\xi & -\xi-\tfrac12(-\delta)^{(\ell-1)/2}\\
    (C_{\ell\cdots 1})_{21}(D_{1\cdots\ell})_{11} & \xi & \xi & \xi-\tfrac12(-\delta)^{(\ell-1)/2}\\
    (C_{\ell\cdots 1})_{21}(D_{1\cdots\ell})_{21} & -\eta & -\eta+\tfrac12(-\delta)^{(\ell-2)/2} & -\eta
  \end{array}
\end{equation*}
Therefore $\cM$ is a closed subscheme of the type $\mathrm{D}_\ell$ surface.

The type $\mathrm{D}_\ell$ surface is reduced and irreducible. It is also easy to see that the image of the
closed embedding $\cM$ into the type $\mathrm{D}_\ell$ surface contains a dense open subset
$\{\delta\neq 0\}$, by determining $\delta$, $C_i$, $D_i$ from $y^-$ and $y^+$. Therefore, the morphism $\cM\to D_\ell$ is an isomorphism.
\end{proof}

For later use, we introduce the following functions on 
$\cM\times_{\mathbb A}\tilde{\mathbb A}$:
\begin{equation}\label{eq:25}
  s_\pm \defeq (-1)^\ell\left(\pm 2w \xi + 2w^2 \eta + \delta_{\ell0}\right)
  = (\mp w)^\ell \left(\frac{y^+}{y^-}\right)^{\pm 1}.
\end{equation}
Note that $s_\pm$ is regular even at $w = 0$, unlike $y^+/y^-$, 
as $\xi$, $\eta$, $w$ are regular over $\cM\times_{\mathbb A}\tilde{\mathbb A}$.
We have $s_+ s_- = \delta^\ell = (-w^2)^\ell$.

The rest of this subsection is to identify $s_\pm$ with explicit
functions on the Coulomb branch $\cM_C(\SL_2,\bN=(\CC^2)^{\oplus\ell})$.
Let $\bT\subset \SL_2$ be the diagonal torus, whose Lie algebra $\mathfrak{t}$
has coordinate $w$ such that $\{ \pm 2w\}$ are roots.
Let $w^*$ be the cocharacter with $\langle w^*, 2w\rangle = 2$.
We consider the variety of triples $\cR_{\bT,\bN}$ for $(\bT,\bN)$ and
define $\sfs_\pm$ as the fundamental class $[\pi^{-1}(\pm w^*)]$,
where $\pi\colon \cR_{\bT,\bN}\to\Gr_\bT$ is the natural projection 
to the affine Grassmannian of $\bT$.
We consider its image $\iota_*(\sfs_\pm)$ under the pushforward homomorphism
$\iota_*\colon H^{\bT(\cO)}_*(\cR_{\bT,\bN})\to H^{\SL_2(\cO)}_*(\cR_{\SL_2,\bN})\otimes_{H^*_{\SL_2}(\mathrm{pt})}
H^*_{\bT}(\mathrm{pt})$.

\begin{Lemma}\label{lem:Dell-classes}
  We have
  \begin{equation*}
    s_\pm = 
    \iota_*(\sfs_\pm)
  \end{equation*}
  under the isomorphism 
  \(
    \CC[\cM_C(\SL_2,\bN)\times_{\mathbb A}\tilde{\mathbb A}]\cong
    H^{\SL_2(\cO)}_*(\cR_{\SL_2,\bN})\otimes_{H^*_{\SL_2}(\mathrm{pt})}
  H^*_{\bT}(\mathrm{pt}).
  \)
\end{Lemma}

This result was proved in \cite[\S{}Monopole operators in rank 1]{FHN} by
a different argument, based on 
\cite[Th.~A.13]{2016arXiv160403625B}, but corrected after
\cite[Lemma~2.2]{shen2026quantizedcoulombbranchesseparated}.

\begin{proof}
  Recall that $\cM_C(\SL_2,\bN)$ is the symplectic reduction of
  $\cM_C(\GL_2,\bN)$ by the action of the dual $\CC^\times$ of $\GL_2/\SL_2\cong\CC^\times$.
  We identify $\cM_C(\GL_2,\bN)$ with the bow variety of \eqref{eq:23} with
  $\CC^\times = \GL(W)$. The coordinates $y_{i,k} = b\prod_{l\neq k} (B_\ell-w_l)C_{\ell\cdots 1} a$
  of \cite[\S6.5]{2016arXiv160602002N} ($i=1$, $k=1,2$) are nothing but our $y^+$ ($k=1$), $y^-$ ($k=2$)
  when $(w_1,w_2) = (w, -w)$. Here $w_1$, $w_2$ are eigenvalues of $B_\ell$.
  
  We introduce varieties of triples $\cR_{\GL_2,\bN}$, $\cR_{\bT_{\GL},\bN}$,
  where $\bT_{\GL}\cong (\CC^{\times})^2$ is the maximal torus of $\GL_2$ containing $\bT$.
  We identify $w_1$, $w_2$ with coordinates of the Lie algebra $\mathfrak{t}_{\GL}$
  such that $\{ \pm (w_1 - w_2)\}$ are roots. We introduce cocharacters
  $w_1^*$, $w_2^*$ by $\langle w_k^*, w_l\rangle = \delta_{kl}$.
  We use the same notation $\iota_*$, $\pi$ as above for corresponding maps
  in the $\GL_2$ setting.
  %
  By \cite[\S6.8.1]{2016arXiv160602002N}, $y_{i,k}$ is identified with the
  fundamental class $[\pi^{-1}(w_k^*)]$ 
  under the identification
  $\CC[\cM_C(\GL_2,\bN)\times_{\mathbb A^{(2)}}\mathbb A^2]\cong H^{\GL_2(\cO)}_*(\cR_{\GL_2,\bN})
  \otimes_{H^*_{\GL_2}(\mathrm{pt})} H^*_{\bT_{\GL}}(\mathrm{pt})$.

  Let us consider the fundamental class $[\pi^{-1}(-w_k^*)]$. By \cite[Th.~4.1]{2016arXiv160103586B},
  $y_{i,k}[\pi^{-1}(-w_k^*)] = w_k^\ell$.
  Therefore 
  \[ 
    (y^-)^{-1} = y_{1,2}^{-1} = w_2^{-\ell} [\pi^{-1}(-w_2^*)]
    = (-w)^{-\ell} [\pi^{-1}(-w_2^*)]
  \]
  at $(w_1,w_2) = (w, -w)$.
  
  Through the embedding $\Gr_{\bT}\to \Gr_{\bT_{\GL}}$, $w^*$ is identified with $w_1^* - w_2^*$.
  Since
  \[
    [\pi^{-1}(w_1^*)][\pi^{-1}(-w_2^*)] = [\pi^{-1}(w_1^*-w_2^*)] = \sfs_+
  \]
  by \cite[Th.~4.1]{2016arXiv160103586B},
  we have $y^+ / y^- = (-w)^{-\ell} \sfs_+$. Therefore $s_+ = 
  \iota_*(\sfs_+)$ holds over $w\neq 0$. Since both are regular functions on 
  $\cM_C(\SL_2,\bN)\times_{\mathbb A}\tilde{\mathbb A}$, it holds everywhere.
  
  The same argument shows $y^- / y^{+} = w^{-\ell} \sfs_-$.
\end{proof}

\section{Coulomb branches}\label{sec:Coulomb}

\subsection{\texorpdfstring{$\sigma$}{σ}-quiver gauge theory}

We consider another variant of a framed quiver gauge theory:
\begin{equation}\label{eq:26}
    \begin{tikzpicture}[baseline=(vn.base),xscale=-1.5]
      \node[Sp,circle] at (0,1) (vn) {};
      \node[above] at (vn.north) {$2\bv_{N}$};
      \node[SO,rectangle] at (0,0) (wn) {};
      \node[below] at (wn.south) {$2\bw_{N}$};
      \draw[thick] (vn) -- (wn);
      \node[GL,circle] at (1,1) (vn-1) {};
      \node[above] at (vn-1.north) {$\bv_{N-1}$};
      \node[GL,rectangle] at (1,0) (wn-1) {};
      \node[below] at (wn-1.south) {$\bw_{N-1}$};
      \draw[thick] (vn-1) -- (wn-1);
      \draw[thick] (vn) -- (vn-1);
      \node[GL,circle] at (2.5,1) (v2) {};
      \node[above] at (v2.north) {$\bv_{2}$};
      \node[GL,rectangle] at (2.5,0) (w2) {};
      \node[below] at (w2.south) {$\bw_{2}$};
      \draw[-,thick,dotted] (vn-1.west) -- (v2.east);
      \draw[thick] (v2) -- (w2);
      \node[GL,circle] at (3.5,1) (v1) {};
      \node[above] at (v1.north) {$\bv_1$};
      \node[GL,rectangle] at (3.5,0) (w1) {};
      \node[below] at (w1.south) {$\bw_1$};
      \draw[thick] (v1) -- (w1);
      \draw[thick] (v2) -- (v1);
    \end{tikzpicture}
\end{equation}
All vertices, except the $N$th vertex and its framing partner, are as usual quiver gauge theories:
we place vector spaces $V_i$, $W_i$ with $\dim V_i = \bv_i$, $\dim W_i = \bw_i$.
We put a symplectic form on a vector space $V_N$ with $\dim V_N = 2\bv_N$ and an orthogonal form on a 
vector space $W_N$ with $\dim W_N = 2\bw_N$.
We then consider
\begin{equation*}
  \begin{split}
  & \bM \defeq \bigoplus_{i=1}^{N-1} \left(T^*\Hom(V_i,V_{i+1})\oplus T^*\Hom(W_i, V_i)\right)
    \oplus V_N\otimes W_N
  \\
  & \bG \defeq \prod_{i=1}^{N-1} \GL(V_i)\times \grpSp(V_N).
  \end{split}
\end{equation*}
We take a maximal isotropic subspace $L_N$ of $W_N$ so that $W_N = L_N\oplus L_N^*$.
(Note $\dim L_N = \bw_N$.)
Then $V_N\otimes W_N = T^*(V_N\otimes L_N)$, hence $\bM$ is of a form
$\bN\oplus\bN^*$, i.e., of cotangent type, if $\bN$ is the direct sum as
above, but $T^*$ in each summand is dropped.
This quiver gauge theory is obtained from a type $\mathrm{A}_{2N-1}$ framed quiver gauge theory by taking fixed
points with respect to an involution, given by the composition of flipping at the middle ($N$th) vertex
and taking dual vector spaces. Since $V_N$ sits at the symmetry axis of the flip, we identify $V_N^*$ with $V_N$.
There are two possibilities, one by a symplectic form, another by an orthogonal form. We use a symplectic form in
this case. See \cite[\S{}A.3]{2015arXiv150303676N}, \cite[\S{}3(ix)(B)]{nakajima2025instantonsalespacesclassical}.

We consider the Coulomb branch $\cM_C(\bG,\bN)$ defined in \cite{2016arXiv160103586B}. By its construction, we have
a morphism 
\begin{equation*}
  \varpi\colon \cM_C(\bG,\bN)\to \prod_i \mathfrak t_i/\Weyl_i, 
\end{equation*}
where $\mathfrak t_i$ is a Cartan subalgebra of $\gl(V_i)$ ($i\neq N$) or $\algsp(V_N)$ ($i=N$) and $\Weyl_i$ is the
corresponding Weyl group.

For $i=1,\dots, N-1$, we choose a basis $w_{i,1}$, \dots, $w_{i,\bv_i}$ in the dual of a Cartan subalgebra
of $\gl(V_i)$ such that roots are $\{ w_{i,k} - w_{i,l} \mid k\neq l\}$. The Weyl group $\Weyl(\gl(V_i))$ acts
by permutations of basis elements.

For $i=N$, the Lie algebra is $\algsp(V_N)$.
We choose a basis $w_{N,1}$, \dots, $w_{N,\bv_N}$ in the dual of a Cartan subalgebra such that roots are
$\{ \pm w_{N,k} \pm w_{N,l} \mid k\neq l\}\sqcup \{ \pm 2 w_{N,k}\}$.
The Weyl group $\Weyl(\algsp(V_N))$ acts by permutations of basis elements and by the sign changes of basis elements.

We define a vector $\underline{\bv}$ by $(\bv_1,\dots,\bv_N)$. Note that
the final entry is $\bv_N$, \emph{not} $2\bv_N$.
Let $\mathbb A^{(\underline{\bv})} = \prod_{i=1}^{N} \mathbb A^{(\bv_i)}$,
where $\mathbb A^{(\bv_i)} = \mathbb A^{\bv_i}/\mathfrak S_{\bv_i}$.
We have an identification $\mathbb A^{(\underline{\bv})} = \prod_i \mathfrak{t}_i/\Weyl_i$:
For $i\neq N$, this is clear. For the component $N$, we note that
$\Weyl_N$ contains the sign changes. Therefore, we consider
$\{ w_{N,1}^2,\dots, w_{N,\bv_N}^2 \}\in\mathbb A^{(\bv_N)}$ as in \eqref{eq:29}.
Let $\mathbb A^{|\underline{\bv}|} = \prod_i \mathbb A^{\bv_i}$. We identify
it with $\prod_i \mathfrak t_i$.

We denote the dual basis of $\{ w_{i,k} \}_{k=1,\dots,\bv_i}$ in $\mathfrak t_i$
by $\{ w_{i,k}^*\}$. We identify $w_{i,k}^*$ with the corresponding cocharacter.

\subsection{Coordinates on Coulomb branches}\label{subsec:coord_Coulomb}

Let us briefly recall the notation appearing in the definition of Coulomb branch in \cite{2016arXiv160103586B}.

Let $\cO = \CC[[z]]$, $\cK = \CC((z))$. Let $\Gr_{\bG}$ denote the affine Grassmannian $\bG(\cK)/\bG(\cO)$.
Then $\cM_C(\bG,\bN)$ is defined as
$\Spec (H^{\bG(\cO)}_*(\cR_{\bG,\bN}))$ where $\cR_{\bG,\bN}$ is the variety of triples
$\{ ([g],s)\in\Gr_{\bG}\times\bN(\cO) \mid g^{-1}s\in\bN(\cO) \}$.

Let $\bT$ be a maximal torus of $\bG$, which is compatible with $\prod_i \mathfrak t_i$ above.
We consider $\bN$ as a representation of $\bT$ and denote it simply by $\bN$.
It was denoted by $\bN_{\bT}$ in \cite{2016arXiv160103586B}.
The inclusion $\iota\colon\cR_{\bT,\bN}\to \cR_{\bG,\bN}$ induces a homomorphism
$\iota_*\colon H^{\bT(\cO)}_*(\cR_{\bT,\bN})\to H^{\bG(\cO)}_*(\cR_{\bG,\bN})\otimes_{H^*_{\bG}(\mathrm{pt})} H^*_{\bT}(\mathrm{pt})$
(\cite[\S5]{2016arXiv160103586B}).

We define $\sy_{i,k}$ ($i=1,\dots,N-1$, $k=1,\dots,\bv_i$) as the fundamental class of $\pi^{-1}(w_{i,k}^*)$.
Here $\pi\colon\cR_{\bT,\bN}\to \Gr_{\bT}$.
We consider $\iota_*\sy_{i,k}$ as a function on $\cM_C(\bG,\bN)\times_{\prod \mathfrak t_i/\Weyl_i} \prod\mathfrak t_i$.

We define $\sfs_{N,k,\pm}$ ($k=1,\dots,\bv_N$) as the fundamental class of $\pi^{-1}(\pm w_{N,k}^*)$.
This definition is motivated by \cref{lem:Dell-classes}.

By \cite[\S5(v)]{2016arXiv160103586B}, $((\iota_*\sy_{i,k})_{\substack{i=1,\dots,N-1
\\ k=1,\dots,\bv_i}},(\iota_*\sfs_{N,k,+})_{k=1,\dots,\bv_N})$ together with $w_{i,k}$ gives
\'etale birational coordinates of $\cM_C(\bG,\bN)$.

\subsection{Bow variety}

We define a bow variety $\cM\equiv\cM(\underline{\bv},\underline{\bw})$ corresponding to the $\sigma$-quiver gauge theory in the previous subsection by
\begin{equation}\label{eq:28}
  \begin{multlined}
      \Nahm \bv_1 \underbrace{\Bif \cdots \Bif}_{\text{$\bw_1$ times}} \bv_1 
      \Nahm \bv_2 \underbrace{\Bif \cdots \Bif}_{\text{$\bw_2$ times}} {\bv_2} \Nahm
      \cdots\qquad
      \\
      \qquad\cdots\Nahm \bv_{N-1}\underbrace{\Bif\cdots\Bif}_{\text{$\bw_{N-1}$ times}}
      \bv_{N-1}\Nahm 2\bv_N \underbrace{\Bif\cdots\Bif}_{\text{$\bw_N$ times}} 2\bv_N
      \begin{tikzpicture}[baseline=(T.base), scale=.5]
        \draw[thick] (0,0) -- (1,0);
        \node (T) at (.4,0) {$\boldsymbol\times$};
        \node (U) at (.6,0) {$\boldsymbol\times$};
        \node[draw,circle,inner sep=.5pt] at (.5,-1) {$\scriptstyle{\bv_N}$};
      \end{tikzpicture},    
  \end{multlined}
\end{equation}
where all entries in $\Bif\cdots\Bif$ are the same as the next left (or right) entry.
This is a \emph{b-balanced} bow variety, in the sense that left and right vector spaces
have the same dimension for all two-way parts.
We surround $\bv_N$ for the rightmost higher rank triangle by a circle in order to indicate that
we take a quotient by $\GL_{\bv_N}$.
Except the rightmost part, this bow variety is defined by the same recipe as in \cite[\S{}6.1]{2016arXiv160602002N}.

Our goal in this section is to show that the Coulomb branch of the $\sigma$-quiver gauge theory in \eqref{eq:26}
is the above type $\mathrm{D}$ bow variety.

Let $\mathbb M$ be the product of all ${\mathbb M}_{\two}$ and ${\mathbb M}_{\tri}$ and the rightmost
${\mathbb M}_{\compoundcircdotted}$ appearing in \eqref{eq:28}. Let $\cG$ be the product
of $\GL$'s appearing in \eqref{eq:28} excluding $\GL_{\bv_N}$ appearing in the
rightmost ${\mathbb M}_{\compoundcircdotted}$, as we have taken the quotient
by $\GL_{\bv_N}$ in the definition of ${\mathbb M}_{\compoundcircdotted}$.
The type $\mathrm{D}$ bow variety is defined as the symplectic reduction
\begin{equation*}
  \cM = {\mathbb M}\tslash \cG = \tilde\cM\dslash \cG,
\end{equation*}
where $\tilde\cM$ is the level set $\bmu^{-1}(0)$ of the moment map,
and $\dslash$ is the categorical quotient.

\subsection{S-duality}

This choice of $\mathbb M$ is most naturally explained in the language of the composite of S-duals as in \cite[Th.~4.2]{2024arXiv240906303N}:
Let us assume $\bw_N = 0$ first.
The $\sigma$-quiver gauge theory in \eqref{eq:26} is the composite $\tilde{\bM}\circ T^*(\GL(V_N)/\grpSp(V_N))$,
where $\tilde{\bM} = \bM\tslash \prod_{i=1}^{N-1} \GL(V_i)$. Since we omit $\grpSp(V_N)$, there is a residual action
of $\GL(V_N)$. Thus both $\tilde{\bM}$ and $T^*(\GL(V_N)/\grpSp(V_N))$ are hamiltonian $\GL(V_N)$-spaces. Their \emph{composite}
is the hamiltonian reduction of their product by the diagonal $\GL(V_N)$.
When $\bw_N > 0$, we realize $V_N\otimes W_N$ as a bow variety
${\mathbb M}_{\tri}(2\bv_N,2\bv_N,1)\underbrace{\circ\cdots\circ}_{\text{$\bw_N$ times}}
{\mathbb M}_{\tri}(2\bv_N,2\bv_N,1)$ and compose it with the remaining part.
Let us also denote the resulting $\GL(V_N)$-hamiltonian space by $\tilde{\bM}$.
The Coulomb branch of the composite $\tilde{\bM}\circ T^*(\GL(V_N)/\grpSp(V_N))$
is the S-dual 
\(
  \left(\tilde{\bM}\circ T^*(\GL(V_N)/\grpSp(V_N))\right)^\vee
\)
with respect to the trivial group. Then it is
\(
  \tilde{\bM}^\vee \circ T^*(\GL(V_N)/\grpSp(V_N))^\vee
\)
by \cite[Th.~4.2]{2024arXiv240906303N}.
The first S-dual is given by a usual bow variety, and is nothing but
the part of the above bow variety, except the rightmost higher rank triangle part.
If the second S-dual is ${\mathbb M}_{\compoundcircdotted}(V_N)$,
we can conclude that the Coulomb branch is the above variety.

Indeed, the second S-dual is given as a special case of the Coulomb branch of \eqref{eq:26}:
We take $\bv_1 = 1$, $\bv_2 = 2$, \dots, $\bv_{2r-1} = 2r-1$,
$\bv_{2r} = r$, and $\bw_i = 0$. The last $(2r)$-th vertex is of symplectic type. Then its Coulomb branch
is S-dual of $T^*(\GL_{2r}/\grpSp_{2r})$, as a consequence of \cite[Th.~3.5]{2024arXiv240906303N}. 
We apply the above recipe to this particular case. Then the left part gives
$T^*\GL_{2r}$. Hence the Coulomb branch is $(T^*(\GL_{2r}/\grpSp_{2r}))^\vee$. Thus we see $(T^*(\GL_{2r}/\grpSp_{2r}))^\vee
= {\mathbb M}_{\compoundcircdotted}(2r)$, as the special case of the main result \cref{thm:main}
in this section.

Conversely, we can check the S-dual of ${\mathbb M}_{\compoundcircdotted}(2r)$ is
$T^*(\GL_{2r}/\grpSp_{2r})$ as follows. We consider
\begin{equation*}
    \Bif {1} \Bif {2}\Bif\cdots\Bif {(2r-1)}\Bif {2r} \HNahmcircled{r}.
\end{equation*}
By \cite[Th.~3.5, (3.6)]{2024arXiv240906303N}, the Coulomb branch of the above
symplectic stack is the S-dual of ${\mathbb M}_{\compoundcircdotted}(2r)$. 
We apply Hanany-Witten transition
as in \cref{subsec:typeD_with_no_framing}. We then get a type $\mathrm{D}$ quiver variety
\begin{equation*}
  \begin{tikzpicture}[baseline=(T.base), xscale=1.2]
      \node[GL,circle] at (0,1) (A) {};
      \node[above] at (A.north) {$1$};
      \node[GL,circle] at (1,1) (B) {};
      \node[above] at (B.north) {$2$};
      \draw[thick] (A) -- (B);
      \node at (1.5,1) (sn) {};
      \node at (2.5,1) (vn) {};
      \draw[thick] (B) -- (sn.east);
      \node[GL,circle] at (3,1) (vn-1) {};
      \node[above] at (vn-1.north) {$\scriptstyle{2r-2}$};
      \node[GL,circle] at (3,0) (wn-1) {};
      \node[below] at (wn-1.south) {$r$};
      \draw[thick] (vn-1) -- (wn-1);
      \draw[thick] (vn.west) -- (vn-1);
      \draw[dotted,thick] (sn.east) -- (vn.east);
      \node[GL,circle] (vn-2) at (4,1) {};
      \node[above] at (vn-2.north) {$r\!-\!1$};
      \draw[thick] (vn-1) -- (vn-2);
  \end{tikzpicture}
\end{equation*}
Assuming that the ring object is unchanged under Hanany-Witten transition as in \cite[\S{}5]{2024arXiv240906303N},
we conclude that the S-dual is the Coulomb branch of this quiver gauge theory.
By \cite{2016arXiv160403625B} the Coulomb branch is the space of based maps from
$\proj^1$ to the flag variety of type $\mathrm{D}_{2r}$ with degree given by the above
numbers.
By \cite{MR987771} we understand it as the fixed point set of an involution
on the space of based maps to the flag variety of type $\mathrm{A}_{4r-1}$,
which turns out to be $T^*\GL_{2r}$ by \cite[\S{}5(i)]{2017arXiv170602112B}.
The involution is given by
$\GL_{2r}\ni h\mapsto -\lsp{t}h$ on the base $\GL_{2r}$. Therefore
the fixed point set is $T^*(\GL_{2r}/\grpSp_{2r})$.
In summary, we have an S-dual pair:
\begin{equation*}
    \GL_{2r} \curvearrowright T^*(\GL_{2r}/\grpSp_{2r})
    \longleftrightarrow
    \GL_{2r} \curvearrowright 
    {\mathbb M}_{\compoundcircdotted}(2r) = (\GL_{2r}\times \mathcal S(2^r))\tslash\GL_r.
\end{equation*}

\begin{Remark}\label{rem:involution}
  Assume $\bw_N \ge 1$. Using Hanany-Witten transition as in \cref{subsec:typeD_with_no_framing},
  we change the rightmost part of \eqref{eq:28} as
  \begin{equation*}
    \cdots
    \Nahm\bv_{N-1}\Nahm 2\bv_N \underbrace{\Bif\cdots\Bif}_{\text{$\bw_N-1$ times}} 2\bv_N
      \begin{tikzpicture}[baseline=(T.base), scale=.5]
        \draw[thick] (0,0) -- (1,0);
        \node (T) at (.4,0) {$\boldsymbol\times$};
        \node (U) at (.6,0) {$\boldsymbol\times$};
        \node[draw,circle,inner sep=.5pt] at (.5,-1) {$\scriptstyle{\bv_N}$};
      \end{tikzpicture}
      \bv_N \Bif.
  \end{equation*}
  The higher rank triangle part gives $T^*\GL_{2\bv_N}$ with $\GL_{2\bv_N}\times\GL_{\bv_N}\times\GL_{\bv_N}$-action.
  Here the second $\GL_{\bv_N}$ acts on the bottom $W=\CC^{\bv_N}$. We take the reduction
  by $\GL_{\bv_N}\times\GL_{\bv_N}$ to see $T^*\left(\GL_{2\bv_N}/\GL_{\bv_N}\times\GL_{\bv_N}\right)$.
  It means that we consider the space of linear maps associated with
  $\cdots\Nahm\bv_{N-1}\Nahm 2\bv_N \underbrace{\Bif\cdots\Bif}_{\text{$\bw_N-1$ times}} 2\bv_N$,
  and replace the rightmost $\GL_{2\bv_N}$ by $\GL_{\bv_N}\times\GL_{\bv_N}$ when
  we take the quotient.

  Now we reflect the whole bow variety with respect to the vertical line through
  the rightmost $2\bv_N$, using \cref{prop:symmetry} for triangle parts and
  $\mathbb M_{\two}(V_1,V_2)\ni(C,D)\mapsto(-D,C)\in\mathbb M_{\two}(V_2,V_1)$
  for two-way parts, which preserves the symplectic forms and changes the signs of
  $B$'s as in \cref{prop:symmetry}, and glue the result with the original bow variety.
  The result is a type $\mathrm{A}$ bow variety
  \begin{equation*}
    \cdots
    \Nahm\bv_{N-1}\Nahm 2\bv_N \underbrace{\Bif\cdots\Bif}_{\text{$\bw_N-1$ times}} 2\bv_N
    \underbrace{\Bif\cdots\Bif}_{\text{$\bw_N-1$ times}}
    2\bv_N \Nahm \bv_{N-1} \Nahm\cdots.
  \end{equation*}
  This is the Coulomb branch of a quiver gauge theory of type $\mathrm{A}_{2N-1}$ with dimension vectors
  $\underline{\bv}^{\mathrm{A}} = (\bv_1,\dots,\bv_{N-1},2\bv_N,\bv_{N-1},\dots,\bv_1)$,
  $\underline{\bw}^{\mathrm{A}} = (\bw_1,\dots,\bw_{N-1},2\bw_N-2,\bw_{N-1},\dots,\bw_1)$.
  Let us denote this bow variety by $\cM^{\mathrm{A}}$.
  We have a morphism $\cM\to\cM^{\mathrm{A}}$ induced from $\CC^{\bv_N}\oplus\CC^{\bv_N}\to\CC^{2\bv_N}$,
  where $[x]\in\cM$ is sent to $x$ on the left half, and $(\id_{\bv_N}\oplus -\id_{\bv_N})x$ on the right half.

  We consider an involution $\iota$ on $\cM^{\mathrm{A}}$ given
  by the reflection with respect to the vertical line passing through the middle $2\bv_N$:
  it is given by the above maps from the left half to the right half, and by their inverses,
  i.e., \cref{prop:symmetry} and $(C,D)\mapsto(D,-C)$, from the right half to the left half.
  Thus $\iota^2=\mathrm{id}$. Other choices of signs give involutions conjugate to $\iota$ under the torus acting on
  the bottom $\CC$'s of triangle parts.
  The morphism $\cM\to\cM^{\mathrm{A}}$ factors through $(\cM^{\mathrm{A}})^\iota$.
  Conversely, consider $x\in (\cM^{\mathrm{A}})^\iota$.
  If $x$ is in the regular locus where the group acts freely, the middle vector space $\CC^{2\bv_N}$
  is a representation of $\langle\iota\rangle = \ZZ/2$ and decomposes into a direct sum
  $\CC^p\oplus\CC^{2\bv_N-p}$ by $+1$ and $-1$ eigenspaces of $\iota$. One can see that
  $\cM$ is homeomorphic to the closure of the top dimensional component with $p=\bv_N$.
  \begin{NB}
    $\dim\GL_p\times\GL_{2\bv_N-p} = p^2 + (2\bv_N-p)^2$. This takes the \emph{minimum} when
    $p = \bv_N$.
  \end{NB}%

  This computation corresponds to an O5$^-$-plane together with one additional D5-brane in
  string theory, mentioned in the introduction.
\end{Remark}

\begin{Remark}\label{rem:middle-framing}
Let us compare \cref{rem:involution} with \cite[Conjecture~7.9(1)]{lu2026shiftedtwistedyangiansaffine}.
For the dimension vectors $\underline{\mathbf v}^{\mathrm A}$,
$\underline{\mathbf w}^{\mathrm A}$ introduced in \cref{rem:involution}, put
\begin{equation*}
  \lambda=\sum_i\mathbf w_i^{\mathrm A}\Lambda_i,\qquad
  \mu=\lambda-\sum_i\mathbf v_i^{\mathrm A}\alpha_i^\vee,  
\end{equation*}
where $\Lambda_i$ are the fundamental coweights.
By \cite[Theorem~3.10]{2016arXiv160403625B}, we can identify
$\cM^{\mathrm A}$ with the generalized affine Grassmannian
slice $\overline{\mathcal W}^{\lambda}_{\mu}$.
When $\mu$ is even, $\iota$ corresponds to the involution $\sigma$ associated with
$\tau(i)=2N-i$ in \cite[\S4.2, Lemma~4.4]{lu2026shiftedtwistedyangiansaffine} under this
identification, up to the conjugation by an element of the maximal torus $T$ of $\mathrm{PGL}_{2N}$, which corresponds to the torus in \cref{rem:involution}.
Indeed, both preserve the open subset $U^\lambda_\mu$ in
\cite[(5.13)]{lu2026shiftedtwistedyangiansaffine} and lift to its \'etale cover in
\cite[Theorem~5.6]{lu2026shiftedtwistedyangiansaffine}. In the coordinates $w_{i,r}$,
$y^\pm_{i,r}$ there \textup(not to be confused with our $y^\pm_{N,k}$ below\textup), both are given by
$w_{i,r}\mapsto -w_{\tau i,\tau r}$ and $y^\pm_{i,r}\mapsto c^\pm_i\,y^\mp_{\tau i,\tau r}$
for some constants $c^\pm_i$, where $\tau r = \mathbf v^{\mathrm A}_i+1-r$,
as one checks by the factorization
\cite[Prop.~3.6, Prop.~3.14]{2016arXiv160602002N} and a rank one computation
\textup(cf.\ \cite[(5.28)]{lu2026shiftedtwistedyangiansaffine}\textup).
Since $\overline{\mathcal W}^\lambda_\mu$ is reduced and $U^\lambda_\mu$ is dense, we get
$\iota = \operatorname{Ad}(t)\circ\sigma$ for some $t\in T$. As
$\sigma\circ\operatorname{Ad}(t)=\operatorname{Ad}(\tau(t)^{-1})\circ\sigma$ and
$\iota^2=\sigma^2=\mathrm{id}$, we may choose $t$ so that $\tau(t)=t$.
Writing $t = s\,\tau(s)$ with $s\in T$, we have
$\iota = \operatorname{Ad}(s)\circ\sigma\circ\operatorname{Ad}(s)^{-1}$.
By \cref{rem:involution}, $\cM$ is homeomorphic to the
closure of the locus with $p=\mathbf v_N$ in
$(\overline{\mathcal W}^{\lambda}_{\mu})^\iota\cong(\overline{\mathcal W}^{\lambda}_{\mu})^\sigma$.
%
Lu, Wang and Weekes conjecture that the Coulomb branch of \eqref{eq:26}
is the normalization of a top-dimensional component of a fixed
point locus of this kind.

Their choice of coweights requires a correction.
For the same middle dimension $2\mathbf v_N$ and the symplectic
choice at $N$, the prescription in
\cite[(2.16)--(2.19), (7.8)--(7.10)]{lu2026shiftedtwistedyangiansaffine} gives \eqref{eq:26} from the pair
\[
  (\lambda_{\mathrm{LWW}},\mu_{\mathrm{LWW}})
       =(\lambda+2\Lambda_N,\mu+2\Lambda_N).
\]
The correction $\mu-\mu_{\mathrm{LWW}}=-2\Lambda_N$ agrees with the
contribution of a symplectic vertex in the split case treated by
Shen, Su and Xiong \cite[formula preceding Theorem~5.4 and
Remark~5.5]{shen2026quantizedcoulombbranchesseparated}.
The correction to $\lambda$ comes from the Hanany--Witten transition in 
\cref{rem:involution}.

To see that the correction is necessary, take $N=1$,
$\mathbf v_1=1$ and $\mathbf w_1=\ell\geq 4$.
The Coulomb branch of \eqref{eq:26} is the surface of type $\mathrm{D}_\ell$
by \cite[Lemma~6.9(1)]{2016arXiv160103586B} (see also \cref{prop:Dell}).
For the ordinary quiver of type $\mathrm{A}_1$ with gauge space of dimension
$2$ and framing of dimension $2m$ ($m\geq 3$), the fixed point locus is the
subregular Slodowy slice in the nilpotent cone of $\mathfrak{sp}_{2m}$
at the orbit $(2m-2,2)$ by \cite[Theorem~6.6]{lu2026shiftedtwistedyangiansaffine}.
It is of type $\mathrm{D}_{m+1}$. Taking $m=\ell-1$ as in \cref{rem:involution} gives $\mathrm{D}_\ell$.
Taking $m=\ell$ as in \cite{lu2026shiftedtwistedyangiansaffine} gives $\mathrm{D}_{\ell+1}$. As the latter surface is normal,
this is a counterexample to \cite[Conjecture~7.9(1)]{lu2026shiftedtwistedyangiansaffine}
with the above choice of sign. See also \cite[Remark~7.12]{lu2026shiftedtwistedyangiansaffine}
for the ambiguity in the choice of sign.
\end{Remark}

\subsection{Factorization of type \texorpdfstring{$\mathrm{D}$}{D} bow variety}

Let us display the quiver for $\cM$ corresponding to \eqref{eq:28}:
\begin{equation}\label{eq:30}
  \begin{tikzcd}[column sep=small,baseline=(current  bounding  box.center)]
    |[alias=before]|
    & |[alias=left]| V_{i-1}^{\bw_{i-1}} \arrow[rr, "A_{i-1}"]
    \arrow[dr,"b_{i-1}"']
    \arrow[out=120,in=60,loop,looseness=3, "B_{i-1}"]
    \arrow[dotted, from=before, to=left, -]
    &&
    V_i^0 \arrow[shift left=1,rr,"C_{1,i}"]
    \arrow[out=120,in=60,loop,looseness=3, "B^0_i"]
    &&
    V_i^1 \arrow[shift left=1,ll,"D_{1,i}"] \arrow[shift left=1,rr,"C_{2,i}"]
    &&
    \cdots \arrow[shift left=1,ll,"D_{2,i}"] \arrow[shift left=1,rr,"C_{\bw_i,i}"]
    &&
    V_i^{\bw_i} \arrow[shift left=1,ll,"D_{\bw_i,i}"]
    \arrow[out=120,in=60,loop,looseness=3, "B_i"]
    \arrow[dr,"b_i"']
    \arrow[rr, "A_i"]
    &&
     |[alias=right]| V_{i+1}^0
    \arrow[out=120,in=60,loop,looseness=3, "B_{i+1}^0"]
    & |[alias=after]|
    \arrow[dotted, from=right, to=after,-]
    \\
    && \CC \arrow[ur,"a_i"'] &&&&&&&& \CC \arrow[ur,"a_{i+1}"'] 
  \end{tikzcd}
\end{equation}
for $1\le i < N$, and 
\begin{equation}\label{eq:27}  
  \begin{tikzcd}[column sep=small,baseline=(current  bounding  box.center)]
    |[alias=before]|
    & |[alias=left]| V_{N-1}^{\bw_{N-1}} \arrow[rr, "A_{N-1}"]
    \arrow[dr,"b_{N-1}"']
    \arrow[out=120,in=60,loop,looseness=3, "B_{N-1}"]
    \arrow[dotted, from=before, to=left, -]
    &&
    V_N^0 \arrow[shift left=1,rr,"C_{1,N}"]
    \arrow[out=120,in=60,loop,looseness=3, "B^0_N"]
    &&
    V_N^1 \arrow[shift left=1,ll,"D_{1,N}"] \arrow[shift left=1,rr,"C_{2,N}"]
    &&
    \cdots \arrow[shift left=1,ll,"D_{2,N}"] \arrow[shift left=1,rr,"C_{\bw_N,N}"]
    &&
    V_N^{\bw_N} \arrow[shift left=1,ll,"D_{\bw_N,N}"]
    \arrow[out=120,in=60,loop,looseness=3, "B_N"]
    \arrow[dr,"b_N"']
    &
    \\
    && \CC \arrow[ur,"a_N"'] &&&&&&&& |[draw,circle,inner sep=.8pt]| W   
  \end{tikzcd},
\end{equation}
where $\dim V_i^a = \bv_i$ for $a=0,\dots, \bw_i$ and $1\le i < N$,
$\dim V_N^a = 2\bv_N$ for $a=0,\dots, \bw_N$, and $\dim W = \bv_N$.

We have the factorization map 
\begin{equation}\label{eq:31}
  \Psi\colon \cM\to \mathbb A^{(\underline{\bv})}
\end{equation}
given by eigenvalues of $B_i$, counted with multiplicities, for $1\le i < N$,
and eigenvalues $\{ w_{N,1}^2,\dots, w_{N,\bv_N}^2\}$ 
of the endomorphism $e_1$ on $W$ as in \eqref{eq:29} for the rightmost higher rank triangle.

Suppose we have a decomposition 
$\underline{\bv} = \underline{\bv}' + \underline{\bv}''$.
We denote the corresponding type $\mathrm{D}$ bow varieties by
$\cM(\underline{\bv},\underline{\bw})$,
$\cM(\underline{\bv}',\underline{\bw})$,
$\cM(\underline{\bv}'',\underline{\bw})$,
where $\underline{\bw}$ is in common. The rightmost parts are
\(
\Nahm\bv_{N-1}\Nahm 2\bv_N \underbrace{\Bif\cdots\Bif}_{\text{$\bw_N$ times}} 2\bv_N
      \begin{tikzpicture}[baseline=(T.base), scale=.5]
        \draw[thick] (0,0) -- (1,0);
        \node (T) at (.4,0) {$\boldsymbol\times$};
        \node (U) at (.6,0) {$\boldsymbol\times$};
        \node[draw,circle,inner sep=.5pt] at (.5,-1) {$\scriptstyle{\bv_N}$};
      \end{tikzpicture}
\),
\(
\Nahm\bv'_{N-1}\Nahm 2\bv'_N \underbrace{\Bif\cdots\Bif}_{\text{$\bw_N$ times}} 2\bv'_N
      \begin{tikzpicture}[baseline=(T.base), scale=.5]
        \draw[thick] (0,0) -- (1,0);
        \node (T) at (.4,0) {$\boldsymbol\times$};
        \node (U) at (.6,0) {$\boldsymbol\times$};
        \node[draw,circle,inner sep=.5pt] at (.5,-1) {$\scriptstyle{\bv'_N}$};
      \end{tikzpicture}
\)
and
\(
\Nahm\bv''_{N-1}\Nahm 2\bv''_N \underbrace{\Bif\cdots\Bif}_{\text{$\bw_N$ times}} 2\bv''_N
      \begin{tikzpicture}[baseline=(T.base), scale=.5]
        \draw[thick] (0,0) -- (1,0);
        \node (T) at (.4,0) {$\boldsymbol\times$};
        \node (U) at (.6,0) {$\boldsymbol\times$};
        \node[draw,circle,inner sep=.5pt] at (.5,-1) {$\scriptstyle{\bv''_N}$};
      \end{tikzpicture}
\)
respectively.

Let 
\(
(\mathbb A^{(\underline{\bv}')}\times \mathbb A^{(\underline{\bv}'')})_{\mathrm{disj}}
\)
be the open subset of
$\mathbb A^{(\underline{\bv}')}\times \mathbb A^{(\underline{\bv}'')}$
consisting of pairs of disjoint configurations, i.e.,
$w_{i,k}'\neq w_{i,l}''$ for any $k$, $l$ ($i\neq N$),
$(w_{N,k}')^2\neq (w_{N,l}'')^2$ for any $k$, $l$ and
$w_{i-1,k}'\neq w_{i,l}''$,
$w_{i-1,l}''\neq w_{i,k}'$ for any $k$, $l$ ($i\neq N$),
$w_{N-1,k}' \neq \pm w_{N,l}''$,
$w_{N-1,l}'' \neq \pm w_{N,k}'$.
Note that $B_N^0$ has eigenvalues
$\{ \pm w_{N,1},\dots, \pm w_{N,\bv_N}\}$. 

\begin{Proposition}\label{prop:bow_factor}
  We have a factorization isomorphism
  \begin{equation*}
    \cM(\underline{\bv},\underline{\bw})\times_{\mathbb A^{(\underline{\bv})}}
    (\mathbb A^{(\underline{\bv}')}\times \mathbb A^{(\underline{\bv}'')})_{\mathrm{disj}}
    \xrightarrow{\cong}
    (\cM(\underline{\bv}',\underline{\bw})\times
    \cM(\underline{\bv}'',\underline{\bw}))\times_{\mathbb A^{(\underline{\bv}')}
    \times\mathbb A^{(\underline{\bv}'')}}
    (\mathbb A^{(\underline{\bv}')}\times \mathbb A^{(\underline{\bv}'')})_{\mathrm{disj}}.
  \end{equation*}
\end{Proposition}
This is a consequence of \cref{prop:factor} and 
\cite[Prop.~3.6, Prop.~3.14]{2016arXiv160602002N}. The factorization
is given by the generalized eigenspace decomposition $V_i^a = V_i^{\prime a}\oplus
V_i^{\prime\prime a}$ corresponding to grouping of eigenvalues of $B_i$ into
$\{ w_{i,k}'\} \cup \{ w_{i,l}''\}$ ($1\le i<N$),
and
ones of $B_N$ into
$\{ \pm w_{N,k}' \} \cup \{ \pm w_{N,l}''\}$.

Let $\tilde\Psi\colon \tilde\cM\to \mathbb A^{(\underline{\bv})}$ be
the lift of $\Psi$ to $\tilde\cM$.

\begin{Lemma}[cf.~\protect{\cite[Prop.~6.13 and \S{}E.4]{2016arXiv160602002N}}]
  \label{lem:dim_fiber}
  Dimensions of nonempty fibers of $\tilde\Psi$ are at most
  $\frac12 \dim \mathbb M$.
\end{Lemma}

\begin{proof}
Let us consider the product of the two rightmost parts of \eqref{eq:27},
$\mathbb M_{\two}(V_N^{\bw_N-1}, V_N^{\bw_N})\times\mathbb M_{\compoundcircdotted}(V_N^{\bw_N})$
and the moment map $\bmu_{V_N^{\bw_N}}$ for $\GL(V_N^{\bw_N})$-action.
We have $\psi\colon \bmu_{V_N^{\bw_N}}^{-1}(0)\to \gl(V_N^{\bw_N-1})\times
\gl(V_N^{\bw_N})$ given by $(D_{\bw_N,N}C_{\bw_N,N}, B_N = - C_{\bw_N,N}D_{\bw_N,N})$.
We consider $\psi^{-1}(\mathbb O_1\times\mathbb O_2)$
for conjugacy classes $\mathbb O_1$, $\mathbb O_2$ in $\gl(V_N^{\bw_N-1})$,
$\gl(V_N^{\bw_N})$ respectively.
By \cite[(E.2)]{2016arXiv160602002N} and \cref{prop:fiber_dim},
\begin{equation*}
  \dim \psi^{-1}(\mathbb O_1\times\mathbb O_2)\le \frac12 \dim \mathbb O_1
  + \frac12 \dim(\mathbb M_{\two}(V_N^{\bw_N-1}, V_N^{\bw_N})\times\mathbb M_{\compoundcircdotted}(V_N^{\bw_N})),
\end{equation*}
as $\dim\mathbb O_2$ drops out by the equation $B_N = - C_{\bw_N,N}D_{\bw_N,N}$.

We repeat the same argument for the remaining $\mathbb M_{\tri}$ and $\mathbb M_{\two}$
for which dimensions of fibers were already estimated in \cite[(E.1), (E.2)]{2016arXiv160602002N}.
Thus we have 
\begin{equation*}
  \dim \psi^{-1}(\prod_{i,a} \mathbb O_i^a)\le \frac12 \dim \mathbb M
\end{equation*}
for $\psi\colon \tilde\cM\to \bigoplus_{i,a} \gl(V_i^a)$ defined in the same manner.

Although $\tilde\Psi$ uses only $\mathbb A^{(\bv_i)}$ for $V_i^{\bw_i}$,
eigenvalues of $- B_i = C_{\bw_i,i} D_{\bw_i,i}$, $D_{\bw_i,i} C_{\bw_i,i}
= C_{\bw_i-1,i} D_{\bw_i-1,i} = \cdots = D_{1,i} C_{1,i} = - B^0_i$ are all
the same. Therefore, if we fix a point in $\mathbb A^{(\bv_i)}$, we have
only finitely many choices of $\prod_a \mathbb O_i^a$. Therefore, we have the conclusion.
\end{proof}

\begin{Lemma}\label{lem:basic_properties}
  \textup{(1)} $\dim\mathbb M = 2 (\dim\cG + \dim \mathbb A^{(\underline{\bv})})$.

  \textup{(2)} $\tilde\cM$ is an irreducible complete intersection of
  dimension $\dim\mathbb A^{(\underline{\bv})} + \frac12 \dim\mathbb M$.

  \textup{(3)} All nonempty fibers of $\tilde\Psi$ have dimension
  $=\frac12 \dim \mathbb M$.

  \textup{(4)} Let $\bA^{(\underline{\bv})}$ be the image of the complement of a finite collection
  of codimension $2$ subspaces in $\mathbb A^{|\underline{\bv}|}$ under the natural map
  $\mathbb A^{|\underline{\bv}|}\to \mathbb A^{(\underline{\bv})}$.
  Let $\jmath\colon \bA^{(\underline{\bv})}\to \mathbb A^{(\underline{\bv})}$ be the open embedding.
  Let $\tilde\cM^\bullet\defeq \tilde\Psi^{-1}(\bA^{(\underline{\bv})})$.
  Then $\tilde\Psi_*(\mathcal O_{\tilde\cM})\to \jmath_*\tilde\Psi_*(\mathcal O_{\tilde\cM^\bullet})$
  is an isomorphism. \begin{NB}
    The same is true for $\Psi_*(\mathcal O_{\cM})\to \jmath_*\Psi_*(\mathcal O_{\cM^\bullet})$.
  \end{NB}%
\end{Lemma}

The formulation of this lemma is taken from \cite[Prop.~in \S{}B-balanced condition]{FHN}
in a different but very similar setting.

\begin{proof}
(1) We have 
  \begin{equation*}
    \begin{split}
      & \dim \mathbb M_\two(V_i^a,V_i^{a+1})
      = 2\bv_i^2 = \dim \GL(V_i^a) + \dim\GL(V_i^{a+1}),\\
      & 
      \begin{aligned}
      & \dim\mathbb M_\tri(V_{i-1}^{\bw_{i-1}},V_i^0,1)
      = \bv_{i-1}^2 + \bv_i^2 + \bv_{i-1} + \bv_i
      \\
       & \quad = \dim \GL(V_{i-1}^{\bw_{i-1}}) + \dim \GL(V_i^0)
      + \rank\GL(V_{i-1}^{\bw_{i-1}}) + \rank\GL(V_i^0),
      \end{aligned}\\ 
      & \dim\mathbb M_{\compoundcircdotted}(V_N^{\bw_N})
      = 4\bv_N^2 = \dim \GL(V_N^{\bw_N}).
    \end{split}
  \end{equation*}
  Note that the intermediate expressions $\bv_i^2$, etc, are \emph{not}
  correct when $i=N$, but the last expressions given by $\dim$ and $\rank$ of $\GL$'s
  are correct even when $i=N$.

  We take the sum for $\dim\mathbb M$. Note that each $\GL(V_i^a)$ appears
  twice as it is connected to two building blocks appearing the left and right.
  Note also $\rank \GL(V_i^0)$ appears twice, as
  $\rank \GL(V_i^0) = \rank \GL(V_i^{\bw_i})$ except $i=N$. Note that
  the bottom formula in the above displayed equation does not involve
  $\rank \GL(V_N^{\bw_N})$. Nevertheless $\rank \GL(V_N^0) = 2\bv_N$ is
  already twice of the contribution appearing in $\mathbb A^{(\underline{\bv})}$,
  as we consider eigenvalues of $e_1$, not of $B_N$ in $\Psi$.
  Thus we get
  \begin{equation*}
      \dim\mathbb M = 2 (\dim\cG + \dim \mathbb A^{(\underline{\bv})}).
  \end{equation*}

  (2)
  Since $\tilde\cM$ is a subvariety of a smooth manifold $\mathbb M$ cut
  out by the equation $\bmu = 0$, its irreducible components have dimension at least
  $\dim\mathbb M - \dim \cG$. On the other hand, they have dimensions
  at most $\dim \mathbb A^{(\underline{\bv})} + \frac12\dim \mathbb M$.
  Two numbers are equal thanks to (1).
  Hence all irreducible components have
  dimension $\dim\mathbb A^{(\underline{\bv})} + \frac12\dim\mathbb M$ and $\tilde\cM$ is a complete intersection.

  By \cref{lem:dim_fiber}, $\tilde\Psi^{-1}$ of the subset of $\mathbb A^{(\underline{\bv})}$
  consisting of configurations with colliding eigenvalues has a smaller dimension
  than $\dim\mathbb A^{(\underline{\bv})} + \frac12\dim\mathbb M$. Therefore,
  it is enough to check the irreducibility of $\Tilde\Psi^{-1}$ of the subset
  of completely disjoint configurations. By \cref{prop:bow_factor}, it, up to
  \'etale cover, decomposes to a product of $\cM(\underline{\bv}^{(a)},\underline{\bw})$ of various
  $\underline{\bv}^{(a)}$ whose entry $\bv^{(a)}_i$ is $1$ for some $i=i_0$ and $0$ otherwise.
  If $i_0=N$, the corresponding $\cM(\underline{\bv}^{(a)},\underline{\bw})$
  is irreducible by \cref{prop:Dell}. Other cases are usual bow varieties. We
  can even further assume that the image under $\tilde\Psi$ is disjoint from $0$.
  Then it is a Zariski open subset of $\CC\times\CC^\times$, hence irreducible.

  (3) It is a consequence of (1) as in (2).

  (4) Since $\tilde\cM$ is Cohen-Macaulay by (2) and $\codim (\tilde\cM\setminus\tilde\cM^\bullet)= 2$ by (3),
  we get the assertion.
\end{proof}

\subsection{Coordinates}

Suppose $i\neq N$. We order eigenvalues of $B_i$ as $w_{i,1}$,\dots, $w_{i,\bv_i}$. Following \cite[\S{}6.5]{2016arXiv160602002N}, we define
\begin{equation}\label{eq:36}
  y_{i,k} \defeq b_i \prod_{\substack{1\le l\le \bv_i\\ l\neq k}} (B_i - w_{i,l})
  C_{\bw_i,i}\cdots C_{1,i} a_i.
\end{equation}
See \eqref{eq:30} for names of linear maps. This is a function on $\cM(\underline{\bv},\underline{\bw})\times_{\mathbb A^{(\bv_i)}} \mathbb A^{\bv_i}$.

Consider the factorization in \cref{prop:bow_factor} such that $w_{i,k}$ is the only eigenvalue in the group $\{ w'_{i,k} \}$.
The first factor $\cM(\underline{\bv}',\underline{\bw})$ is isomorphic to
$\{ (w_{i,k}, y_{i,k})\in \mathbb C\times \mathbb C^\times\}$ over $\{ w_{i,k}\neq 0\}$.
Indeed, $C_{a,i}$, $D_{a,i}$ must be isomorphisms over $w_{i,k}\neq 0$, hence we may
assume $\bw_i = 0$. In this case, we can directly see that $\cM(\underline{\bv}',0) = \mathbb C\times\mathbb C^\times$.
(cf.\ \cite[\S6.5.3]{2016arXiv160602002N})

For $i=N$, we order eigenvalues of $B_N$ as $w_{N,1}$, $-w_{N,1}$, \dots, $w_{N,\bv_N}$, $-w_{N,\bv_N}$.
We introduce functions defined over the space without taking the quotient with respect
to $\GL(W)$ in \eqref{eq:27} given by
\begin{equation*}
  \begin{split}
    & y_{N,k}^- \defeq b_N (B_N-w_{N,k}) \prod_{\substack{1\le l\le \bv_N\\ l\neq k}} (B_N^2 - w_{N,l}^2) C_{\bw_N,N}\cdots C_{1,N} a_N,
    \\
    & y_{N,k}^+\defeq b_N (B_N+w_{N,k}) \prod_{\substack{1\le l\le \bv_N\\ l\neq k}} (B_N^2 - w_{N,l}^2) C_{\bw_N,N}\cdots C_{1,N} a_N
  \end{split}
\end{equation*}
for $k=1,\dots,\bv_N$. Let $e_1$ be as in \cref{thm:1} for the rightmost
higher rank triangle.
Since $b_N B_N^2 = e_1 b_N$, both $y_{N,k}^-$ and $y_{N,k}^+$ are eigenvectors
of $e_1$ with eigenvalue $w_{N,k}^2$.
We assume $w_{N,1}^2$, \dots, $w_{N,\bv_N}^2$ are nonzero and distinct.
Then $y_{N,k}^-$, $y_{N,k}^+$ are nonzero by the proof of \cref{prop:Dell}.
\begin{NB}
  Recall $\det C_{\ell\cdots 1} = y^-y^+$.
\end{NB}%
Since eigenspaces are all $1$-dimensional, it makes sense to consider
the ratio $y_{N,k}^-/y_{N,k}^+$ as in \cref{subsec:Dell}. We introduce
\begin{equation}\label{eq:37}
    \hat s_{N,k,\pm} = (\mp w_{N,k})^{\bw_N}\left(
      \frac{y_{N,k}^+}{y_{N,k}^-}
    \right)^{\pm 1},\quad
    s_{N,k,\pm} = \hat s_{N,k,\pm} \prod_{1\le l\le\bv_{N-1}}(-w_{N-1,l} \mp w_{N,k}).
\end{equation}
\begin{NB}
  The last factor was missing in the earlier version.
\end{NB}%
See \eqref{eq:25}.

Consider \cref{prop:bow_factor}. We group $w_{i,1}$, \dots, $w_{i,\bv_i}$ into $\{ w'_{i,k}\}$ and $\{ w''_{i,l}\}$ ($i\neq N$),
and $\pm w_{N,1}$, \dots, $\pm w_{N,\bv_N}$ into $\{ \pm w'_{N,k}\}$ and $\{ \pm w''_{N,l}\}$. We define $y'_{i,k}$,
$y''_{i,k}$  ($i\neq N$) and $y^{\pm\prime}_{N,k}$, $y^{\pm\prime\prime}_{N,l}$ ($k=1,\dots,\bv'_i$, $l=\bv'_i+1,\dots,\bv_i$) for $\cM(\underline{\bv}',\underline{\bw})$,
$\cM(\underline{\bv}'',\underline{\bw})$ as for $y_{i,k}$ for $\cM(\underline{\bv},\underline{\bw})$. We then have the following relations
under the isomorphism in \cref{prop:bow_factor}:
\begin{equation}\label{eq:35}
\begin{gathered}
  y_{i,k} = \begin{cases}
    y'_{i,k} \prod_{l=\bv'_i+1}^{\bv_i} (w'_{i,k} - w''_{i,l}) & \text{if $1\le k\le\bv'_i$},
    \\
    y''_{i,k} \prod_{l=1}^{\bv'_i} (w''_{i,k} - w'_{i,l}) & \text{if $\bv'_i+1 \le k\le\bv_i$}
  \end{cases}
  \qquad\text{for $i\neq N$},
\\
  y_{N,k}^\pm = \begin{cases}
    \displaystyle{y^{\pm\prime}_{N,k} \prod_{l=\bv'_N+1}^{\bv_N} ((w'_{N,k})^2 - (w''_{N,l})^2)} & \text{if $1\le k\le\bv'_N$},
    \\
    \displaystyle{y^{\pm\prime\prime}_{N,k} \prod_{l=1}^{\bv'_N} ((w''_{N,k})^2 -(w'_{N,l})^2)} & \text{if $\bv'_N+1 \le k\le\bv_N$}.
  \end{cases}
\end{gathered}
\end{equation}
See \cite[Lemma~6.11]{2016arXiv160602002N}.
In particular, $\hat s_{N,k,\pm}$ is unchanged under the factorization in \cref{prop:bow_factor}, except the notational change:
$w_{N,k}$ is either $w'_{N,k}$ or $w''_{N,k}$ according to grouping.

\subsection{Second factorization}

We take the last component $\cM\to \mathbb A^{(\bv_N)}$ of $\Psi$ in \eqref{eq:31}
and consider $\cM\times_{\mathbb A^{(\bv_N)}}\tilde{U}$ for $\tilde{U}$ in \eqref{eq:32}.
(We apply the definition to $\mathbb A^{(\bv_N)}$ instead of $\mathbb A^{(r)}$.)
Recall that we regard $\tilde{U}$ as a grouping of eigenvalues of $B_N$ into
$\{ w_{N,k} \} \cup \{ - w_{N,k} \}$.
We want to apply \cref{prop:2ndfactor} to the rightmost higher triangle part
of \eqref{eq:27}.

Since $B_N$ and $B_N^0$ have the same eigenvalues, we get a decomposition
of $V^0_N$ also by grouping of eigenvalues of $B_N^0$. Therefore, we also
need to consider the factorization of the $(N-1)$-th triangle. We take the following
subset $(\mathbb A^{(\bv_{N-1})}\times\tilde{U})_{\mathrm{disj}}$ of 
$\mathbb A^{(\bv_{N-1})}\times\tilde{U}$:
\begin{equation*}
  \{ \{ w_{N-1,m} \} \times \{ w_{N,k} \} \mid
    w_{N-1,m}\neq -w_{N,k} \text{ for any pair $(k,m)$}\}.
\end{equation*}
Note that we allow a possibility of $w_{N-1,m} = w_{N,k}$.
We take the last \emph{two} components of $\Psi$ to consider
$\cM\to\mathbb A^{(\bv_{N-1})}\times\mathbb A^{(\bv_N)}$.

Let ${}^{\mathrm{A}}\cM$ be the usual b-balanced bow variety defined by 
replacing the last part of \eqref{eq:27} as
\begin{equation*}
  \begin{tikzcd}[column sep=small,baseline=(current  bounding  box.center)]
    |[alias=before]|
    & |[alias=left]| V_{N-1}^{\bw_{N-1}} \arrow[rr, "{}'A_{N-1}"]
    \arrow[dr,"b_{N-1}"']
    \arrow[out=120,in=60,loop,looseness=3, "B_{N-1}"]
    \arrow[dotted, from=before, to=left, -]
    &&
    {}'V_N^0 \arrow[shift left=1,rr,"{}'C_{1,N}"]
    \arrow[out=120,in=60,loop,looseness=3, "{}'B^0_N"]
    &&
    {}'V_N^1 \arrow[shift left=1,ll,"{}'D_{1,N}"] \arrow[shift left=1,rr,"{}'C_{2,N}"]
    &&
    \cdots \arrow[shift left=1,ll,"{}'D_{2,N}"] \arrow[shift left=1,rr,"{}'C_{2\bw_N,N}"]
    &&
    {}'V_N^{2\bw_N} \arrow[shift left=1,ll,"{}'D_{2\bw_N,N}"]
    \arrow[out=120,in=60,loop,looseness=3, "{}'B_N^{2\bw_N}"]
    \arrow[dr,"{}'b_N"']
    &
    \\
    && \CC \arrow[ur,"{}'a_N"'] &&&&&&&& \CC 
  \end{tikzcd},
\end{equation*}
where $\dim {}'V_N^a = \bv_N$ for $a=0,\dots, 2\bw_N$. Taking eigenvalues
of $B_{N-1}$ and ${}'B_N^0$, we have a morphism
${}^{\mathrm{A}}\cM\to \mathbb A^{(\bv_{N-1})}\times\mathbb A^{(\bv_N)}$.
Note that ${}^{\mathrm{A}}\cM$ has dimension vectors $\underline{\bv}$, $\underline{\bw}$,
formally the same as those for $\cM$, except that $\bw_N$ is doubled. Therefore, we omit them from the notation.

We define the last components of the coordinates of this bow variety as $w_{N,1}$, \dots, $w_{N,\bv_N}$ and
${}^{\mathrm{A}} y_{N,1}$, \dots, ${}^{\mathrm{A}} y_{N,\bv_N}$, where
\begin{equation*}
    {}^{\mathrm{A}} y_{N,k} = {}'b_N \prod_{\substack{1\le l\le \bv_N \\ l\neq k}} ({}'B_N^{2\bw_N} - w_{N,l})\;
    {}'C_{2\bw_N,N}\dots {}'C_{1,N} {}'a_N.
\end{equation*}
Other $y_{i,k}$'s are defined exactly as in \eqref{eq:36}.

\begin{Proposition}\label{prop:s_vs_y}
  We have an isomorphism
  \begin{equation*}
    \cM\times_{\mathbb A^{(\bv_{N-1})}\times\mathbb A^{(\bv_N)}}
    (\mathbb A^{(\bv_{N-1})}\times\tilde{U})_{\mathrm{disj}} \cong
    {}^{\mathrm{A}}\cM\times_{\mathbb A^{(\bv_{N-1})}\times\mathbb A^{(\bv_N)}}
    (\mathbb A^{(\bv_{N-1})}\times\tilde{U})_{\mathrm{disj}}
  \end{equation*}
  such that $y_{i,k}$ \textup($i\neq N$\textup), $w_{N,k}$'s for $\cM$ and ${}^{\mathrm{A}}\cM$ are identified, and the remaining
  \'etale rational coordinates are identified by
  \begin{equation*}
      \hat s_{N,k,+} = {}^{\mathrm{A}} y_{N,k}.
  \end{equation*} 
\end{Proposition}

\begin{proof}
  Over $\tilde{U}$ we decompose $V_N^{\bw_N}$ as ${}'V_N^{\bw_N}\oplus {}''V_N^{\bw_N}$
  according to the grouping $\{ w_{N,k}\} \cup \{ -w_{N,k}\}$ of eigenvalues
  of $B_N$. We use \cref{prop:2ndfactor} to replace the rightmost higher
  triangle part. Linear maps in $\cT$ are displayed as
  \begin{equation*}
    \begin{tikzcd}
      {}'V_N^{\bw_N}
    \arrow[out=120,in=60,loop,looseness=3, "{}'B_N"]
    \arrow[r, "g", "\cong"']
    & {}''V_N^{\bw_N}
    \arrow[out=120,in=60,loop,looseness=3, "-g{}\;'B_N g^{-1}"]
    \end{tikzcd}.
  \end{equation*}

  We have the corresponding decomposition $V_N^a = {}'V_N^a\oplus {}'' V_N^a$
  for $a=0,\dots, \bw_N$.
  Linear maps $B_N$, $B_N^0$, $C_{a,N}$, $D_{a,N}$ respect the decomposition.
  We denote by ${}'B_N$, ${}''B_N$, etc, the corresponding restrictions of
  $B_N$, etc. We can use the factorization of two-way parts in 
  \cite[Prop.~3.14]{2016arXiv160602002N}.

  Let $(\mathbb A^{(\bv_{N-1})}\times \mathbb A^{(\bv_N)}\times\mathbb A^{(\bv_N)})_{\mathrm{disj}}$
  be an open subset of $\mathbb A^{(\bv_{N-1})}\times \mathbb A^{(\bv_N)}\times\mathbb A^{(\bv_N)}$
  given by
  \begin{equation*}
    \{ (\{ w_{N-1,m}\}, \{ w'_{N,k}\}, \{ w''_{N,l}\} ) \mid
      w'_{N,k}\neq w''_{N,l} \text{ for all $(k,l)$},\quad
      w_{N-1,m}\neq w''_{N,l} \text{ for all $(m,l)$} \}.
  \end{equation*}
  By \cite[Prop.~3.6]{2016arXiv160602002N} we have a factorization
  \begin{multline*}
    \left[
      {\mathbb M}_{\tri}(V_{N-1}^{\bw_{N-1}},V_N^0,\CC)/\GL(V_N^0)\right]\times_{\mathbb A^{(\bv_{N-1})}\times\mathbb A^{(2\bv_N)}}
      (\mathbb A^{(\bv_{N-1})}\times \mathbb A^{(\bv_N)}\times\mathbb A^{(\bv_N)})_{\mathrm{disj}}
      \\
    \cong
    \begin{aligned}
    & \left[
      {\mathbb M}_{\tri}(V_{N-1}^{\bw_{N-1}},{}'V_N^0,\CC)
      \times {\mathbb M}_{\tri}(0,{}''V_N^0,\CC)/\GL({}'V_N^0)\times\GL({}''V_N^0)
      \right]
      \\
      &\qquad\qquad\qquad\qquad\qquad\qquad
      \times_{\mathbb A^{(\bv_{N-1})}\times\mathbb A^{(\bv_N)}\times\mathbb A^{(\bv_N)}}
      (\mathbb A^{(\bv_{N-1})}\times \mathbb A^{(\bv_N)}\times\mathbb A^{(\bv_N)})_{\mathrm{disj}}.
    \end{aligned}
  \end{multline*}
  Since $(\mathbb A^{(\bv_{N-1})}\times\tilde{U})_{\mathrm{disj}}$
  is a subset of $(\mathbb A^{(\bv_{N-1})}\times \mathbb A^{(\bv_N)}\times\mathbb A^{(\bv_N)})_{\mathrm{disj}}$
  by $\{ w_{N-1,m} \} \times \{ w_{N,k}\} \mapsto
   \{ w_{N-1,m}\} \times \{ w_{N,k} \} \times \{ -w_{N,k} \}$,
  we have the induced factorization of $\cM$. In particular,
  we have ${}'A_{N-1}$, ${}'a_{N}$ from ${\mathbb M}_{\tri}(V_{N-1}^{\bw_{N-1}},{}'V_N^0,\CC)$
  and ${}''a_N$ from ${\mathbb M}_{\tri}(0, {}''V_N^0,\CC)$.

  The double prime part goes like
  \begin{equation*}
    \begin{tikzcd}[column sep=small,baseline=(current  bounding  box.center)]
      & {}''V_N^0 \arrow[shift left=1,rr,"{}''C_{1,N}"]
    \arrow[out=120,in=60,loop,looseness=3, "{}''B^0_N"]
    &&
    {}''V_N^1 \arrow[shift left=1,ll,"{}''D_{1,N}"] \arrow[shift left=1,rr,"{}''C_{2,N}"]
    &&
    \cdots \arrow[shift left=1,ll,"{}''D_{2,N}"] \arrow[shift left=1,rr,"{}''C_{\bw_N,N}"]
    &&
    {}''V_N^{\bw_N} \arrow[shift left=1,ll,"{}''D_{\bw_N,N}"]
    \arrow[out=120,in=60,loop,looseness=3, "-g{}\; 'B_N g^{-1}"]
    \\
    \CC \arrow[ur,"{}''a_N"'] &&&&&&&
    \end{tikzcd}.
  \end{equation*}

  We identify ${}''V_N^{\bw_N}$ with ${}'V_N^{\bw_N}$ by $g$, and set 
  \begin{equation*}
    {}'V_N^{\bw_N+a} \defeq {}''V_N^{\bw_N-a}, \quad
    \begin{aligned}
      & {}'C_{\bw_N+a,N} \defeq -{}''D_{\bw_N-a+1,N} \\
      & {}'D_{\bw_N+a,N} \defeq {}''C_{\bw_N-a+1,N}  
    \end{aligned}
     \quad
    \text{for $a=1,\dots, \bw_N$},\quad
    {}'B_N^{2\bw_N} \defeq -{}''B^0_N.
  \end{equation*}
  
  We use \cref{prop:symmetry} to replace the second triangle factor 
  by
   ${\mathbb M}_{\tri}({}''V_N^0,0,\CC)$. We denote the corresponding $b$-component
  by ${}'b_N \colon {}''V_N^0 = {}'V_N^{2\bw_N} \to \CC$.
  
  Combining all factorizations and renaming of vector spaces and linear maps (up to sign), we get an isomorphism.

\begin{NB}
  To compare the last components of $y$-coordinates, we use their compatibility with the factorization 
  by \eqref{eq:35} for $\cM$ and 
  \cite[Lemma~6.11]{2016arXiv160602002N} for ${}^{\mathrm{A}}\cM$. Then it is enough to check the identification in the example
  in \cref{subsec:Dell}.
  Since the factor $\prod_{l\neq k} (w_{N,k} - w_{N,l})^{-1}$ is included in the identification, we need to check
  $\hat s_{N,k,+} = {}^{\mathrm{A}} y_{N,k}$ in the example.

  From the proof of \cref{prop:Dell}, we see that $C_{\ell\cdots 1}$ has eigenvalues $y^\pm_{N,k}$ for eigenspaces 
  of $B_N$ with eigenvalues $\pm w_{N,k}$. See \eqref{eq:33}.
  \begin{NB2}
    The eigenspace is $\CC\left[\begin{smallmatrix}
      \pm w_{N,k} \\ 1
    \end{smallmatrix}\right]$.
  \end{NB2}%
  Similarly, $D_{1\cdots \ell}$ has eigenvalues $(\mp w_{N,k})^{\bw_N} / y^\pm_{N,k}$ for eigenspaces 
  of $B_N$ with eigenvalues $\pm w_{N,k}$ by \eqref{eq:34}. From the above construction, 
  \[
  {}'C_{2\bw_N,N}\cdots {}'C_{1,N} = (-1)^{\bw_N}{}''D_{1,N}\cdots {}''D_{\bw_N,N} {}'C_{\bw_N,N}\cdots {}'C_{1,N}.
  \]
  It has eigenvalue $(-w_{N,k})^{\bw_N} y^+_{N,k}/ y^-_{N,k} = \hat s_{N,k,+}$.
\end{NB}%
  Let us compare the last components of $y$-coordinates. We may assume that $w_{N,1}$, \dots, $w_{N,\bv_N}$
  are distinct and nonzero. We diagonalize ${}'B_N$, identify ${}''V_N^{\bw_N}$ with
  ${}'V_N^{\bw_N}$ by $g$, and choose bases of the other $V_N^a$ so that all $C$, $D$ are diagonal.
  Let ${}'a_k$, ${}''a_k$ be the components of ${}'a_N$, ${}''a_N$, and ${}'c_k$, ${}''c_k$ be the eigenvalues of
  ${}'C_{\bw_N,N}\cdots {}'C_{1,N}$, ${}''C_{\bw_N,N}\cdots {}''C_{1,N}$.
  Since $b_N = \begin{bmatrix} 1 & -1\end{bmatrix}$ by \cref{prop:2ndfactor}, $y_{N,k}^+$ and $y_{N,k}^-$ are
  \begin{equation*}
    2w_{N,k}\prod_{l\neq k}(w_{N,k}^2 - w_{N,l}^2)\, {}'c_k\, {}'a_k \quad\text{and}\quad
    2w_{N,k}\prod_{l\neq k}(w_{N,k}^2 - w_{N,l}^2)\, {}''c_k\, {}''a_k
  \end{equation*}
  times the $k$-th coordinate vector respectively. Hence
  $\hat s_{N,k,+} = (-w_{N,k})^{\bw_N} {}'c_k\, {}'a_k/({}''c_k\, {}''a_k)$.

  On the other hand, ${}''D_{1,N}\cdots{}''D_{\bw_N,N}$ has eigenvalues $w_{N,k}^{\bw_N}/{}''c_k$, hence
  ${}'C_{2\bw_N,N}\cdots {}'C_{1,N}$ has eigenvalues $(-w_{N,k})^{\bw_N}{}'c_k/{}''c_k$.
  By the proof of \cref{prop:symmetry}, ${}'b_N$ is characterized by
  ${}'b_N ({}'B_N^{2\bw_N})^j {}''a_N = \delta_{j,\bv_N-1}$ \textup($0\le j < \bv_N$\textup).
  Therefore its components are
  $\bigl({}''a_k\prod_{l\neq k}(w_{N,k}-w_{N,l})\bigr)^{-1}$. The product cancels with the one in the definition of
  ${}^{\mathrm{A}}y_{N,k}$, and we get
  ${}^{\mathrm{A}}y_{N,k} = (-w_{N,k})^{\bw_N} {}'c_k\, {}'a_k/({}''c_k\, {}''a_k) = \hat s_{N,k,+}$.
\end{proof}

By \cref{prop:s_vs_y}, we see that $((y_{i,k})_{\substack{i=1,\dots,N-1
\\ k=1,\dots,\bv_i}}, (s_{N,k,+})_{k=1,\dots,\bv_N})$ together with $w_{i,k}$ gives \'etale birational
coordinates of $\cM(\underline{\bv},\underline{\bw})$.

\subsection{Isomorphism}

Recall that we introduced \'etale birational coordinates
$(\sy_{i,k}, \sfs_{N,k,+})$ of $\cM_C(\bG,\bN)$ in \cref{subsec:coord_Coulomb}.

We define a birational isomorphism $\Tilde\Xi^\circ\colon \cM_C(\bG,\bN)
\times_{\prod_i \mathfrak t_i/\Weyl_i} \prod_i\mathfrak t_i
\dashrightarrow 
\cM(\underline{\bv},\underline{\bw})\times_{\mathbb A^{(\underline{\bv})}} \mathbb A^{|\underline{\bv}|}$
by sending
$w_{i,k}$ (function on $\mathfrak t_i$) to $w_{i,k}$ (function on $\mathbb A^{\bv_i}$),
$y_{i,k}$ to $\iota_*\sy_{i,k}$, and
$s_{N,k,+}$ to $\iota_*\sfs_{N,k,+}$.
We have $s_{N,k,+} s_{N,k,-} = (-w_{N,k}^2)^{\bw_N} \prod_l (w_{N-1,l}^2 - w_{N,k}^2)$ by definition in \eqref{eq:37}, and
also $\sfs_{N,k,+} \sfs_{N,k,-} = (-w_{N,k}^2)^{\bw_N} \prod_l (w_{N-1,l}^2 - w_{N,k}^2)$ by \cite[Th.~4.1]{2016arXiv160103586B}.
Here we use $V_N = \bigoplus_{k=1}^{\bv_N} \CC_{w_{N,k}}\oplus \CC_{-w_{N,k}}$ as a $\bT$-module.

The Weyl group $\Weyl_i$ for $i\neq N$ permutes $w_{i,k}$, $y_{i,k}$ and $\iota_*\sy_{i,k}$
for $k=1,\dots,\bv_i$. Similarly, $\Weyl_N$ additionally changes $w_{N,k}\leftrightarrow - w_{N,k}$,
$s_{N,k,+}\leftrightarrow s_{N,k,-}$, $\iota_*\sfs_{N,k,+}\leftrightarrow \iota_*\sfs_{N,k,-}$.
Therefore, $\tilde\Xi^\circ$ is $\prod_i \Weyl_i$ equivariant, hence descends to
$\Xi^\circ\colon \cM_C(\bG,\bN)\dashrightarrow \cM(\underline{\bv},\underline{\bw})$.

\begin{Theorem}\label{thm:main}
  $\Xi^\circ$ extends to a biregular isomorphism $\Xi\colon\cM_C(\bG,\bN)\xrightarrow{\cong}
  \cM(\underline{\bv},\underline{\bw})$.
\end{Theorem}

\begin{proof}
We use \cite[Th.~5.26]{2016arXiv160103586B}. The assumption of the
extension from the complement of a codimension $2$ locus in $\cM$ is satisfied
by \cref{lem:basic_properties} after taking $\cG$-invariants.
Therefore, it is enough to check the property 2) in \cite[Th.~5.26]{2016arXiv160103586B},
i.e., $\Xi^\circ$ extends over generic points of generalized root hyperplanes.
Here `generic' means that it is not contained in other generalized root hyperplanes. 
Recall generalized root hyperplanes are either roots of $\bG$ or nonzero weights of $\bN$
\cite[Def.~5.2]{2016arXiv160103586B}.
In our case, roots are $w_{i,k} - w_{i,l}$ ($i\neq N$, $k\neq l$),
$w_{N,k}\pm w_{N,l}$ ($k\neq l$), $\pm 2 w_{N,k}$. Nonzero weights are
$w_{i,k} - w_{i-1,l}$ ($i\neq N$), $w_{i,k}$ (if $\bw_i\neq 0$),
$\pm w_{N,k} - w_{N-1,m}$, $\pm w_{N,k}$ (if $\bw_N\neq 0$). The final
$\pm w_{N,k} = 0$ has already appeared as a root hyperplane.

We may assume $w_{N,k}(t) \neq 0$ on a generic point $t$ of a generalized root hyperplane
except $w_{N,k} = 0$.
We may further assume $w_{N,k}\neq -w_{N-1,m}$. This is obvious if
the generalized root hyperplane is not $w_{N,k} = -w_{N-1,m}$.
For $w_{N,k} = -w_{N-1,m}$, we can replace $w_{N,k}$ by $-w_{N,k}$ by a Weyl
group element, as $w_{N,k} \neq w_{N-1,m}$.
Therefore \cref{prop:s_vs_y} is applicable: $\cM(\underline{\bv},\underline{\bw})$
can be replaced by ${}^{\mathrm{A}}\cM(\underline{\bv},\underline{\bw})$.
On the Coulomb branch side, we replace $\bG$ by $Z_{\bG}(t)$ where $t$
is a generic point in a generalized root hyperplane. 
Similarly, we replace $\bN$ by $Z_{\bG}(t)$-module $\bN^t$.
Since $w_{N,k}(t)\neq 0$ for
all $k$, $Z_{\bG}(t)$ is contained in $\prod_{i=1}^{N-1} \GL_{\bv_i} \times \GL_{\bv_N}$,
i.e., we replace the last factor $\grpSp_{2\bv_N}$ by $\GL_{\bv_N}$.
The check of the property 2) in \cite[Th.~5.26]{2016arXiv160103586B} is reduced
to one for the usual quiver gauge theory of type $\mathrm{A}$. The check was
already done in \cite{2016arXiv160602002N}. 
\begin{NB}
Note that the compatibility between
coordinates and the factorization was established in \eqref{eq:35} and \cref{prop:s_vs_y}:
coordinates differ only by invertible functions in $w_{i,k}$'s.
Note also that the additional factor $\prod_l (- w_{N-1,l} - w_{N,k})$ in $s_{N,k,+}$ (see \eqref{eq:37})
is also invertible as we assumed $w_{N,k}\neq - w_{N-1,l}$.
\end{NB}%
Note that $\hat s_{N,k,+}$ is equal to ${}^{\mathrm{A}}y_{N,k}$ by \cref{prop:s_vs_y}, hence
$s_{N,k,+}$ differs from it only by the factor $\prod_l (- w_{N-1,l} - w_{N,k})$ in \eqref{eq:37}.
It is invertible as we assumed $w_{N,k}\neq - w_{N-1,l}$.
Similarly $\sfs_{N,k,+}$ and $\sy_{N-1,m}$ differ from the corresponding classes for $(Z_{\bG}(t),\bN^t)$ only by
the invertible factors $(-w_{N,k})^{\bw_N}\prod_l(-w_{N-1,l}-w_{N,k})$ and $\prod_k (-w_{N,k}-w_{N-1,m})$ respectively.

Finally for the generalized root hyperplane $w_{N,k} = 0$, we apply
\cref{prop:bow_factor} to reduce to the case
$\bv_i = 0$ ($i\neq N$), $\bv_N = 1$. 
By \cite[\S{}4(vi)]{2016arXiv160103586B}, $\sfs_{N,k,\pm}$ is identified with $\sfs_{N,k,\pm}^t\prod_{l}
(- w_{N-1,l} \mp w_{N,k})$ under the localization, where $\sfs_{N,k,\pm}^t$ is the corresponding coordinate
for the Coulomb branch of $(Z_{\bG}(t),\bN^t)$. 
See the proof of \cite[Th.~6.18]{2016arXiv160602002N} for the argument.
Therefore $\sfs_{N,k,\pm}^t$ is identified with
$\hat s_{N,k,\pm}$ in \eqref{eq:37}. Furthermore, it is identified with $s_\pm$ in \eqref{eq:25}.
This case was checked in \cref{subsec:Dell}.
\end{proof}

\subsection{Identifications of additional structures}

\begin{Proposition}
  The isomorphism $\Xi$ respects the symplectic structures on $\cM_C(\bG,\bN)$ and $\cM(\underline{\bv},\underline{\bw})$,
  if we multiply the Poisson bracket on the type $\mathrm{D}$ bow variety by $-1$.
\end{Proposition}

\begin{proof}
  The symplectic structure on $\cM_C(\bG,\bN)$ is determined by the Poisson brackets among
  \'etale birational coordinates. They are given by
  \begin{equation*}
    \begin{gathered}
      \{ w_{i,k}, w_{j,l} \} = 0,\quad
      \{ \sy_{i,k}, w_{j,l} \} = \delta_{i,j}\delta_{k,l} \sy_{i,k}, \quad 
      \{ \sfs_{N,k,+}, w_{j,l} \} = \delta_{N,j}\delta_{k,l} \sfs_{N,k,+},\\
      \{ \sy_{i,k}, \sy_{j,l} \} = 0 \quad\text{if $|i-j|\neq 1$},\quad
      \{ \sy_{i,k}, \sy_{i+1,l} \} = \frac{\sy_{i,k} \sy_{i+1,l}}{w_{i,k} - w_{i+1,l}},\\
      \{ \sy_{j,l}, \sfs_{N,k,+} \} = 0 \quad\text{if $j\neq N-1$},\quad 
      \{ \sy_{N-1,l}, \sfs_{N,k,+} \} = \frac{\sy_{N-1,l} \sfs_{N,k,+}}{w_{N-1,l} - w_{N,k}},\\
      \{ \sfs_{N,k,+}, \sfs_{N,l,+} \} = 0
    \end{gathered}
  \end{equation*}
  as in \cite[\S{}6.9.1]{2016arXiv160602002N}. Here we understand that indices $i$, $j$ and $i+1$ used
  for $\sy$ are between $1$ and $N-1$.
  \begin{NB}
    Indeed, we write $\sy_{i,k}$, $\sfs_{N,k,+}$ by coordinates $\sfu_{i,k}$, $\sfu_{N,k}$
    given by fundamental classes of points $w_{i,k}^*$, $w_{N,k}^*$ in the affine Grassmannian
    $\Gr_{\bT}$ of $\bT$. For $\sy_{i,k}$ with $i < N-1$, the formula is given by \cite[(6.16)]{2016arXiv160602002N}.
    On the other hand, $\sy_{N-1,k} = \sfu_{N-1,k} \prod_l (w_{N,l} - w_{N-1,k})(-w_{N,l}-w_{N-1,k})$
    as $V_N = \bigoplus_{k=1}^{\bv_N} \CC_{w_{N,k}}\oplus \CC_{-w_{N,k}}$.
    For $\sfs_{N,k,+}$, we have $\sfs_{N,k,+} = \sfu_{N,k} (-w_{N,k})^{\bw_N}\prod_l (-w_{N-1,l} - w_{N,k})$. Then we
    compute the Poisson brackets from $\{ \sfu_{i,k}, w_{j,l}\} = \delta_{ij} \delta_{kl} \sfu_{i,k}$.
  \end{NB}%
  
    Let us turn to the bow variety side. It is enough to compute the Poisson brackets on the open subset in
  \cref{prop:s_vs_y}. We further assume that $w_{i,1}$, \dots, $w_{i,\bv_i}$ are distinct for each $i$.
  Let $\omega$ and ${}^{\mathrm{A}}\omega$ be the symplectic forms on $\cM$ and ${}^{\mathrm{A}}\cM$ respectively.
  Since ${}^{\mathrm{A}}\cM$ is a usual bow variety, the Poisson brackets among $w_{i,k}$, $y_{i,k}$ \textup($i\neq N$\textup),
  ${}^{\mathrm{A}}y_{N,k}$ multiplied by $-1$ are given by the above formula with $\sy_{i,k}$, $\sfs_{N,k,+}$ replaced by $y_{i,k}$,
  ${}^{\mathrm{A}}y_{N,k}$ by \cite[\S{}6.9.1 and Prop.~6.20]{2016arXiv160602002N}. Equivalently, we have
  \begin{equation}\label{eq:Aomega}
    {}^{\mathrm{A}}\omega = \sum_{i=1}^{N-1}\sum_{k} dw_{i,k}\wedge d\log y_{i,k}
    + \sum_{k} dw_{N,k}\wedge d\log {}^{\mathrm{A}}y_{N,k}
    + \sum_{i=1}^{N-1}\sum_{k,l} \frac{dw_{i,k}\wedge dw_{i+1,l}}{w_{i,k} - w_{i+1,l}}.
  \end{equation}
  Therefore it is enough to show that $\omega$ is given by the same formula with ${}^{\mathrm{A}}y_{N,k}$ replaced by $s_{N,k,+}$.

  We first compare $\omega$ with ${}^{\mathrm{A}}\omega$ under the isomorphism in \cref{prop:s_vs_y}, following
  its construction step by step.
  The second factorization in \cref{prop:2ndfactor} respects the symplectic forms by \cref{rem:2ndfactor_symplectic}.
  The factorization of two-way parts also does, as $C_{a,N}$, $D_{a,N}$ are block diagonal.
  The identification of the double prime part with the right half of ${}^{\mathrm{A}}\cM$ is given by
  $(C,D)\mapsto (-D,C)$ and \cref{prop:symmetry}, both of which preserve the symplectic forms.
  Hence the difference comes only from the factorization of the triangle part between $V_{N-1}^{\bw_{N-1}}$ and
  $V_N^0 = {}'V_N^0\oplus{}''V_N^0$. It is given by the formula in \cref{rem:factor_symplectic}, where the first
  vector space $V_{N-1}^{\bw_{N-1}}$ is not decomposed, and the eigenvalues on ${}'V_N^0$, ${}''V_N^0$ are $w_{N,k}$ and
  $-w_{N,l}$ respectively. Therefore we get
  \begin{equation*}
    \omega - {}^{\mathrm{A}}\omega =
    \sum_{k,l} \frac{dw_{N,k}\wedge dw_{N,l}}{w_{N,k}+w_{N,l}}
    - \sum_{m,k} \frac{dw_{N-1,m}\wedge dw_{N,k}}{w_{N-1,m}+w_{N,k}}.
  \end{equation*}
  The first sum vanishes, as $dw_{N,k}\wedge dw_{N,l}$ is skew-symmetric in $k$, $l$, while the denominator is symmetric.

  On the other hand, we have $s_{N,k,+} = {}^{\mathrm{A}}y_{N,k}\prod_m (-w_{N-1,m} - w_{N,k})$
  by \eqref{eq:37} and \cref{prop:s_vs_y}. Hence
  \begin{equation*}
    \sum_k dw_{N,k}\wedge d\log s_{N,k,+} - \sum_k dw_{N,k}\wedge d\log {}^{\mathrm{A}}y_{N,k}
    = \sum_{m,k} \frac{dw_{N,k}\wedge dw_{N-1,m}}{w_{N-1,m} + w_{N,k}}
    = \omega - {}^{\mathrm{A}}\omega.
  \end{equation*}
  Thus $\omega$ is given by \eqref{eq:Aomega} with ${}^{\mathrm{A}}y_{N,k}$ replaced by $s_{N,k,+}$, as required.
\end{proof}

\begin{Proposition}
  The isomorphism $\Xi$ respects the Hamiltonian torus action on $\cM_C(\bG,\bN)$
  given by $\pi_1(\bG)^\wedge$,
  and the torus action on $\cM(\underline{\bv},\underline{\bw})$ given by multiplication on the bottom 
  $\CC$ of triangle parts.
\end{Proposition}

\begin{proof}
  Recall that $\cM_C(\bG,\bN)$ has an action of $\pi_1(\bG)^\wedge$, the Pontryagin
  dual of $\pi_1(\bG)$ by \cite[\S{}3(v)]{2016arXiv160103586B}. Since $\bG = \prod_{i=1}^{N-1}
  \GL(V_i)\times\grpSp(V_N)$, $\pi_1(\bG)^\wedge$ is $(N-1)$-dimensional torus $(\CC^\times)^{N-1}$.
  Its $i$th component $s_i$ ($1\le i\le N-1$) acts on $\iota_*\sy_{j,k}$ by $s_i^{\delta_{i,j}}\iota_*\sy_{j,k}$
  and trivially on $\iota_*\sfs_{N,k,+}$. Therefore $s_i$ is identified with $t_{i+1} t_i^{-1}$,
  where $t_i$ is acting on the bottom $\CC$ in the $i$th triangle part in \eqref{eq:28} counted
  from the left. (The $N$th one is between $\bv_{N-1}$ and $2\bv_N$.) cf.~\cite[Prop.~6.21]{2016arXiv160602002N}.
\end{proof}

\begin{Proposition}
  The isomorphism $\Xi$ respects the $\CC^\times$-action on $\cM_C(\bG,\bN)$
  given by the modified homological degree \textup(as explained in the proof below\textup)
  and the scaling $\CC^\times$-action on $\cM(\underline{\bv},\underline{\bw})$.
\end{Proposition}

\begin{proof}
  Recall that $\cM_C(\bG,\bN)$ has a $\CC^\times$-action given by the homological degree (\cite[\S{}3(v)]{2016arXiv160103586B}),
  modified after the monopole formula as explained in \cite[Remark~2.8(2)]{2016arXiv160103586B}. Let us denote the
  degree by $\deg_m$. We have
  \begin{equation*}
    \begin{gathered}
      \deg_m w_{i,k} = 2, \qquad \deg_m \sy_{i,k} = \bv_{i+1} + \bv_{i-1} + \bw_i \quad(i\neq N),\\
      \deg_m \sfs_{N,k,+} = 2\bv_{N-1} + 2\bw_N.
    \end{gathered}
  \end{equation*}
  See the argument in \cite[\S{}6.9.3]{2016arXiv160602002N}. Indeed, the computation is literally the same
  for $w_{i,k}$ and $\sy_{i,k}$ ($i\neq N$). For $\sfs_{N,k,+}$, we compute
  $2\sum_{\chi} \max(-\langle\chi,w_{N,k}^*\rangle,0)\dim\bN(\chi) = 2\bv_{N-1} + 2\bw_N$,
  as $V_N = \bigoplus_{k=1}^{\bv_N} \CC_{w_{N,k}}\oplus \CC_{-w_{N,k}}$ as a $\bT$-module.

  Now consider the scaling $\CC^\times$-action. Its action on (higher) triangle parts is defined in \cref{subsec:scaling}. The weights
  of $C$, $D$ in two-way parts are $1$, as in \cite[\S{}6.9.3]{2016arXiv160602002N} and \cref{sec:HW}.
  The weight of $w_{i,k}$ is $2$ by definition. The weight of $y_{i,k}$ ($i\neq N$) is the sum
  of $\bw_i$ for $C_{\bw_i,i}\cdots C_{1,i}$, $2(\bv_i-1)$ for $\prod_{l\neq k} (B_i - w_{i,l})$,
  $1+\bv_{i-1} - \bv_i$ for $a_i$, and $1+\bv_{i+1} - \bv_i$ for $b_i$. Therefore it is of weight
  $\bv_{i+1} + \bv_{i-1} + \bw_i$.
  Here $\bv_{i+1}$ is understood as $\dim V_N = 2\bv_N$ when $i=N-1$, both in $\deg_m$ and in the weight.
  The weight of $s_{N,k,+}$ is $2\bw_N + 2\bv_{N-1}$ by definition. Therefore the weights of the scaling
  $\CC^\times$-action match with $\deg_m$ under $\Xi$.
\end{proof}


\subsection{Deformation by flavor symmetry}\label{subsec:deformation}

In this subsection we show that the deformation of $\cM_C(\bG,\bN)$ given by the flavor symmetry
\cite[\S3(viii)]{2016arXiv160103586B} is identified with the deformation of the type $\mathrm{D}$ bow variety given by
changing the level of the moment map. This is an analog of \cite[\S6.8.2]{2016arXiv160602002N}.

Let $\bT_F$ be the product of maximal tori of $\GL(W_i)$ \textup($1\le i\le N-1$\textup) and $\GL(L_N)$. It acts on
$\bN$, and the action commutes with that of $\bG$.
Let $\mathfrak t_F$ be the Lie algebra of $\bT_F$. We take coordinates
$\nu = (\nu_{i,a})$ \textup($1\le i\le N$, $1\le a\le \bw_i$\textup) of $\mathfrak t_F$ so that weights of
$W_i$ \textup($i\neq N$\textup) and $L_N^*$ are $\nu_{i,1}$, \dots, $\nu_{i,\bw_i}$ and
$\nu_{N,1}$, \dots, $\nu_{N,\bw_N}$ respectively.
Therefore nonzero weights of $\bN$ with respect to $\bT\times \bT_F$ are
\begin{equation}\label{eq:def_weights}
  \begin{gathered}
    w_{i,k} - w_{i-1,l}, \quad w_{i,k} - \nu_{i,a} \quad (i\neq N),\\
    \pm w_{N,k} - w_{N-1,m}, \quad \pm w_{N,k} - \nu_{N,a}.
  \end{gathered}
\end{equation}
We consider
\begin{equation*}
  \cM_{C,\mathfrak t_F} \defeq \Spec (H^{(\bG\times \bT_F)(\cO)}_*(\cR_{\bG,\bN})) \to
  \Spec (H^*_{\bT_F}(\mathrm{pt})) = \mathfrak t_F.
\end{equation*}
Its fiber over $0$ is $\cM_C(\bG,\bN)$. We denote the fiber over $\nu\in\mathfrak t_F$ by $\cM_{C,\nu}$.

Let us turn to the bow variety side. We use the notation in \eqref{eq:30}, \eqref{eq:27}.
For $\nu\in\mathfrak t_F$, we consider the following deformation of the moment map equations $\bmu = 0$:
\begin{equation}\label{eq:def_mm}
  \begin{gathered}
    B_i^0 + D_{1,i}C_{1,i} = \nu_{i,1}, \qquad C_{\bw_i,i}D_{\bw_i,i} + B_i = \nu_{i,\bw_i},\\
    D_{a+1,i}C_{a+1,i} - C_{a,i}D_{a,i} = \nu_{i,a+1} - \nu_{i,a} \quad (1\le a \le \bw_i-1)
  \end{gathered}
\end{equation}
for $1\le i\le N$ with $\bw_i\neq 0$. We do not change the equation $B_i^0 = B_i$ for $i$ with $\bw_i = 0$.
Triangle parts and ${\mathbb M}_{\compoundcircdotted}$ are unchanged. In particular, we keep the equation $e_2 = 0$.
Let $\tilde\cM_\nu$ be the subscheme of $\mathbb M$ defined by \eqref{eq:def_mm}, and $\cM_\nu \defeq \tilde\cM_\nu\dslash\cG$.
Moving $\nu$, we define $\tilde\cM_{\mathfrak t_F}\subset \mathbb M\times\mathfrak t_F$ and
$\cM_{\mathfrak t_F} \defeq \tilde\cM_{\mathfrak t_F}\dslash\cG\to \mathfrak t_F$. As $\cG$ is reductive, the fiber of
$\cM_{\mathfrak t_F}$ over $\nu$ is $\cM_\nu$.

\begin{Remark}\label{rem:def_shift}
  We can change the level of the moment map by arbitrary scalars, including one for $\GL_{\bv_N}$ acting on $W$ in
  ${\mathbb M}_{\compoundcircdotted}$. There are $\sum_{i=1}^N (\bw_i+1) + 1$ parameters.
  On the other hand, we have the shift in \cref{subsec:shift} for each of the $N$ triangle parts, which changes the levels for the
  two $\GL$'s at its ends by opposite scalars. We also have the shift for the rightmost
  higher rank triangle part ${\mathbb M}_{\tri}(V_N^{\bw_N},0,W)$, which changes $e_2$ to $e_2+2\zeta\id_{\bv_N}$.
  In this way, $N+1$ parameters are absorbed, and
  we can normalize the equations to \eqref{eq:def_mm}. The number of the remaining parameters is
  $\sum_{i=1}^N \bw_i = \dim \mathfrak t_F$.
\end{Remark}

We set
\begin{equation*}
  B_i^a \defeq \nu_{i,a} - C_{a,i}D_{a,i} \quad (1\le a\le \bw_i).
\end{equation*}
By \eqref{eq:def_mm} we have $B_i^{\bw_i} = B_i$, and
$B_i^{a-1} = \nu_{i,a} - D_{a,i}C_{a,i}$ for $1\le a\le\bw_i$. Therefore
\begin{equation}\label{eq:def_commute}
  C_{a,i} B_i^{a-1} = B_i^a C_{a,i}, \qquad B_i^{a-1} D_{a,i} = D_{a,i} B_i^a.
\end{equation}
The characteristic polynomials of $B_i^{a-1}$ and $B_i^a$ are equal, as those of $C_{a,i}D_{a,i}$ and $D_{a,i}C_{a,i}$ are so.
Hence all $B_i^a$ \textup($0\le a\le\bw_i$\textup) have the same eigenvalues. We define
$\Psi_{\mathfrak t_F}\colon\cM_{\mathfrak t_F}\to \mathbb A^{(\underline{\bv})}\times\mathfrak t_F$ and its lift
$\tilde\Psi_{\mathfrak t_F}\colon\tilde\cM_{\mathfrak t_F}\to \mathbb A^{(\underline{\bv})}\times\mathfrak t_F$ as
in \eqref{eq:31}.

\begin{Lemma}\label{lem:def_factor}
  The factorization in \cref{prop:bow_factor} holds for $\cM_\nu(\underline{\bv},\underline{\bw})$ with the same parameter $\nu$ for both factors,
  over the same open subset $(\mathbb A^{(\underline{\bv}')}\times \mathbb A^{(\underline{\bv}'')})_{\mathrm{disj}}$.
\end{Lemma}

\begin{proof}
  By \eqref{eq:def_commute} $C_{a,i}$, $D_{a,i}$ preserve the decomposition of $V_i^a$ into the sum of generalized eigenspaces of $B_i^a$.
  Hence the factorization holds for two-way parts. (See also \cite[\S3.2.4]{2016arXiv160602002N}.)
  The factorizations of triangle parts and ${\mathbb M}_{\compoundcircdotted}$ are unchanged, as they are formulated in terms of $B_i$, $B_{i+1}^0$.
\end{proof}

\begin{Lemma}\label{lem:def_flat}
  \textup{(1)} $\tilde\cM_{\mathfrak t_F}$ is a complete intersection in $\mathbb M\times\mathfrak t_F$ of dimension
  $\dim\mathbb A^{(\underline{\bv})} + \dim\mathfrak t_F + \frac12\dim\mathbb M$.

  \textup{(2)} $\tilde\Psi_{\mathfrak t_F}$ is flat. In particular,
  $\cM_{\mathfrak t_F}\to\mathbb A^{(\underline{\bv})}\times\mathfrak t_F$ and $\cM_{\mathfrak t_F}\to \mathfrak t_F$ are flat.

  \textup{(3)} Let $U$ be an open subset of $\mathbb A^{(\underline{\bv})}\times\mathfrak t_F$ whose complement has codimension
  at least $2$, and $\jmath$ be its inclusion. Then
  $\Psi_{\mathfrak t_F *}\mathcal O_{\cM_{\mathfrak t_F}}\to\jmath_*\jmath^*\Psi_{\mathfrak t_F *}\mathcal O_{\cM_{\mathfrak t_F}}$
  is an isomorphism.
\end{Lemma}

\begin{proof}
  The proof of \cref{lem:dim_fiber} shows that nonempty fibers of $\tilde\Psi_{\mathfrak t_F}$ have dimension at most
  $\frac12\dim\mathbb M$. Indeed, the estimates for building blocks
  \cite[(E.1), (E.2)]{2016arXiv160602002N}, \cref{prop:fiber_dim} do not involve $\nu$. They hold for arbitrary conjugacy classes, as we can
  reduce to the case of a single eigenvalue by the factorization of each building block.
  In the two-way part with a nonzero eigenvalue, $C$ and $D$ are isomorphisms, and the estimate is obvious.
  The conjugacy classes of $C_{a,i}D_{a,i}$ and $D_{a+1,i}C_{a+1,i}$ differ only by a scalar shift by \eqref{eq:def_mm}, hence
  have the same dimension. Thus contributions of conjugacy classes cancel as before.
  There are only finitely many choices of conjugacy classes once a point in $\mathbb A^{(\underline{\bv})}\times\mathfrak t_F$ is fixed.

  As $\tilde\cM_{\mathfrak t_F}$ is defined by $\dim\cG$ equations, its irreducible components have dimension at least
  $\dim\mathbb M+\dim\mathfrak t_F - \dim\cG$, which is equal to
  $\dim\mathbb A^{(\underline{\bv})} + \dim\mathfrak t_F + \frac12\dim\mathbb M$ by \cref{lem:basic_properties}(1). Combining with the above estimate,
  we get (1), and also that all nonempty fibers of $\tilde\Psi_{\mathfrak t_F}$ have dimension $\frac12\dim\mathbb M$.
  Since $\tilde\cM_{\mathfrak t_F}$ is Cohen-Macaulay by (1) and $\mathbb A^{(\underline{\bv})}\times\mathfrak t_F$ is smooth, $\tilde\Psi_{\mathfrak t_F}$ is flat.
  The coordinate ring of $\cM_{\mathfrak t_F}$ is a direct summand of that of $\tilde\cM_{\mathfrak t_F}$ as a module over
  $\CC[\mathbb A^{(\underline{\bv})}\times\mathfrak t_F]$ by the reductivity of $\cG$. Hence it is also flat.
  The proof of (3) is the same as \cref{lem:basic_properties}(4).
\end{proof}

We define $y_{i,k}$ \textup($i\neq N$\textup) and $y_{N,k}^\pm$ by the same formulas as before. We modify \eqref{eq:37} as
\begin{equation}\label{eq:def_s}
  \hat s_{N,k,\pm} = \prod_{a=1}^{\bw_N} (\mp w_{N,k} - \nu_{N,a})\left(
    \frac{y_{N,k}^+}{y_{N,k}^-}\right)^{\pm 1},\quad
  s_{N,k,\pm} = \hat s_{N,k,\pm} \prod_{1\le l\le\bv_{N-1}}(-w_{N-1,l} \mp w_{N,k}).
\end{equation}
We have
\begin{equation}\label{eq:def_ss}
  s_{N,k,+}s_{N,k,-} = \prod_{a} (\nu_{N,a}^2 - w_{N,k}^2)\prod_l (w_{N-1,l}^2 - w_{N,k}^2).
\end{equation}
The formula \eqref{eq:35} remains true.

\begin{Lemma}\label{lem:def_s_vs_y}
  \cref{prop:s_vs_y} holds for $\cM_\nu$, where ${}^{\mathrm A}\cM$ is replaced by the deformation ${}^{\mathrm A}\cM_{{}^{\mathrm A}\nu}$
  defined as in \eqref{eq:def_mm} with parameters
  ${}^{\mathrm A}\nu_{i,a} = \nu_{i,a}$ \textup($i\neq N$\textup) and
  \begin{equation*}
    ({}^{\mathrm A}\nu_{N,1},\dots,{}^{\mathrm A}\nu_{N,2\bw_N})
    = (\nu_{N,1},\dots,\nu_{N,\bw_N},-\nu_{N,\bw_N},\dots,-\nu_{N,1}).
  \end{equation*}
\end{Lemma}

\begin{proof}
  The linear maps $C_{a,N}$, $D_{a,N}$ respect the decomposition $V_N^a = {}'V_N^a\oplus{}''V_N^a$ by \eqref{eq:def_commute}.
  We define ${}'C_{\bw_N+a,N}$, ${}'D_{\bw_N+a,N}$, ${}'B_N^{2\bw_N}$ as in the proof of \cref{prop:s_vs_y}, and set
  ${}'B_N^{\bw_N+a} \defeq -{}''B_N^{\bw_N-a}$. With $b = \bw_N-a+1$, we have
  \begin{equation*}
    \begin{split}
      & {}'C_{\bw_N+a,N}{}'D_{\bw_N+a,N} = -{}''D_{b,N}{}''C_{b,N} = -\nu_{N,b} + {}''B_N^{b-1}
      = -\nu_{N,b} - {}'B_N^{\bw_N+a},\\
      & {}'D_{\bw_N+a,N}{}'C_{\bw_N+a,N} = -{}''C_{b,N}{}''D_{b,N} = -\nu_{N,b} + {}''B_N^{b}
      = -\nu_{N,b} - {}'B_N^{\bw_N+a-1}.
    \end{split}
  \end{equation*}
  This is \eqref{eq:def_mm} with the parameter ${}^{\mathrm A}\nu_{N,\bw_N+a} = -\nu_{N,b}$.
  The comparison of coordinates is the same as before, except that
  ${}''D_{1,N}\cdots{}''D_{\bw_N,N}$ has eigenvalues $\prod_a (\nu_{N,a}+w_{N,k})/{}''c_k$. Hence
  \begin{equation*}
    {}^{\mathrm{A}}y_{N,k} = (-1)^{\bw_N}\prod_a (\nu_{N,a}+w_{N,k})\, \frac{{}'c_k\,{}'a_k}{{}''c_k\,{}''a_k}
    = \prod_a (-w_{N,k}-\nu_{N,a})\,\frac{y^+_{N,k}}{y^-_{N,k}} = \hat s_{N,k,+}.\qedhere
  \end{equation*}
\end{proof}

\begin{Theorem}\label{thm:deformation}
  The isomorphism $\Xi$ in \cref{thm:main} extends to an isomorphism
  \begin{equation*}
    \Xi_{\mathfrak t_F}\colon \cM_{C,\mathfrak t_F}\xrightarrow{\cong}\cM_{\mathfrak t_F}
  \end{equation*}
  of schemes over $\mathbb A^{(\underline{\bv})}\times\mathfrak t_F$. In particular, we have
  $\cM_{C,\nu}\cong\cM_\nu$ for any $\nu\in\mathfrak t_F$.
\end{Theorem}

\begin{proof}
  We define $\Xi^\circ_{\mathfrak t_F}$ by the same formula as $\Xi^\circ$, where $\iota_*\sy_{i,k}$, $\iota_*\sfs_{N,k,\pm}$ are now considered as
  $(\bT\times \bT_F)(\cO)$-equivariant classes, and $s_{N,k,\pm}$ is given by \eqref{eq:def_s}. It is the identity on $\nu_{i,a}$.
  By \cite[\S4(iii)]{2016arXiv160103586B} and \eqref{eq:def_weights}, $\sfs_{N,k,+}\sfs_{N,k,-}$ is equal to
  \begin{equation*}
    \prod_a (w_{N,k}-\nu_{N,a})(-w_{N,k}-\nu_{N,a})\prod_l (w_{N,k}-w_{N-1,l})(-w_{N,k}-w_{N-1,l}).
  \end{equation*}
  This is the same as \eqref{eq:def_ss}. Hence $\Xi^\circ_{\mathfrak t_F}$ is equivariant under $\prod_i\Weyl_i$.

  We apply \cite[Th.~5.26]{2016arXiv160103586B} to $\cM_{\mathfrak t_F}\to \mathbb A^{(\underline{\bv})}\times\mathfrak t_F$ as in
  \cite[\S6.8.2]{2016arXiv160602002N}. The assumption of the extension from the complement of a codimension $2$ locus is satisfied by
  \cref{lem:def_flat}(3).
  Generalized root hyperplanes are now considered in $\prod_i\mathfrak t_i\times\mathfrak t_F$. They are given by the roots
  $w_{i,k}-w_{i,l}$ \textup($i\neq N$, $k\neq l$\textup), $w_{N,k}\pm w_{N,l}$ \textup($k\neq l$\textup), $\pm 2w_{N,k}$ of $\bG$, and
  the weights in \eqref{eq:def_weights}.
  Over the complement of these hyperplanes, $C_{a,i}$, $D_{a,i}$ are isomorphisms, and $\Xi^\circ_{\mathfrak t_F}$ is an isomorphism by
  \cref{lem:def_factor} as before.
  Let $t$ be a generic point of a generalized root hyperplane. We check that $\Xi^\circ_{\mathfrak t_F}$ extends over $t$.

  First suppose that the hyperplane is not $w_{N,k}=0$. By the action of $\Weyl_N$, we may assume that none of
  $w_{N,k}(t) = -w_{N-1,m}(t)$, $w_{N,k}(t) = -w_{N,l}(t)$, $w_{N,k}(t) = -\nu_{N,a}(t)$ holds, as in the proof of \cref{thm:main}.
  Therefore \cref{lem:def_s_vs_y} is applicable, and we can replace $\cM_{\mathfrak t_F}$ by the family of ${}^{\mathrm A}\cM_{{}^{\mathrm A}\nu}$.
  On the Coulomb branch side, $Z_{\bG}(t)$ is contained in $\prod_{i=1}^{N-1}\GL_{\bv_i}\times\GL_{\bv_N}$.
  The weights of $\bN$ vanishing at $t$ are, up to sign, the same as those for the quiver gauge theory of type $\mathrm A$
  corresponding to ${}^{\mathrm A}\cM$, as $-w_{N,k}-\nu_{N,a} = - (w_{N,k}-{}^{\mathrm A}\nu_{N,2\bw_N+1-a})$.
  Hence the assertion is reduced to the case of type $\mathrm A$, which was checked in \cite[\S6.8.2]{2016arXiv160602002N}.
  Here the coordinates differ from those of type $\mathrm A$ only by factors which are invertible at $t$. Indeed, the factors are
  $\prod_a(-w_{N,k}-\nu_{N,a})\prod_l(-w_{N-1,l}-w_{N,k})$ for $\sfs_{N,k,+}$ and
  $\prod_k(-w_{N,k}-w_{N-1,m})$ for $\sy_{N-1,m}$ on the Coulomb branch side, and
  $\prod_l(-w_{N-1,l}-w_{N,k})$ for $s_{N,k,+}$ on the bow variety side. 

  Next suppose that the hyperplane is $w_{N,k}=0$. By \cref{lem:def_factor} we may assume $\bv_i=0$ \textup($i\neq N$\textup), $\bv_N=1$. Since
  $t$ is generic, we have $\nu_{N,a}(t)\neq 0$ for any $a$. Therefore $D_{a,N}C_{a,N} = \nu_{N,a} - B_N^{a-1}$ is invertible around $t$,
  and hence $C_{a,N}$, $D_{a,N}$ are isomorphisms. We identify $V_N^a$ with $V_N^{\bw_N}$ by $C$'s. Then $\cM_{\mathfrak t_F}$ is identified with the product of the variety
  in \cref{subsec:Dell} with $\ell=0$ and $\mathfrak t_F$ around $t$. The functions $y^\pm$ are unchanged, hence
  $\hat s_{N,k,\pm} = s_{\pm}|_{\ell=0}\prod_a (\mp w_{N,k}-\nu_{N,a})$, where $s_\pm|_{\ell=0}$ is the function
  \eqref{eq:25} for $\ell=0$.
  On the Coulomb branch side, we have $\bN^t = 0$, and $\sfs_{N,k,\pm}$ is identified with
  $\sfs^t_{N,k,\pm}\prod_a(\mp w_{N,k}-\nu_{N,a})\prod_l(-w_{N-1,l}\mp w_{N,k})$ under the localization by \cite[\S{}4(vi)]{2016arXiv160103586B}, where
  $\sfs^t_{N,k,\pm}$ is the coordinate for $(Z_{\bG}(t),\bN^t)$. Therefore $\sfs^t_{N,k,\pm}$ is identified with $s_\pm|_{\ell=0}$.
  This case was checked in \cref{prop:Dell}, \cref{lem:Dell-classes} with $\ell=0$.

  The last assertion follows by taking fibers over $\nu$.
\end{proof}

\begin{Remark}\label{rem:def_str}
  (1) We let $\CC^\times$ act on $\mathfrak t_F$ with weight $2$. Then $\Xi_{\mathfrak t_F}$ respects the $\CC^\times$-actions in the previous
  subsection, as both \eqref{eq:def_mm} and \eqref{eq:def_s} are homogeneous.

  (2) The Poisson brackets among the coordinates $w_{i,k}$, $y_{i,k}$, $s_{N,k,+}$ are independent of $\nu$, where $\nu_{i,a}$ are Poisson central.
  Indeed, on the Coulomb branch, $\nu$ enters only through the factor $\prod_a (-w_{N,k}-\nu_{N,a})$ in $\sfs_{N,k,+}$, which does not contribute to the brackets.
  On the bow variety, we have $D_{a,i} = (\nu_{i,a}-B_i^{a-1})C_{a,i}^{-1}$ over the open locus, and the contribution of $\nu_{i,a}$ to
  the symplectic form disappears in the coordinates.
  Therefore $\cM_{C,\nu}\cong\cM_\nu$ also respects the symplectic structures up to $-1$.
\end{Remark}

\begin{Remark}\label{rem:def_Dell}
  Consider the example in \cref{subsec:Dell}, i.e., $N=1$, $\bv_1=1$, $\bw_1=\ell$. We write $\nu_a$ for $\nu_{1,a}$, and set
  \begin{equation*}
    \xi = \frac{(-1)^\ell}{4w}(\hat s_+ - \hat s_-), \qquad
    \eta = \frac1{4w^2}\Bigl((-1)^\ell(\hat s_+ + \hat s_-) - 2\prod_{a=1}^\ell\nu_a\Bigr), \qquad \delta = -w^2.
  \end{equation*}
  They specialize to the functions in \cref{subsec:Dell} at $\nu=0$, where the product is understood as $1$ if $\ell=0$.
  By the same argument as in the proof of \cref{prop:Dell}, where the open subset $\{\delta\neq 0\}$ is replaced by
  $\{\delta\neq 0,\ \delta\neq -\nu_a^2\ (1\le a\le\ell)\}$, $\cM_\nu$ is isomorphic to the surface
  \begin{equation}\label{eq:def_Dell}
    \xi^2 = -\delta\eta^2 + \Bigl(\prod_{a=1}^\ell\nu_a\Bigr)\eta
    + \frac1{4\delta}\Bigl(\prod_{a=1}^\ell(\delta+\nu_a^2) - \prod_{a=1}^\ell \nu_a^2\Bigr).
  \end{equation}
  \begin{NB}
    We have $C_{\ell\cdots 1}D_{1\cdots\ell} = \prod_a(\nu_a - X)$. Write
    $C_{\ell\cdots 1} = u+vX$, $D_{1\cdots\ell} = u'+v'X$, $\prod_a (\nu_a - X) = p_0 + p_1 X$, where $p_0$, $p_1$ are polynomials in $\delta$, $\nu_a$. Then
    $uu' - \delta vv' = p_0$, $uv'+vu' = p_1$. We have
    \begin{equation*}
      \xi = \frac12(vu'-uv'), \qquad \eta = -vv' - \frac1{2\delta}\Bigl(p_0-\prod_a\nu_a\Bigr).
    \end{equation*}
    Since $p_0|_{\delta=0} = \prod_a\nu_a$, $\eta$ is regular, and $uu'$, $uv'$, $vu'$, $vv'$ are polynomials in $\xi$, $\eta$, $\delta$, $\nu_a$.
    The equation follows from $\hat s_+\hat s_- = \prod_a(\nu_a^2+\delta)$, as
    $(-1)^\ell\hat s_\pm = 2w^2\eta \pm 2w\xi + \prod_a\nu_a$.
  \end{NB}%
  The last term is $\frac14(\delta^{\ell-1}+\sigma_1\delta^{\ell-2}+\dots+\sigma_{\ell-1})$, where $\sigma_j$ is the $j$-th elementary symmetric polynomial
  in $\nu_1^2$, \dots, $\nu_\ell^2$. The coefficients $\sigma_1$, \dots, $\sigma_{\ell-1}$ and $\prod_a\nu_a$ are generators of the invariant ring of the Weyl group of type
  $\mathrm{D}_\ell$. For $\ell\ge 4$, $1$, $\delta$, \dots, $\delta^{\ell-2}$, $\eta$ form a basis of the Jacobian ring of the type $\mathrm{D}_\ell$ singularity. Hence \eqref{eq:def_Dell} is
  the pull-back of its semi-universal deformation to $\mathfrak t_F$.
\end{Remark}

\bibliographystyle{myamsalpha}
\bibliography{nakajima,mybib,orthsymp,3d_mirror_physics}

\providecommand{\noopsort}[1]{}\providecommand{\noopsort}[1]{}\def\cprime{$'$} \def\cprime{$'$} \def\cprime{$'$} \def\cprime{$'$} \def\cprime{$'$} \def\cftil#1{\ifmmode\setbox7\hbox{$\accent"5E#1$}\else \setbox7\hbox{\accent"5E#1}\penalty 10000\relax\fi\raise 1\ht7 \hbox{\lower1.15ex\hbox to 1\wd7{\hss\accent"7E\hss}}\penalty 10000 \hskip-1\wd7\penalty 10000\box7}
\providecommand{\bysame}{\leavevmode\hbox to3em{\hrulefill}\thinspace}
\providecommand{\MR}{\relax\ifhmode\unskip\space\fi MR }
\providecommand{\MRhref}[2]{%
  \href{http://www.ams.org/mathscinet-getitem?mr=#1}{#2}
}
\providecommand{\href}[2]{#2}
\begin{thebibliography}{dBHOO97}

\bibitem[BFN18]{2016arXiv160103586B}
A.~{Braverman}, M.~{Finkelberg}, and H.~{Nakajima}, \emph{{Towards a mathematical definition of Coulomb branches of $3$-dimensional $\mathcal N=4$ gauge theories, II}}, Adv. Theor. Math. Phys. \textbf{22} ({\noopsort{2016}}2018), no.~5, 1071--1147, \href{http://arxiv.org/abs/1601.03586}{{\ttfamily arXiv:1601.03586 [math.RT]}}.

\bibitem[BFN19a]{2016arXiv160403625B}
\bysame, \emph{{Coulomb branches of $3d$ {$\mathcal N=4$} quiver gauge theories and slices in the affine {G}rassmannian}}, Adv. Theor. Math. Phys. \textbf{23} (2019), no.~1, 75--166, With two appendices by Braverman, Finkelberg, Joel Kamnitzer, Ryosuke Kodera, Nakajima, Ben Webster and Alex Weekes, \href{http://arxiv.org/abs/1604.03625}{{\ttfamily arXiv:1604.03625 [math.RT]}}. \MR{4020310}

\bibitem[BFN19b]{2017arXiv170602112B}
\bysame, \emph{Ring objects in the equivariant derived {S}atake category arising from {C}oulomb branches}, Adv. Theor. Math. Phys. \textbf{23} (2019), no.~2, 253--344, Appendix by Gus Lonergan, \href{http://arxiv.org/abs/1706.02112}{{\ttfamily arXiv:1706.02112 [math.RT]}}. \MR{4033353}

\bibitem[Bie97]{MR1438643}
R.~Bielawski, \emph{Hyper-{K}\"ahler structures and group actions}, J. London Math. Soc. (2) \textbf{55} (1997), no.~2, 400--414. \MR{1438643 (98g:53081)}

\bibitem[Bow85]{MR808386}
M.~C. Bowman, \emph{Parameter counting for self-dual monopoles}, Phys. Rev. D (3) \textbf{32} (1985), no.~6, 1569--1575. \MR{808386}

\bibitem[BT26]{botta2026quasimapcriticalcohomologycoulomb}
T.~M. Botta and S.~Tamagni, \emph{Quasimap critical cohomology, {C}oulomb branches, and quantum groups}, \href{http://arxiv.org/abs/2608.29400}{{\ttfamily arXiv:2608.29400 [math.AG]}}.

\bibitem[Che09]{MR2525636}
S.~A. Cherkis, \emph{Moduli spaces of instantons on the {T}aub-{NUT} space}, Comm. Math. Phys. \textbf{290} (2009), no.~2, 719--736. \MR{2525636 (2010j:53034)}

\bibitem[Che10]{MR2721657}
\bysame, \emph{Instantons on the {T}aub-{NUT} space}, Adv. Theor. Math. Phys. \textbf{14} (2010), no.~2, 609--641. \MR{2721657 (2011m:53040)}

\bibitem[Che11]{MR2824478}
\bysame, \emph{Instantons on gravitons}, Comm. Math. Phys. \textbf{306} (2011), no.~2, 449--483. \MR{2824478}

\bibitem[CM93]{MR1251060}
D.~H. Collingwood and W.~M. McGovern, \emph{Nilpotent orbits in semisimple {L}ie algebras}, Van Nostrand Reinhold Mathematics Series, Van Nostrand Reinhold Co., New York, 1993. \MR{1251060}

\bibitem[Dan93]{MR1231230}
A.~S. Dancer, \emph{Dihedral singularities and gravitational instantons}, J. Geom. Phys. \textbf{12} (1993), no.~2, 77--91. \MR{1231230}

\bibitem[Dan94]{MR1315458}
\bysame, \emph{A family of hyper-{K}\"ahler manifolds}, Quart. J. Math. Oxford Ser. (2) \textbf{45} (1994), no.~180, 463--478. \MR{1315458}

\bibitem[dBHOO97]{MR1454291}
J.~de~Boer, K.~Hori, H.~Ooguri, and Y.~Oz, \emph{Mirror symmetry in three-dimensional gauge theories, quivers and {D}-branes}, Nuclear Phys. B \textbf{493} (1997), no.~1-2, 101--147. \MR{1454291 (99c:81230)}

\bibitem[Dey22]{Dey2022}
A.~Dey, \emph{Line defects in three dimensional mirror symmetry beyond linear quivers}, J. High Energy Phys. (2022), no.~7, Paper No. 114, 99, \href{http://arxiv.org/abs/2103.01243}{{\ttfamily 2103.01243}}. \MR{4459048}

\bibitem[FHN]{FHN}
M.~{Finkelberg}, A.~{Hanany}, and H.~Nakajima, \emph{Coulomb branches of orthosymplectic quiver gauge theories -- linear and cyclic quivers}, in preparation.

\bibitem[FKMM99]{MR1682218}
M.~Finkelberg, A.~Kuznetsov, N.~Markarian, and I.~Mirkovi\'c, \emph{A note on a symplectic structure on the space of {$G$}-monopoles}, Comm. Math. Phys. \textbf{201} (1999), no.~2, 411--421. \MR{1682218}

\bibitem[FR14]{fra}
M.~Finkelberg and L.~Rybnikov, \emph{Quantization of {D}rinfeld zastava in type {A}}, J. Eur. Math. Soc. \textbf{16} (2014), no.~2, 235--271.

\bibitem[Gai24]{gaibisso2024quiverdescriptionbowvarieties}
T.~Gaibisso, \emph{Quiver description of bow varieties in general type}, \href{http://arxiv.org/abs/2407.19267}{{\ttfamily arXiv:2407.19267 [math.RT]}}.

\bibitem[GG02]{MR1876934}
W.~L. Gan and V.~Ginzburg, \emph{Quantization of {S}lodowy slices}, Int. Math. Res. Not. (2002), no.~5, 243--255. \MR{1876934}

\bibitem[GW09]{MR2610576}
D.~Gaiotto and E.~Witten, \emph{{$S$}-duality of boundary conditions in {$\scr N=4$} super {Y}ang-{M}ills theory}, Adv. Theor. Math. Phys. \textbf{13} (2009), no.~3, 721--896. \MR{2610576 (2011j:81322)}

\bibitem[Hur89]{MR987771}
J.~Hurtubise, \emph{The classification of monopoles for the classical groups}, Comm. Math. Phys. \textbf{120} (1989), no.~4, 613--641. \MR{987771 (90c:53182)}

\bibitem[HW97]{MR1451054}
A.~Hanany and E.~Witten, \emph{Type {IIB} superstrings, {BPS} monopoles, and three-dimensional gauge dynamics}, Nuclear Phys. B \textbf{492} (1997), no.~1-2, 152--190. \MR{1451054 (98h:81096)}

\bibitem[HZ99]{HananyZaffaroni1999}
A.~Hanany and A.~Zaffaroni, \emph{Issues on orientifolds: on the brane construction of gauge theories with {${\rm SO}(2n)$} global symmetry}, J. High Energy Phys. (1999), no.~7, Paper 9, 40, \href{http://arxiv.org/abs/hep-th/9903242}{{\ttfamily hep-th/9903242}}. \MR{1712396}

\bibitem[Kap98]{Kapustin1998}
A.~Kapustin, \emph{{$D_n$} quivers from branes}, J. High Energy Phys. (1998), no.~12, Paper 15, 17, \href{http://arxiv.org/abs/hep-th/9806238}{{\ttfamily hep-th/9806238}}. \MR{1671935}

\bibitem[Kro89]{Kr}
P.~B. Kronheimer, \emph{The construction of {ALE} spaces as hyper-{K}\"ahler quotients}, J. Differential Geom. \textbf{29} (1989), no.~3, 665--683. \MR{MR992334 (90d:53055)}

\bibitem[LBP90]{MR958897}
L.~Le~Bruyn and C.~Procesi, \emph{Semisimple representations of quivers}, Trans. Amer. Math. Soc. \textbf{317} (1990), no.~2, 585--598. \MR{958897}

\bibitem[Li19]{MR3900699}
Y.~Li, \emph{Quiver varieties and symmetric pairs}, Represent. Theory \textbf{23} (2019), 1--56. \MR{3900699}

\bibitem[LWW25]{lu2026shiftedtwistedyangiansaffine}
K.~Lu, W.~Wang, and A.~Weekes, \emph{Shifted twisted {Y}angians and affine {G}rassmannian i{S}lices}, \href{http://arxiv.org/abs/2510.10652}{{\ttfamily arXiv:2510.10652 [math.RT]}}.

\bibitem[Maf05]{MR2130242}
A.~Maffei, \emph{Quiver varieties of type {A}}, Comment. Math. Helv. \textbf{80} (2005), no.~1, 1--27. \MR{2130242}

\bibitem[Mur89]{MR1024933}
M.~Murray, \emph{Stratifying monopoles and rational maps}, Comm. Math. Phys. \textbf{125} (1989), no.~4, 661--674. \MR{1024933}

\bibitem[MV03]{MR1968260}
I.~Mirkovi{\'c} and M.~Vybornov, \emph{On quiver varieties and affine {G}rassmannians of type {$A$}}, C. R. Math. Acad. Sci. Paris \textbf{336} (2003), no.~3, 207--212. \MR{1968260 (2004c:14093)}

\bibitem[MV22]{MR4452665}
\bysame, \emph{Comparison of quiver varieties, loop {G}rassmannians and nilpotent cones in type {$A$}}, Adv. Math. \textbf{407} (2022), Paper No. 108397, 54, With an appendix by Vasily Krylov. \MR{4452665}

\bibitem[Nak94]{Na-quiver}
H.~Nakajima, \emph{Instantons on {ALE} spaces, quiver varieties, and {K}ac-{M}oody algebras}, Duke Math. J. \textbf{76} (1994), no.~2, 365--416. \MR{MR1302318 (95i:53051)}

\bibitem[Nak12]{handsaw}
\bysame, \emph{Handsaw quiver varieties and finite {$W$}-algebras}, Mosc. Math. J. \textbf{12} (2012), no.~3, 633--666, 669--670. \MR{3024827}

\bibitem[Nak16]{2015arXiv150303676N}
\bysame, \emph{{Towards a mathematical definition of Coulomb branches of $3$-dimensional $\mathcal N=4$ gauge theories, I}}, Adv. Theor. Math. Phys. \textbf{20} ({\noopsort{2015}}2016), no.~3, 595--669, \href{http://arxiv.org/abs/1503.03676}{{\ttfamily arXiv:1503.03676 [math-ph]}}.

\bibitem[Nak21]{2023arXiv230600373N}
\bysame, \emph{{Intersection cohomology groups of instanton moduli spaces and cotangent bundles of affine flag varieties}}, Abstracts of the 68th {G}eometry {S}ymposium, August 2021, \href{http://arxiv.org/abs/2306.00373}{{\ttfamily arXiv:2306.00373 [math.RT]}}.

\bibitem[Nak22]{Nakajima2022InvolutionsVideo}
\bysame, \emph{Involutions on symplectic singularities}, Talk at Vertex Algebras and Poisson Geometry, SwissMAP Research Station, February 2022, Video recording on \href{https://youtu.be/-iyYPux6huY}{YouTube} (NCCR SwissMAP).

\bibitem[Nak23]{2018arXiv181004293N}
\bysame, \emph{{Towards geometric {S}atake correspondence for {K}ac-{M}oody algebras -- {C}herkis bow varieties and affine {L}ie algebras of type $A$}}, Ann. Sci. \'Ec. Norm. Sup\'er. (4) \textbf{56} (2023), no.~6, 1777--1824, \href{http://arxiv.org/abs/1810.04293}{{\ttfamily arXiv:1810.04293 [math.RT]}}. \MR{4706574}

\bibitem[Nak24]{2024arXiv240906303N}
\bysame, \emph{{S-dual of Hamiltonian $\mathbf G$ spaces and relative Langlands duality}}, Abstracts of the 71st {G}eometry {S}ymposium, September 2024, \href{http://arxiv.org/abs/2409.06303}{{\ttfamily arXiv:2409.06303 [math.AG]}}.

\bibitem[Nak25]{nakajima2025instantonsalespacesclassical}
\bysame, \emph{Instantons on {A}{L}{E} spaces for classical groups, involutions on quiver varieties, and quantum symmetric pairs}, \href{http://arxiv.org/abs/2510.13007}{{\ttfamily arXiv:2510.13007 [math.RT]}}.

\bibitem[Nak26]{Nakajima2026SymmetricBowVideo}
\bysame, \emph{Symmetric bow varieties and examples of {S}-dual pairs}, Talk at Relative Langlands Program Conference, Institute for Mathematical Sciences, National University of Singapore, January 2026, Video recording on \href{https://mediaweb.ap.panopto.com/Panopto/Pages/Viewer.aspx?id=dcb2e043-1091-4de9-8ef6-b3e90087b162}{Panopto} (IMS, NUS).

\bibitem[NT17]{2016arXiv160602002N}
H.~Nakajima and Y.~Takayama, \emph{{Cherkis bow varieties and {C}oulomb branches of quiver gauge theories of affine type {$A$}}}, Selecta Math. (N.S.) \textbf{23} (2017), no.~4, 2553--2633, \href{http://arxiv.org/abs/1606.02002}{{\ttfamily arXiv:1606.02002 [math.RT]}}.

\bibitem[Sen96]{Sen1996}
A.~Sen, \emph{Duality and orbifolds}, Nuclear Phys. B \textbf{474} (1996), no.~2, 361--375, \href{http://arxiv.org/abs/hep-th/9604070}{{\ttfamily hep-th/9604070}}. \MR{1408165}

\bibitem[Sen98]{Sen1998}
\bysame, \emph{Stable non-{BPS} bound states of {BPS} {D}-branes}, J. High Energy Phys. (1998), no.~8, Paper 10, 25, \href{http://arxiv.org/abs/hep-th/9805019}{{\ttfamily hep-th/9805019}}. \MR{1642641}

\bibitem[SSWX26]{2026arXiv261032400S}
Y.~{Shen}, C.~{Su}, Z.~{Wang}, and R.~{Xiong}, \emph{{Quivers with Involutions and Shifted affine $\mathrm{i}$Quantum groups via Coulomb Branches}}, arXiv e-prints (2026), \href{http://arxiv.org/abs/2610.32400}{{\ttfamily arXiv:2610.32400 [math.RT]}}.

\bibitem[SSX26a]{shen2026quantizedcoulombbranchesseparated}
Y.~Shen, C.~Su, and R.~Xiong, \emph{Quantized {C}oulomb branches of separated cotangent type and orthosymplectic quivers}, \href{http://arxiv.org/abs/2608.16091}{{\ttfamily arXiv:2608.16091 [math.RT]}}.

\bibitem[SSX26b]{shen2026quiverswithinvolutions}
\bysame, \emph{Quivers with involutions and shifted twisted {Yangians} via {Coulomb} branches}, Comm. Math. Phys. \textbf{407} (2026), 244, \href{http://arxiv.org/abs/2510.12118}{{\ttfamily arXiv:2510.12118 [math.RT]}}.

\bibitem[Tak15]{MR3300314}
Y.~Takayama, \emph{Bow varieties and {ALF} spaces}, Math. Proc. Cambridge Philos. Soc. \textbf{158} (2015), no.~1, 37--82. \MR{3300314}

\bibitem[Tak16]{Takayama}
\bysame, \emph{Nahm's equations, quiver varieties and parabolic sheaves}, Publ. Res. Inst. Math. Sci. \textbf{52} (2016), no.~1, 1--41.

\bibitem[Wit09]{Witten2009}
E.~Witten, \emph{Branes, instantons, and {T}aub-{NUT} spaces}, J. High Energy Phys. (2009), no.~6, 067, 55, \href{http://arxiv.org/abs/0902.0948}{{\ttfamily 0902.0948}}. \MR{2534688}

\end{thebibliography}

\end{document}